\documentclass{article}
\usepackage[utf8]{inputenc}
\usepackage[margin=1in]{geometry}
\usepackage[title]{appendix}
\usepackage{amsthm}
\usepackage{url,color}
\usepackage{hyperref}
\usepackage{amsmath, amsfonts}
\usepackage{mathtools}
\usepackage{array}
\usepackage{mathalfa}
\usepackage{amssymb}
\usepackage{upgreek}
\usepackage{mathrsfs}
\usepackage{relsize}
\usepackage[makeroom]{cancel}
\usepackage[mathscr]{eucal}
\usepackage{tikz}
\usetikzlibrary{positioning}
\numberwithin{equation}{section}

\newcommand{\dell}{\partial}
\newcommand{\ITT}{\int_{\mathbb{T}^{3}}}

\newcommand{\T}{\mathbb{T}^{3}}

\newcommand{\twopartdef}[4]
   {
    \left\{
      \begin{array}{ll}
        #1 & \text{if } #2 \\
        #3 & \text{if } #4
      \end{array}
    \right.
   }

\DeclareMathOperator{\dive}{div}

\newtheorem{definition}{Definition}[section]

\newtheorem{theorem}[definition]{Theorem}

\newtheorem{proposition}[definition]{Proposition}

\newtheorem{lemma}[definition]{Lemma}

\usepackage[colorinlistoftodos]{todonotes}

\def\bcr{\begin{color}{red}}
\def\bcb{\begin{color}{blue}}
\def\ec{\end{color}}

\definecolor{introblue}{rgb}{0.07,0.22,0.56}

\title{Weak--Strong Uniqueness for a Two-Fluid
Navier--Stokes System with Degenerate Viscosities}
\newcommand{\authorcontact}[2]{{#1.
  \href{mailto:#2}{\nolinkurl{#2}}}}
\author{%
  Felisia A.~Chiarello\thanks{\authorcontact{Department of Engineering,
    Università LUM “Giuseppe Degennaro”, Casamassima, Italy}{chiarello@lum.it}}%
  \quad Donatella Donatelli\thanks{\authorcontact{Department of Information
    Engineering, Computer Science and Mathematics, University of L'Aquila,
    L'Aquila, Italy}{donatella.donatelli@univaq.it}}%
  \quad Shrish Parmeshwar\thanks{\authorcontact{Department of Mathematical
    Sciences, University of Bath, Bath, United Kingdom}{sp667@bath.ac.uk}}%
  \quad Ewelina Zatorska\thanks{\authorcontact{Mathematics Institute,
    University of Warwick, Coventry, United Kingdom}{ewelina.zatorska@warwick.ac.uk}}}
\hypersetup{pdftitle={Weak--Strong Uniqueness for a Two-Fluid Navier--Stokes System with Degenerate Viscosities},
  pdfauthor={Felisia A. Chiarello, Donatella Donatelli, Shrish Parmeshwar, Ewelina Zatorska}}

\begin{document}
\maketitle

\begin{abstract}
We prove weak--strong uniqueness of solutions to a compressible two-fluid Navier--Stokes system on the three-dimensional torus. The phases have distinct velocities and a common pressure determined by an algebraic closure. Each viscosity is proportional to the corresponding partial density (a product of volume fraction and intrinsic density), with the same coefficient for both phases. For any $0<\kappa<1$ and adiabatic exponents $\gamma^\pm>1$, we construct global weak solutions for data of finite $\kappa$-entropy with positive phase masses, allowing vacuum. The construction combines velocity renormalisation with compactness of the coefficients in the two pressure forces and yields the $\kappa$-entropy inequality with the prescribed initial entropy. Any weak solution satisfying this inequality coincides with a strong solution from the same data for as long as the latter exists.
\end{abstract}

\par

\section{Introduction}

In a continuum description of a compressible two-phase flow, the choice of balance laws depends on how rapidly the phases exchange momentum and how rapidly their pressures equilibrate. The model proposed by Baer and Nunziato~\cite{BaerNunziato} is to date one of the most popular models of two-phase flow. It was introduced to describe reactive granular materials,
and it assigns a velocity and a pressure to each phase. It couples separate balances of mass, momentum and energy for the two phases to an evolution equation for the volume fraction of one of them. The latter equation is sometimes called  a PDE closure. The Baer--Nunziato formulation can describe both relative motion of the phases and changes of volume fraction driven by a pressure imbalance. 

In~\cite{Kapila} Kapila et al. derived simpler systems by comparing the relaxation times with the time scale of the flow. In their first reduction, fast interphase drag gives a common velocity and a single mixture momentum balance, while the phase pressures can still differ. As the pressure relaxation time tends to zero, the ``compaction law'' imposes mechanical pressure equilibrium at leading order. For two fluids with no granular configuration pressure, this gives the so-called algebraic closure $$p^+=p^-.$$
The phases can still occupy different proportions of a fluid parcel as it is compressed. However, in the new reduced formulation, the evolution of one volume fraction is deduced from the form of the pressure equilibrium rather than prescribed separately. 

The viscous barotropic system studied here assumes a common pressure and allows the two phases to move at different velocities. The corresponding two-phase degenerate Navier--Stokes equations  on $[0,\infty)\times\mathbb{T}^{3}$ read as follows:
\begin{subequations}\label{two-fluid-one-velocity-1d}
    \begin{align}
        &\dell_{t}\left(r^{\pm}\right)+\dive\left(r^{\pm}u^{\pm}\right)=0\label{two-fluid-one-velocity-1d-continuity}\\
        &\dell_{t}\left(r^{\pm}u^{\pm}\right)+\dive\left(r^{\pm}u^{\pm}\otimes u^{\pm}\right)+r^{\pm}p^{-\frac{1}{\gamma^{\pm}}}\nabla p-\nu\dive\left(r^{\pm}\mathbb{D} u^{\pm}\right)=0.\label{two-fluid-one-velocity-1d-momentum}
    \end{align}
\end{subequations}
The superscripts $+$ and $-$ denote the two phases. The phase-wise densities and velocities are $r^{\pm}\geq0$ and $u^{\pm}$, with phase-wise viscosity coefficients $\nu r^{\pm}$, where $\nu>0$ is a constant. 

The common pressure $p\geq 0$ is defined implicitly by
\begin{align}
    p=\mathcal{P}(r^{+},r^{-}),\quad \twopartdef{r^{+}p^{-\frac{1}{\gamma^{+}}}+r^{-}p^{-\frac{1}{\gamma^{-}}}=1}{r^{+}+r^{-}>0}{0}{r^{+}=r^{-}=0},\label{alpha-pm-conditions}
\end{align}
with $\gamma^{\pm}>1.$ To explain the form of the pressure, let $\alpha^\pm$ and $\rho^\pm$ denote the volume fractions and intrinsic densities, respectively. Then $r^\pm=\alpha^\pm\rho^\pm$ is the mass of each phase per unit volume of
mixture. The polytropic pressure laws are then given by  $p^\pm=(\rho^\pm)^{\gamma^\pm}$. Thus equality of the pressures $p^+=p^-=p$ and the constraint $\alpha^++\alpha^-=1$ give
\[
  (r^+,r^-)=\bigl(\alpha^+ p^{1/\gamma^+},\alpha^-p^{1/\gamma^-}\bigr).
\]
Conversely, given $r^+$ and $r^-$ with $r^++r^->0$, the volume fractions $\alpha^\pm$ are determined uniquely in terms of $p$ and the phase-wise densities $r^\pm$ and hence $\alpha^\pm=r^\pm p^{-1/\gamma^\pm}$. The two partial mass balances
therefore suffice to recover the evolution of volume fractions, as postulated by Kapila et al.

Note that the factors $r^\pm p^{-1/\gamma^\pm}$ in the momentum balances are precisely $\alpha^\pm$ wherever $p>0$. In particular, the summed momentum equations ``feel'' pressure forces  $$\nabla p=\nabla (\alpha^+ p^++\alpha^-p^-),$$ although each force  in its own momentum equation is not in conservative form. 

The viscous stress has a similar volume weighting. A constituent stress $\nu\rho^\pm\mathbb D u^\pm$ contributes $\nu r^\pm\mathbb D u^\pm$ per unit volume of mixture and vanishes when that phase disappears. A kinetic motivation for density dependence comes from
Cho, Choi, Hwang and Song~\cite{CCHS}. Their formal Chapman--Enskog expansion for a binary gas mixture yields a viscous correction whose coefficients depend on the species densities. 

Bresch, Desjardins, Ghidaglia and Grenier~\cite{BDGG} treated this two-velocity, equal-pressure structure with viscosities proportional to density and with internal capillarity. They proved existence of global in time weak solutions on the three-dimensional torus for $1<\gamma^\pm<6$. The advantage of capillary forces is that they supply estimates on second derivatives of the partial densities, which enter the compactness argument. In one space dimension Bresch, Huang and Li~\cite{BHL} proved global weak existence without capillarity for all $\gamma^\pm>1$, using one-dimensional estimates on the densities.
With constant constituent viscosities one obtains a two-velocity problem in which the volume fractions multiply Newtonian stresses with constant Lam\'e coefficients. For that capillarity-free system, Wu, Yao and Zhang~\cite{WYZ} constructed global classical solutions for small perturbations of a positive equilibrium in $\mathbb R^3$. Shou, Wu, Yao and Zhang~\cite{SWYZ} subsequently proved global strong existence for perturbations small in a hybrid homogeneous Besov space in dimensions $d\geq3$.

When both densities are transported by a single velocity, the constant viscosities act in one mixture momentum equation. The existence theory for single-velocity systems with constant viscosities is much better developed. Vasseur, Wen and Yu~\cite{VWY} obtained global finite-energy weak solutions in three dimensions for an additive pressure law. Their variable-reduction argument gives strong convergence of the two densities. For the implicit equal-pressure law, Bresch, Mucha and Zatorska~\cite{BMZ} proved global weak existence in the semi-stationary Stokes regime, and Novotn\'y and Pokorn\'y~\cite{NP} established it for the system with inertia. Wen~\cite{Wen} treated both pressure laws for independent exponents $\gamma^\pm\geq9/5$, allowing either phase to disappear without a domination assumption on the initial densities.

The explicit or hidden evolution of the volume fraction also matters for weak--strong uniqueness. Indeed, at fixed $p$, controlling changes of composition of the flow requires some additional information beyond the usual energy balance. This is one of the
difficulties in comparing weak and strong solutions. Jin and Novotn\'y~\cite{JN} derived a relative-energy inequality for a
one-velocity Baer--Nunziato type model in which the volume fraction is transported. Chaudhuri, Pokorn\'y and Zatorska~\cite{CPZ} studied a viscous one-velocity model in which the difference between the phase pressures drives the evolution of the volume fraction. For $\gamma^\pm>1$, they constructed global dissipative measure-valued solutions and proved that each coincides with a sufficiently regular strong solution from the same data for as long as the latter exists. Their proof uses the renormalised volume-fraction equation to control the squared difference between the weak and strong volume fractions in the relative energy. Burtea and Zatorska~\cite{BZrelax} derived the pressure-relaxation law by taking a weak limit of segregated flows with increasingly fine oscillations in the initial phase indicator. For $\gamma^\pm\geq9/5$, their construction yields global finite-energy weak solutions in three dimensions.

For the algebraic closure, Li and Zatorska~\cite{LZ} proved weak--strong uniqueness assuming bounded weak partial densities. Li, Luk\'a\v{c}ov\'a-Medvid'ov\'a, Pokorn\'y and Zatorska~\cite{LLPZ} compared the finite-energy weak solutions of~\cite{NP} with the local strong solutions of Piasecki and Zatorska~\cite{PZ} by estimating the volume-fraction difference through its evolution equation. For comparison with measurable stationary equilibria, Vasseur and Zatorska~\cite{VZeq} used a conserved composition functional to distinguish states on the same isobar. All these comparisons use a single transport velocity.

Here each phase has its own velocity and momentum equation, and the viscosities depend on the corresponding phase densities. These differences require a separate analysis of the coupled pressure forces. We use the augmented formulation associated with the $\kappa$-entropy \cite{BDZ} and the relative-entropy approach for density-dependent viscosities \cite{BNV}. As shown in \eqref{convex-combination}, the $\kappa$-entropy is a convex combination of the classical energy and the Bresch--Desjardins (BD) entropy \cite{BD03,BDL03}. The physical phase velocities $u^+$ and $u^-$ should be distinguished from the auxiliary velocities introduced within each phase. The contribution of this paper is to construct global weak solutions of the capillarity-free two-velocity system on $\mathbb T^3$ and to prove weak--strong uniqueness in the entropy class delivered by that construction. The existence result allows vacuum, independent exponents $\gamma^\pm>1$, and data of arbitrary size satisfying energy bounds with positive phase masses (but not positive densities). For any fixed $0<\kappa<1$, the resulting entropy inequality suffices to compare each such weak solution with a strong solution of positive phase densities for as long as the latter exists.

Our main result can be summarised as follows.
\begin{theorem}[Main result]\label{main-theorem}
Let $\nu>0$, $\gamma^{\pm}>1$ and $\kappa\in(0,1)$.
\begin{enumerate}
    \item \emph{(Existence.)} For initial data satisfying \eqref{weak-data} and with $\int_{\T}r_0^\pm\,dx>0$ for both phases, there exists a global weak solution $(r^{\pm},u^{\pm})$ of \eqref{two-fluid-one-velocity-1d} in the sense of Definition~\ref{weak-solution-definition}. 
    \item \emph{(Weak--strong uniqueness.)} Let $(r^{\pm},u^{\pm})$ be a global weak solution in the sense of Definition~\ref{weak-solution-definition}, and let $(\tilde{r}^{\pm},\tilde{u}^{\pm})$ be the strong solution of Theorem~\ref{strong-existence-theorem} in the class \eqref{strong-hyp} emanating from the same initial data. Then on the lifespan $(0,T)$ of the strong solution, the two solutions coincide.
\end{enumerate}
\end{theorem}
The existence of global weak solutions is stated in Theorem~\ref{weak-existence-theorem} and proved in Appendix~\ref{appendix-existence}. The weak--strong uniqueness principle is stated in Theorem~\ref{wsu} and follows from Proposition~\ref{gronwall-prop}, which is proved in Section~\ref{weak-strong-section}.

\emph{The relative entropy argument.} For a single compressible fluid, the relative energy measures how far a weak state is from a strong state in both velocity and density. The kinetic term measures the squared velocity difference, weighted by the weak density. The internal-energy term measures how far the energy, usually a convex function of the density, evaluated at the weak density lies above the tangent line drawn at the strong density~\cite{FJN}. For density-dependent viscosity, Bresch, Noble and Vila~\cite{BNV} applied this idea to the augmented variables of the $\kappa$-entropy formulation~\cite{BDZ}. This idea is further developed in the present work for multi-component flows. Here one can see exactly where a comparison based on the physical energy loses information. The gradient of the mixture internal energy $H$ depends on $(r^+,r^-)$ only through $p$. Consequently $H$ is affine along each positive isobar, and its relative part vanishes for any two points lying on such an isobar. A pressure estimate alone can therefore leave both partial-density errors undetected.

This makes it necessary to find another estimate to control the partial-density errors. In \cite{CPZ,LLPZ} this control is provided by adding an extra relative energy functional controlling $|\alpha^\pm-\tilde{\alpha}^\pm|^2$, and in \cite{VZeq} by an extra relative energy functional controlling the weighted difference of mass fractions. In our case the information that distinguishes two compositions on the same isobar is carried by the drift velocities $w^{\pm}$, which enter the $\kappa$-entropy because the viscosities are degenerate. Indeed, for positive strong densities $\tilde r^\pm$ the drift velocities can be written as $\tilde{w}^\pm=\nu\sqrt{\kappa(1-\kappa)}\,\nabla\log \tilde{r}^\pm$. Their contributions to the relative entropy estimate for each phase can be written as
\[
  \frac12\int_{\mathbb T^3} r^\pm |w^\pm-\tilde w^\pm|^2\,dx
  =2\nu^2\kappa(1-\kappa)\int_{\mathbb T^3}\tilde r^\pm
    \left|\nabla\sqrt{r^\pm/\tilde r^\pm}\right|^2\,dx .
\]
The right-hand side makes sense on the vacuum set of the weak solution by \eqref{weak-regularity}. When the right-hand side is $0$, the ratio \(\sqrt{r^\pm/\tilde r^\pm}\) is spatially constant. Equal phase masses then force that constant to be one. A weighted Poincar\'e estimate then bounds $\|\sqrt{r^\pm}-\sqrt{\tilde r^\pm}\|_{L^2}^2$ by the relative entropy. On the other hand, the relative dissipation term defined in \eqref{kappa-relative-dissipation} has two parts, which control the relative weighted pressure gradient and relative weighted velocity gradients, respectively. Together these estimates provide the necessary control over the evolution of the difference of the volume fractions. Therefore, the degeneracy of the viscosity, which is the source of several difficulties related to the vacuum, is also what makes it possible to control the composition via the relative $\kappa$-entropy without any additional functionals. We then show, by tedious estimates, how to use these estimates to bound the remainders in the relative entropy inequality by an integrable multiple of the relative entropy, after absorbing part of the dissipation. Gr\"onwall's inequality then gives coincidence of weak and strong solutions for equal initial data.

\emph{Construction of the weak solutions.}
The approximation draws on the theory for a single fluid with degenerate viscosity. Vasseur and Yu~\cite{VY} obtained global weak solutions in three dimensions by deriving the logarithmic velocity estimate of Mellet and Vasseur~\cite{MV} for weak solutions. See also the work by Li and Xin \cite{LX}. We use the velocity renormalisation developed by Lacroix-Violet and Vasseur~\cite{LV} and the augmented approximation of Bresch, Vasseur and Yu~\cite{BVY}. Applying a smooth cutoff to each velocity makes it possible to pass to the limit in its momentum equation before removing the cutoff. The new compactness question concerns the two factors $\alpha^\pm$ multiplying a common pressure gradient. Because the proportionality constant $\nu$ is the same in both viscosities, the pressure terms in the entropy dissipation sum to $4\kappa\nu(\alpha^+/\gamma^++\alpha^-/\gamma^-)|\nabla\sqrt p|^2$. By \eqref{C-definition}, this gives an $L^2$ bound for $\nabla\sqrt p$. The approximate pressure force in each momentum equation is then written as \(2(\alpha_j^\pm\sqrt{p_j})\nabla\sqrt{p_j}\). Since the pressure gradients \(\nabla\sqrt{p_j}\) converge weakly in \(L^2\), it suffices to prove that their coefficients \(\alpha_j^\pm\sqrt{p_j}\) converge strongly in \(L^2\). Along the approximations, $\alpha^\pm\sqrt p$ tends to zero at total vacuum because it is bounded by $\sqrt p$. Compactness of the densities and uniform integrability of the pressures give strong $L^2$ convergence of this coefficient. The same strong convergence holds after multiplication by a bounded continuous function of the phase velocity. Such factors arise when the chain rule is applied to the velocity cutoff in the renormalised momentum equation. Pairing this strong convergence with the weak $L^2$ limit of the gradients of the square roots of the pressures identifies each force separately. Removing the artificial capillarity, pressure and drag then yields the $\kappa$-entropy inequality with the prescribed initial entropy. This last point is what allows the comparison with the strong solution to start from zero relative entropy.

\emph{Organisation of the paper.}
Section~\ref{global-weak-section} defines the solution classes, states the global existence and weak--strong uniqueness theorems, and proves local existence of strong solutions with positive initial densities. Section~\ref{prelim-section} derives the identities for the common pressure and internal energy, as well as the weak form of the two-velocity formulation. In Section~\ref{relative-section} we derive the relative $\kappa$-entropy inequality for a smooth comparison state. In Section~\ref{weak-strong-section} we take a strong solution as the comparison state and estimate the remainder terms to obtain a Gr\"onwall inequality. Appendix~\ref{appendix-existence} constructs the global weak solutions and recovers the prescribed initial entropy in the limit.

\section*{Methodology}
While working on this project the authors used the generative AI tools Claude and ChatGPT to produce the construction of the global weak theory given in Appendix~\ref{appendix-existence}, and to give ideas towards the proof of weak--strong uniqueness. These tools were not used to formulate the original problem, nor the strategy to prove weak--strong uniqueness via relative $\kappa$-entropy. The authors originally intended to construct an augmented relative entropy using the ideas from the previous works \cite{CPZ,LLPZ}, but the structure of the corresponding $\alpha$-equations for the two-velocity system was too complicated to close the estimates. ChatGPT then observed that a version of Lemma~\ref{ess-res-control-lemma} can be used instead. It was also used in the proofs of technical parts, such as Lemma~\ref{H-bounds} and the cutoff argument \eqref{Theta}.
All mathematical content produced with their assistance was checked by the authors. The authors have reviewed and edited the text and take full responsibility for the content of the publication.

\section{Main Results}\label{global-weak-section}
\subsection{Notation and the $\kappa$-entropy}\label{vacuum-notation-section}
The symmetric and antisymmetric gradients are given by
\begin{align}
    \mathbb{D}\coloneqq \frac{\nabla+\nabla^{\mathsf{t}}}{2},\quad \mathbb{A}\coloneqq \frac{\nabla-\nabla^{\mathsf{t}}}{2}.\label{sym-antisym}
\end{align}

Throughout, $(\nabla g)_{ij}=\dell_{j}g_{i}$, $(a\otimes b)_{ij}=a_{i}b_{j}$, $\dive(\mathbb{M})_{i}=\dell_{j}\mathbb{M}_{ij}$ and $\mathbb{M}\mathrel{:}\mathbb{N}=\mathbb{M}_{ij}\mathbb{N}_{ij}$. For a matrix $\mathbb{M}$ we write $\mathbb{M}^{s}$ and $\mathbb{M}^{a}$ for its symmetric and antisymmetric parts. Let $H$ be the internal energy defined by
\begin{align}
    H(r^{+},r^{-})=\frac{r^{+}}{\gamma^{+}-1}p^{1-\frac{1}{\gamma^{+}}}+\frac{r^{-}}{\gamma^{-}-1}p^{1-\frac{1}{\gamma^{-}}}.\label{internal-energy}
\end{align}
On $\{r^{+}+r^{-}>0\}$ we also define the pressure damping coefficient
\begin{align}
    \Gamma\left(r^{+},r^{-}\right)\coloneqq\frac{r^{+}p^{-\frac{1}{\gamma^{+}}}}{\gamma^{+}}+\frac{r^{-}p^{-\frac{1}{\gamma^{-}}}}{\gamma^{-}}=\frac{\alpha^{+}}{\gamma^{+}}+\frac{\alpha^{-}}{\gamma^{-}}\in\left[\frac{1}{\max\{\gamma^{+},\gamma^{-}\}},\frac{1}{\min\{\gamma^{+},\gamma^{-}\}}\right],\label{C-definition}
\end{align}
where the bounds follow from \eqref{alpha-pm-conditions}, as $\Gamma$ is a convex combination of $1/\gamma^{+}$ and $1/\gamma^{-}$ with weights $r^{\pm}p^{-1/\gamma^{\pm}}$. The pressure map $p=\mathcal{P}(r^{+},r^{-})$ defined in \eqref{alpha-pm-conditions} is smooth on $\{r^{+}+r^{-}>0\}$, $\mathcal{P}$ and $H$ are continuous on $[0,\infty)^{2}$ and vanish at the origin, and $H$ is convex on $[0,\infty)^{2}$. The proofs of these properties and other relevant identities involving $\mathcal{P}$ and $H$ are given in Lemma~\ref{pressure-lemma}. For the rest of the paper we work only with the partial densities $r^{\pm}$ and pressure $p$ rather than the volume fractions $\alpha^{\pm}$.

Fix $\kappa\in(0,1)$. For suitable $(r^{\pm},u^{\pm})$, the drift velocity $w^{\pm}$ and the intermediate velocity $v^{\pm}$ are given by
\begin{align}
    w^{\pm}&=\nu\sqrt{\kappa\left(1-\kappa\right)}\nabla\log{r^{\pm}},\label{drift-velocities-definition}\\
    v^{\pm}&=u^{\pm}+\nu\kappa\nabla\log{r^{\pm}}=u^{\pm}+\sqrt{\frac{\kappa}{1-\kappa}}w^{\pm}.\label{augmented-velocities-definition}
\end{align}

\subsection{Global Weak Solutions}\label{weak-existence-section}
We consider initial data
\begin{align}
    r_{0}^{\pm}\geq0,\quad \sqrt{r_{0}^{\pm}}\in H^{1}(\T),\quad H\left(r_{0}^{+},r_{0}^{-}\right)\in L^{1}(\T),\quad \Lambda_{0}^{\pm}\coloneqq\frac{m_{0}^{\pm}}{\sqrt{r_{0}^{\pm}}}\in L^{2}(\T),\label{weak-data}
\end{align}
where $m_{0}^{\pm}$ is the initial momentum of each phase, $m_{0}^{\pm}=0$ on $\{r_{0}^{\pm}=0\}$, and the quotient $\Lambda_{0}^{\pm}$ is understood to vanish there. The initial $\kappa$-entropy $E_{\kappa}(0)$,
\begin{align}
    E_{\kappa}(0)\coloneqq\ITT\left[H\left(r_{0}^{+},r_{0}^{-}\right)+\sum_{\pm}\left(\frac{1}{2}\left|\Lambda_{0}^{\pm}+2\kappa\nu\nabla\sqrt{r_{0}^{\pm}}\right|^{2}+2\kappa(1-\kappa)\nu^{2}\left|\nabla\sqrt{r_{0}^{\pm}}\right|^{2}\right)\right]dx,\label{weak-initial-entropy}
\end{align}
is then finite. We assume the masses are positive so that $\ITT r_{0}^{\pm}dx>0$.

\begin{definition}[Global weak solution]\label{weak-solution-definition}
Let $0<\kappa<1$ and let the data satisfy \eqref{weak-data}. A triple $\left(r^{\pm},\Lambda^{\pm},\mathcal{T}^{\pm}\right)$, consisting of two nonnegative scalar fields, two vector fields and two matrix fields on $[0,\infty)\times\T$, is a \emph{global weak solution} of \eqref{two-fluid-one-velocity-1d} with initial data $(r_{0}^{\pm},m_{0}^{\pm})$ if, for every $T>0$, the following hold.
\begin{enumerate}
    \item With $p=\mathcal{P}(r^{+},r^{-})$ defined almost everywhere by \eqref{alpha-pm-conditions},
    \begin{align}
        &\sqrt{r^{\pm}}\in L^{\infty}(0,T;H^{1}(\T)),\quad \Lambda^{\pm}\in L^{\infty}(0,T;L^{2}(\T)),\quad \mathcal{T}^{\pm}\in L^{2}(0,T; L^{2}(\mathbb{T}^{3})),\nonumber\\&\sqrt{p}\in L^{\infty}(0,T;L^{2}(\T))\cap L^{2}(0,T;H^{1}(\T)),\label{weak-regularity}
    \end{align}
    $\Lambda^{\pm}=0$ and $\mathcal{T}^{\pm}=0$ almost everywhere on $\{r^{\pm}=0\}$. We write $r^{\pm}u^{\pm}\coloneqq\sqrt{r^{\pm}}\Lambda^{\pm}$ for the momenta, and $u^{\pm}\coloneqq\Lambda^{\pm}/\sqrt{r^{\pm}}$ on $\{r^{\pm}>0\}$, $u^{\pm}\coloneqq0$ on $\{r^{\pm}=0\}$.
    \item In the sense of distributions on $(0,T)\times\mathbb{T}^{3}$, for all $i,j$,
    \begin{align}
        \sqrt{r^{\pm}}\,\mathcal{T}^{\pm}_{ij}=\dell_{j}\left(\sqrt{r^{\pm}}\Lambda^{\pm}_{i}\right)-2\Lambda^{\pm}_{i}\dell_{j}\sqrt{r^{\pm}}.\label{weak-compatibility}
    \end{align}
    \item For every $\psi\in C^{\infty}_{c}([0,T)\times\T)$ and every $\varphi\in C^{\infty}_{c}([0,T)\times\T;\mathbb{R}^{3})$,
    \begin{align}
        &\ITT r_{0}^{\pm}\psi(0)\ dx+\int_{0}^{T}\ITT\left(r^{\pm}\dell_{s}\psi+\sqrt{r^{\pm}}\Lambda^{\pm}\cdot\nabla\psi\right)dx\ ds=0,\label{weak-continuity}\\
        &\ITT m_{0}^{\pm}\cdot\varphi(0)\ dx+\int_{0}^{T}\ITT\left(\sqrt{r^{\pm}}\Lambda^{\pm}\cdot\dell_{s}\varphi+\left(\Lambda^{\pm}\otimes\Lambda^{\pm}\right)\mathrel{:}\nabla\varphi\right)dx\ ds\nonumber\\
        &-\int_{0}^{T}\ITT\left(\nu\sqrt{r^{\pm}}\mathcal{T}^{\pm,s}\mathrel{:}\nabla\varphi+2r^{\pm}p^{\frac{1}{2}-\frac{1}{\gamma^{\pm}}}\nabla \sqrt{p}\cdot\varphi\right)dx\ ds=0.\label{weak-momentum}
    \end{align}
    \item For almost every $t\in(0,T)$, the $\kappa$-entropy inequality is satisfied:
    \begin{align}
        &\ITT\left[\sum_{\pm}\left(\frac{1}{2}\left|\Lambda^{\pm}+2\kappa\nu\nabla\sqrt{r^{\pm}}\right|^{2}+2\kappa(1-\kappa)\nu^{2}\left|\nabla\sqrt{r^{\pm}}\right|^{2}\right)+H\left(r^{+},r^{-}\right)\right]dx\nonumber\\
        &+\nu\int_{0}^{t}\ITT\left(\sum_{\pm}\left(\left(1-\kappa\right)\left|\mathcal{T}^{\pm,s}\right|^{2}+\kappa\left|\mathcal{T}^{\pm,a}\right|^{2}\right)+\kappa\Gamma\left(r^{+},r^{-}\right)p\left|\nabla\log{p}\right|^{2}\right)dx\ ds\leq E_{\kappa}(0).\label{weak-kappa-entropy}
    \end{align}
\end{enumerate}
\end{definition}

\begin{theorem}[Existence]\label{weak-existence-theorem}
Let $\nu>0$, $\gamma^{\pm}>1$, $0<\kappa<1$, and let the data satisfy \eqref{weak-data} with positive phase masses. Then there exists a global weak solution in the sense of Definition~\ref{weak-solution-definition}.
\end{theorem}
The proof is given in Appendix~\ref{appendix-existence}.

From $\Lambda^{\pm}=\sqrt{r^{\pm}}u^{\pm}$ and $\mathcal{T}^{\pm}=\sqrt{r^{\pm}}\nabla u^{\pm}$ in Definition~\ref{weak-solution-definition}, we have the identifications
\begin{align}
    \sqrt{r^{\pm}}v^{\pm}=\Lambda^{\pm}+2\kappa\nu\nabla\sqrt{r^{\pm}},\quad \sqrt{r^{\pm}}w^{\pm}=2\nu\sqrt{\kappa\left(1-\kappa\right)}\nabla\sqrt{r^{\pm}},\label{weak-vw-definitions}
\end{align}
for the weighted velocities, and
\begin{align}
    \mathcal{T}^{\pm,s}=\sqrt{r^{\pm}}\,\mathbb{D}u^{\pm},\quad \mathcal{T}^{\pm,a}=\sqrt{r^{\pm}}\,\mathbb{A}u^{\pm},\label{T-smooth-definition}
\end{align}
for the weighted velocity gradients. For the pressure gradient, we have the identifications
\begin{align}
    p\nabla\log{p}= 2\sqrt{p}\nabla\sqrt{p},\quad 2r^{\pm}p^{\frac{1}{2}-\frac{1}{\gamma^{\pm}}}\nabla\sqrt{p}=r^{\pm}p^{-\frac{1}{\gamma^{\pm}}}\nabla p,\quad p\left|\nabla\log{p}\right|^{2}= 4\left|\nabla\sqrt{p}\right|^{2},\label{pressure-conventions}
\end{align}
all of which vanish on $\{p=0\}$.

With these identifications, the $\kappa$-entropy functional on the left-hand side of \eqref{weak-kappa-entropy} can be written as
\begin{align}
    E_{\kappa}(t)=\frac{1}{2}\sum_{\pm}\ITT r^{\pm}\left(|v^{\pm}|^{2}+|w^{\pm}|^{2}\right)dx+\ITT H\left(r^{+},r^{-}\right)dx.\label{kappa-entropy-functional}
\end{align}
The functional $E_{\kappa}$ can also be written as 
\begin{align}
    E_{\kappa}=\left(1-\kappa\right)E+\kappa B,\label{convex-combination}
\end{align}
where $E$ is the classical energy, and $B$ is the BD entropy. It is worth noting that the proof of weak--strong uniqueness in Theorem~\ref{wsu}, via the Gr\"onwall argument in Proposition~\ref{gronwall-prop}, uses the mixed inequality \eqref{weak-kappa-entropy} directly, rather than the energy and BD entropy inequalities separately. Moreover, the argument works for each fixed \(\kappa\in(0,1)\).

Let $\tilde{r}^{\pm}>0$ and $\tilde{u}^{\pm}$ be of class \eqref{strong-hyp} below, and let $\tilde{v}^{\pm},\tilde{w}^{\pm}$ be defined from them as in \eqref{drift-velocities-definition}--\eqref{augmented-velocities-definition}. Then $\nabla\tilde{w}^{\pm}=\nu\sqrt{\kappa(1-\kappa)}\nabla^{2}\log{\tilde{r}^{\pm}}$ is symmetric, so \eqref{augmented-velocities-definition} gives
\begin{align}
    \mathbb{D}\tilde{v}^{\pm}-\sqrt{\tfrac{\kappa}{1-\kappa}}\,\nabla\tilde{w}^{\pm}=\mathbb{D}\tilde{u}^{\pm},\quad \mathbb{A}\tilde{v}^{\pm}=\mathbb{A}\tilde{u}^{\pm}.\label{two-velocity-identities}
\end{align}
For a nonnegative $r^{\pm}$ in the class \eqref{weak-regularity} we define
\begin{align}
    \mathcal{S}^{\pm}\coloneqq\sqrt{r^{\pm}}\,\nabla\tilde{u}^{\pm},\quad \mathcal{S}^{\pm,s}=\sqrt{r^{\pm}}\,\mathbb{D}\tilde{u}^{\pm},\quad \mathcal{S}^{\pm,a}=\sqrt{r^{\pm}}\,\mathbb{A}\tilde{u}^{\pm}.\label{T-tilde-definition}
\end{align}
Note that for $\mathcal{S}^{\pm}$ the gradients of the velocity fields are weighted by the square root of the weak density $\sqrt{r^{\pm}}$. Since $\nabla\tilde{w}^{\pm}$ is symmetric,
\begin{align}
    \mathcal{T}^{\pm,a}\mathrel{:}\sqrt{r^{\pm}}\nabla\tilde{w}^{\pm}=0,\quad \left(\mathcal{T}^{\pm}\right)^{\mathsf{t}}\mathrel{:}\sqrt{r^{\pm}}\nabla\tilde{w}^{\pm}=\mathcal{T}^{\pm,s}\mathrel{:}\sqrt{r^{\pm}}\nabla\tilde{w}^{\pm}.\label{symmetric-antisymmetric-identities}
\end{align}
For the rest of the paper we will use the identities \eqref{weak-vw-definitions}--\eqref{symmetric-antisymmetric-identities} repeatedly to algebraically manipulate terms involving $u^{\pm}$, $v^{\pm}$, $w^{\pm}$ weighted by $\sqrt{r^{\pm}}$, and terms involving $\nabla\log{p}$ weighted by $p$.

The relative entropy computations of Section~\ref{relative-section} consist of testing the two-velocity formulation of \eqref{two-fluid-one-velocity-1d} in the variables $(r^{\pm},v^{\pm},w^{\pm})$. For smooth solutions these are obtained by adding $\kappa\nu$ times the gradient of the continuity equation to the momentum equation for \eqref{two-fluid-one-velocity-1d}, and applying the definitions \eqref{drift-velocities-definition}--\eqref{augmented-velocities-definition}, see \cite{BDZ}:
\begin{subequations}\label{two-fluid-one-velocity-kappa-formulation}
    \begin{align}
        \dell_{t}r^{\pm}&+\dive\left(r^{\pm}\left(v^{\pm}-\sqrt{\tfrac{\kappa}{1-\kappa}}w^{\pm}\right)\right)=0,\label{two-fluid-one-velocity-kappa-formulation-continuity}\\
        \dell_{t}\left(r^{\pm}w^{\pm}\right)&+\dive\left(r^{\pm}w^{\pm}\otimes \left(v^{\pm}-\sqrt{\tfrac{\kappa}{1-\kappa}}w^{\pm}\right)\right)\nonumber\\
        &+\nu\sqrt{\kappa}\dive\left(r^{\pm}\left(\mathbb{D}\left(\sqrt{1-\kappa}v^{\pm}\right)-\nabla\left(\sqrt{\kappa}w^{\pm}\right)\right)\right)-\nu\sqrt{\kappa\left(1-\kappa\right)}\dive\left(r^{\pm}\mathbb{A}v^{\pm}\right)=0,\label{two-fluid-one-velocity-kappa-formulation-w-equation}\\
        \dell_{t}\left(r^{\pm}v^{\pm}\right)&+\dive\left(r^{\pm}v^{\pm}\otimes\left(v^{\pm}-\sqrt{\tfrac{\kappa}{1-\kappa}}w^{\pm}\right)\right)+r^{\pm}p^{-\frac{1}{\gamma^{\pm}}}\nabla p\nonumber\\
        &-\nu\sqrt{1-\kappa}\dive\left(r^{\pm}\left(\mathbb{D}\left(\sqrt{1-\kappa}v^{\pm}\right)-\nabla\left(\sqrt{\kappa}w^{\pm}\right)\right)\right)-\nu\kappa\dive\left(r^{\pm}\mathbb{A}v^{\pm}\right)=0.\label{two-fluid-one-velocity-kappa-formulation-v-equation}
    \end{align}
\end{subequations}
For weak solutions they are obtained from Definition~\ref{weak-solution-definition} as follows.

\begin{lemma}[Weak augmented formulation]\label{augmented-weak-lemma}
Let $(r^{\pm},\Lambda^{\pm},\mathcal{T}^{\pm})$ be a global weak solution in the sense of Definition~\ref{weak-solution-definition}, with $v^{\pm},w^{\pm}$ as in \eqref{weak-vw-definitions}. Then, for every $\varphi\in C^{\infty}_{c}([0,T)\times\T;\mathbb{R}^{3})$,
\begin{align}
    &\ITT\left(m_{0}^{\pm}+\kappa\nu\nabla r_{0}^{\pm}\right)\cdot\varphi(0)\ dx+\int_{0}^{T}\ITT\left(\sqrt{r^{\pm}}\sqrt{r^{\pm}}v^{\pm}\cdot\dell_{s}\varphi+\left(\sqrt{r^{\pm}}v^{\pm}\otimes \Lambda^{\pm}\right)\mathrel{:}\nabla\varphi\right)dx\ ds\nonumber\\
    &-\int_{0}^{T}\ITT\left(\nu\sqrt{r^{\pm}}\left((1-\kappa)\mathcal{T}^{\pm,s}+\kappa\mathcal{T}^{\pm,a}\right)\mathrel{:}\nabla\varphi+2r^{\pm}p^{\frac{1}{2}-\frac{1}{\gamma^{\pm}}}\nabla \sqrt{p}\cdot\varphi\right)dx\ ds=0,\label{weak-v-equation}\\
    &\nu\sqrt{\kappa(1-\kappa)}\ITT\nabla r_{0}^{\pm}\cdot\varphi(0)\ dx\nonumber\\
    &+\int_{0}^{T}\ITT\left(\sqrt{r^{\pm}}\sqrt{r^{\pm}}w^{\pm}\cdot\dell_{s}\varphi+\left(\sqrt{r^{\pm}}w^{\pm}\otimes \Lambda^{\pm}\right)\mathrel{:}\nabla\varphi+\nu\sqrt{\kappa(1-\kappa)}\sqrt{r^{\pm}}\left(\mathcal{T}^{\pm}\right)^{\mathsf{t}}\mathrel{:}\nabla\varphi\right)dx\ ds=0.\label{weak-w-equation}
\end{align}
\end{lemma}
\begin{proof}
For each $i=1,2,3$ take $\psi=\dell_{i}\varphi_{i}$ in \eqref{weak-continuity} and sum over $i$. Integrating by parts in space,
\begin{align}
    &0=\ITT\nabla r_{0}^{\pm}\cdot\varphi(0)\ dx+\int_{0}^{T}\ITT\left(\nabla r^{\pm}\cdot\dell_{s}\varphi-\sqrt{r^{\pm}}\Lambda^{\pm}_{j}\dell_{i}\dell_{j}\varphi_{i}\right)dx\ ds\nonumber\\
    &=\ITT\nabla r_{0}^{\pm}\cdot\varphi(0)\ dx+\int_{0}^{T}\ITT\left(\nabla r^{\pm}\cdot\dell_{s}\varphi+\left(\sqrt{r^{\pm}}(\mathcal{T}^{\pm})^{\mathsf{t}}+2\nabla\sqrt{r^{\pm}}\otimes\Lambda^{\pm}\right)\mathrel{:}\nabla\varphi\right)dx\ ds\nonumber\\
    &=\ITT\nabla r_{0}^{\pm}\cdot\varphi(0)\ dx+\int_{0}^{T}\ITT\left(2\sqrt{r}^{\pm}\nabla \sqrt{r^{\pm}}\cdot\dell_{s}\varphi+\left(\sqrt{r^{\pm}}(\mathcal{T}^{\pm})^{\mathsf{t}}+2\nabla\sqrt{r^{\pm}}\otimes\Lambda^{\pm}\right)\mathrel{:}\nabla\varphi\right)dx\ ds.\label{augmented-weak-lemma-1}
\end{align}
Multiplying \eqref{augmented-weak-lemma-1} by $\nu\sqrt{\kappa(1-\kappa)}$ gives \eqref{weak-w-equation}. Then, multiplying \eqref{augmented-weak-lemma-1} by $\kappa\nu$ and adding the result to \eqref{weak-momentum} gives \eqref{weak-v-equation}.
\end{proof}

\subsection{Local Strong Solutions}\label{strong-section}
Let $T>0$ and let $s\geq4$ be an integer. By a strong solution of \eqref{two-fluid-one-velocity-1d} on $[0,T]$ we mean a pair $(\tilde{r}^{\pm},\tilde{u}^{\pm})$ with
\begin{align}
    &\tilde{r}^{\pm}\in C\left([0,T];H^{s}(\T)\right)\cap C^{1}\left([0,T];H^{s-1}(\T)\right),\quad \tilde{r}^{\pm}\geq r_{*}>0,\nonumber\\
    &\tilde{u}^{\pm}\in C\left([0,T];H^{s}(\T)\right)\cap L^{2}\left(0,T;H^{s+1}(\T)\right),\quad \dell_{t}\tilde{u}^{\pm}\in L^{2}\left(0,T;H^{s-1}(\T)\right),\label{strong-hyp}
\end{align}
satisfying \eqref{two-fluid-one-velocity-1d} almost everywhere on $[0,T]\times\T$. By the Sobolev embedding $H^{s}(\T)\subset W^{2,\infty}(\T)$ for $s\geq4$, such a solution satisfies
\begin{align}
    &\tilde{r}^{\pm}\in C\left([0,T];W^{2,\infty}(\T)\right),\quad \dell_{t}\tilde{r}^{\pm}\in C\left([0,T];W^{1,\infty}(\T)\right),\nonumber\\
    &\tilde{u}^{\pm}\in C\left([0,T];W^{2,\infty}(\T)\right),\quad \dell_{t}\tilde{u}^{\pm}\in L^{2}\left(0,T;W^{1,\infty}(\T)\right),\label{strong-hyp-consequences}
\end{align}
so that $\tilde{v}^{\pm}$ and $\tilde{w}^{\pm}$ defined by \eqref{drift-velocities-definition}--\eqref{augmented-velocities-definition} are in $C([0,T];W^{1,\infty}(\T))$ with time derivatives in $L^{2}(0,T;L^{\infty}(\T))$. These are the norms of the strong solution that enter the constants in Section~\ref{weak-strong-section}. By compactness of $[0,T]\times\T$ there is a constant $r^{*}$ with
\begin{align}
    0<r_{*}\leq\tilde{r}^{\pm}\leq r^{*},\quad \tilde{p}= \mathcal{P}\left(\tilde{r}^{+},\tilde{r}^{-}\right),\quad \tilde{r}^{+}\tilde{p}^{-\frac{1}{\gamma^{+}}}+\tilde{r}^{-}\tilde{p}^{-\frac{1}{\gamma^{-}}}=1,\label{tilde-w-r-p-defs}
\end{align}
and, since $\tilde{r}^{\pm}$ is separated from vacuum, by Lemma~\ref{pressure-lemma} $\tilde{p}$ has the regularity \eqref{strong-hyp-consequences} of $\tilde{r}^{\pm}$ and there are constants $p_{*},p^{*}$ with
\begin{align}
    0<p_{*}\leq \tilde{p}\leq p^{*}.\label{target-pressures-positivity}
\end{align}

Away from vacuum the viscosities $\nu\tilde{r}^{\pm}\geq\nu r_{*}$ are nondegenerate. Dividing \eqref{two-fluid-one-velocity-1d-momentum} by $\tilde{r}^{\pm}$, using \eqref{two-fluid-one-velocity-1d-continuity}, and expanding $\nabla\tilde{p}$ by \eqref{grad-p-identity} with $\dell=\nabla$, the system becomes
\begin{align}
    &\dell_{t}\tilde{r}^{\pm}+\tilde{u}^{\pm}\cdot\nabla\tilde{r}^{\pm}+\tilde{r}^{\pm}\dive\tilde{u}^{\pm}=0,\nonumber\\
    &\dell_{t}\tilde{u}^{\pm}+\left(\tilde{u}^{\pm}\cdot\nabla\right)\tilde{u}^{\pm}-\nu\dive\left(\mathbb{D}\tilde{u}^{\pm}\right)=\nu\left(\mathbb{D}\tilde{u}^{\pm}\right)\nabla\log{\tilde{r}^{\pm}}-\frac{\tilde{p}^{-\frac{1}{\gamma^{\pm}}}}{\Gamma\left(\tilde{r}^{+},\tilde{r}^{-}\right)}\left(\tilde{p}^{1-\frac{1}{\gamma^{+}}}\nabla\tilde{r}^{+}+\tilde{p}^{1-\frac{1}{\gamma^{-}}}\nabla\tilde{r}^{-}\right).\label{strong-system-nonconservative}
\end{align}
To construct local-in-time strong solutions in the sense of \eqref{strong-hyp}, we use a parabolic--transport iteration inspired by Valli~\cite{Valli82,Valli82corr}, see also the works of Nash~\cite{Nash62} and Matsumura--Nishida~\cite{MN80}.
\begin{theorem}[Local strong solutions]\label{strong-existence-theorem}
Let $\nu>0$, $\gamma^{\pm}>1$ and let $s\geq4$ be an integer. Let $\tilde{r}^{\pm}_{0},\tilde{u}^{\pm}_{0}\in H^{s}(\T)$ with $\min_{\T}\tilde{r}^{\pm}_{0}>0$. Then there is $T>0$, depending only on $\|\tilde{r}^{\pm}_{0}\|_{H^{s}(\T)}$, $\|\tilde{u}^{\pm}_{0}\|_{H^{s}(\T)}$ and $\min_{\T}\tilde{r}^{\pm}_{0}$, and a unique strong solution $(\tilde{r}^{\pm},\tilde{u}^{\pm})$ of \eqref{two-fluid-one-velocity-1d} on $[0,T]$ in the class \eqref{strong-hyp} with $(\tilde{r}^{\pm},\tilde{u}^{\pm})(0)=(\tilde{r}^{\pm}_{0},\tilde{u}^{\pm}_{0})$.
\end{theorem}

We briefly describe the iteration scheme in our setting, which closely follows \cite{Valli82,Valli82corr}. Let $\left(\tilde{r}^{\pm}_{0}(t),\tilde{u}^{\pm}_{0}(t)\right)\coloneqq\left(\tilde{r}^{\pm}_{0},\tilde{u}^{\pm}_{0}\right)$ for all $t$, and let $\tilde{p}_{n}\coloneqq\mathcal{P}\left(\tilde{r}^{+}_{n},\tilde{r}^{-}_{n}\right)$. Given $\left(\tilde{r}^{\pm}_{n},\tilde{u}^{\pm}_{n}\right)$, first $\tilde{u}^{\pm}_{n+1}$ solves the linear parabolic problem, with the lower-order viscous coefficient frozen at the initial density,
\begin{align}
    &\dell_{t}\tilde{u}^{\pm}_{n+1}-\nu\dive\left(\mathbb{D}\tilde{u}^{\pm}_{n+1}\right)-\nu\left(\mathbb{D}\tilde{u}^{\pm}_{n+1}\right)\nabla\log{\tilde{r}^{\pm}_{0}}=-\left(\tilde{u}^{\pm}_{n}\cdot\nabla\right)\tilde{u}^{\pm}_{n}+\nu\left(\mathbb{D}\tilde{u}^{\pm}_{n}\right)\left(\nabla\log{\tilde{r}^{\pm}_{n}}-\nabla\log{\tilde{r}^{\pm}_{0}}\right)\nonumber\\
    &-\frac{\tilde{p}_{n}^{-\frac{1}{\gamma^{\pm}}}}{\Gamma\left(\tilde{r}^{+}_{n},\tilde{r}^{-}_{n}\right)}\left(\tilde{p}_{n}^{1-\frac{1}{\gamma^{+}}}\nabla\tilde{r}^{+}_{n}+\tilde{p}_{n}^{1-\frac{1}{\gamma^{-}}}\nabla\tilde{r}^{-}_{n}\right),\quad \tilde{u}^{\pm}_{n+1}(0)=\tilde{u}^{\pm}_{0},\label{iteration-parabolic}
\end{align}
and then $\tilde{r}^{\pm}_{n+1}$ solves the linear transport problem
\begin{align}
    \dell_{t}\tilde{r}^{\pm}_{n+1}+\tilde{u}^{\pm}_{n+1}\cdot\nabla\tilde{r}^{\pm}_{n+1}=-\tilde{r}^{\pm}_{n}\dive\tilde{u}^{\pm}_{n+1},\quad \tilde{r}^{\pm}_{n+1}(0)=\tilde{r}^{\pm}_{0}.\label{iteration-transport}
\end{align}
There is $T_{1}>0$, depending only on $\|\tilde{r}^{\pm}_{0}\|_{H^{s}(\T)}$, $\|\tilde{u}^{\pm}_{0}\|_{H^{s}(\T)}$ and $\min_{\T}\tilde{r}^{\pm}_{0}$, such that for all $n\geq1$
\begin{align}
    \tfrac{1}{2}\min_{\T}\tilde{r}^{\pm}_{0}\leq\tilde{r}^{\pm}_{n}\leq2\max_{\T}\tilde{r}^{\pm}_{0}\quad\text{on }[0,T_{1}]\times\T,\label{iteration-density-bounds}
\end{align}
together with bounds on $\tilde{r}^{\pm}_{n}$ in $C([0,T_{1}];H^{s}(\T))$ and on $\tilde{u}^{\pm}_{n}$ in $C([0,T_{1}];H^{s}(\T))\cap L^{2}(0,T_{1};H^{s+1}(\T))$ uniform in $n\geq1$, so that the coefficients in \eqref{iteration-parabolic} are only ever evaluated on the compact set in \eqref{iteration-density-bounds}, on which $\mathcal{P}$ is smooth by Lemma~\ref{pressure-lemma}. These bounds and the convergence of the iteration are proved below, using the linear parabolic and transport estimates of \cite{Valli82}.

Theorem~A of \cite{Valli82} is stated for a single heat-conductive fluid governed by the density $\rho$, velocity $v$, and temperature $\theta$ in a bounded domain $\Omega$ with Dirichlet boundary conditions, with pressure $p$ and viscosity coefficients $\mu,\zeta$ satisfying
\begin{align}
    p=\bar{p}(\rho,\theta),\ \ \mu=\bar{\mu}(\rho,\theta,v),\ \ \zeta=\bar{\zeta}(\rho,\theta,v), \ \ \bar{p},\bar{\mu},\bar{\zeta}\in C^{3},\ \ \bar{\mu}\geq\mu_{1}>0,\ \ \bar{\zeta}\geq0,\label{valli-pressure-viscosity}
\end{align}
and initial data in $H^{3}(\Omega)$. Its proof uses an iteration scheme analogous to \eqref{iteration-parabolic}--\eqref{iteration-transport}. The adaptations underlying the estimates for \eqref{strong-system-nonconservative} are as follows.
\begin{enumerate}
    \item \emph{Absence of temperature field:} The temperature enters the velocity and density equations of \cite{Valli82} only through the constitutive functions. For $\bar{p}$ and $\bar{\mu}$ independent of $\theta$ these two equations decouple from the energy equation, which is dropped from the iteration together with its estimate.
    \item \emph{Two phases:} The iteration is run for both phases at once. At each step the two velocity equations \eqref{iteration-parabolic} are decoupled linear parabolic equations with the same principal part $\frac{\nu}{2}(\Delta+\nabla\dive)$ and phase-dependent lower-order coefficients on the left-hand side, and the phases interact only through the pressure term on the right-hand side of \eqref{iteration-parabolic}. This term is a smooth function of $(\tilde{r}^{+}_{n},\tilde{r}^{-}_{n})$ multiplying the gradients of both partial densities, by Lemma~\ref{pressure-lemma} and \eqref{iteration-density-bounds}, and is estimated in $L^{2}(0,T_{1};H^{s-1}(\T))$ as the term $\nabla\bar{p}(\rho_{n-1})/\rho_{n-1}$ is in \cite{Valli82}.
    \item \emph{Spatial domain:} In our case on the torus there is no boundary, so boundary conditions and compatibility conditions analogous to \cite[Remark~3.1]{Valli82} are unnecessary, and the linear parabolic and transport estimates used in \cite{Valli82} hold on $\T$ without change.
    \item \emph{Coefficients:} In the notation of \cite{Valli82} our viscosities are $\bar{\mu}(\tilde{r}^{+},\tilde{r}^{-})=\nu \tilde{r}^{\pm}/2$, $\bar{\zeta}(\tilde{r}^{+},\tilde{r}^{-})=\nu \tilde{r}^{\pm}/3$, and the pressure law is $\bar{p}(\tilde{r}^{+},\tilde{r}^{-})=\mathcal{P}(\tilde{r}^{+},\tilde{r}^{-})$ defined in \eqref{tilde-w-r-p-defs}. The strict positivity assumption for $\bar{\mu}$ and smoothness assumption for $\bar{p}$ given in \eqref{valli-pressure-viscosity} fail for our choices globally. However, they do hold on compact subsets of $\{r^{+}>0,\,r^{-}>0\}$, and thus one may modify $\nu r^{\pm}$ and $\mathcal{P}$ outside a neighbourhood of the set in \eqref{iteration-density-bounds} so that the hypotheses of \eqref{valli-pressure-viscosity} hold globally.
\end{enumerate}
We briefly indicate how the uniform bounds and the convergence of the iteration are obtained from these linear estimates. For brevity write $X^{k}=C([0,T_{1}];H^{k}(\T))$ and $Y^{k}=X^{k}\cap L^{2}(0,T_{1};H^{k+1}(\T))$. Suppose that $\tilde{r}^{\pm}_{n}$ and $\tilde{u}^{\pm}_{n}$ are bounded in $X^{s}$ and that \eqref{iteration-density-bounds} holds. Since $H^{s-1}(\T)$ is an algebra, the right-hand side of \eqref{iteration-parabolic} is bounded in $C([0,T_{1}];H^{s-1}(\T))$, hence in $L^{2}(0,T_{1};H^{s-1}(\T))$ with norm at most $C\sqrt{T_{1}}$. The parabolic estimate for \eqref{iteration-parabolic} then gives
\begin{align*}
    \left\|\tilde{u}^{\pm}_{n+1}\right\|_{Y^{s}}\leq C_{0}+C\sqrt{T_{1}},
\end{align*}
where $C_{0}>0$ is a constant depending only on the initial data. Next, the $H^{s}$ transport estimate for \eqref{iteration-transport} gives
\begin{align*}
    \left\|\tilde{r}^{\pm}_{n+1}\right\|_{X^{s}}\leq e^{C\sqrt{T_{1}}}\left(\left\|\tilde{r}^{\pm}_{0}\right\|_{H^{s}(\T)}+C\sqrt{T_{1}}\right).
\end{align*} 
Along characteristics the source in \eqref{iteration-transport} changes $\tilde{r}^{\pm}_{0}$ by at most $C\sqrt{T_{1}}$ in $L^{\infty}$, which preserves \eqref{iteration-density-bounds}. Taking $T_{1}$ small enough closes the induction.

For $n\geq1$ set $\delta r^{\pm}_{n}\coloneqq\tilde{r}^{\pm}_{n}-\tilde{r}^{\pm}_{n-1}$, $\delta u^{\pm}_{n}\coloneqq\tilde{u}^{\pm}_{n}-\tilde{u}^{\pm}_{n-1}$ and
\begin{align*}
    D_{n}\coloneqq\sum_{\pm}\left\|\delta r^{\pm}_{n}\right\|_{X^{s-1}},\quad V_{n}\coloneqq\sum_{\pm}\left\|\delta u^{\pm}_{n}\right\|_{Y^{s-1}}.
\end{align*}
Since $s-2>3/2$, the right-hand side of \eqref{iteration-parabolic} is locally Lipschitz from $H^{s-1}(\T)$ to $H^{s-2}(\T)$ on the set \eqref{iteration-density-bounds}, so the parabolic estimate for the difference of two consecutive iterates, which has zero initial data, gives
\begin{align*}
    V_{n+1}\leq C\sqrt{T_{1}}\left(D_{n}+V_{n}\right).
\end{align*}
The difference of two consecutive transport equations \eqref{iteration-transport} has source
\begin{align*}
    -\delta u^{\pm}_{n+1}\cdot\nabla\tilde{r}^{\pm}_{n}-\delta r^{\pm}_{n}\dive\tilde{u}^{\pm}_{n+1}-\tilde{r}^{\pm}_{n-1}\dive\delta u^{\pm}_{n+1},
\end{align*}
whose $L^{1}(0,T_{1};H^{s-1}(\T))$ norm is at most $C\left(\sqrt{T_{1}}V_{n+1}+T_{1}D_{n}\right)$, so that
\begin{align*}
    D_{n+1}\leq C\left(\sqrt{T_{1}}V_{n+1}+T_{1}D_{n}\right).
\end{align*}
For $T_{1}$ small the two estimates give a contraction for $D_{n}+V_{n}$. The limit solves \eqref{strong-system-nonconservative}, and inherits \eqref{iteration-density-bounds} and the uniform bounds by weak compactness. The velocity equation gives $\dell_{t}\tilde{u}^{\pm}\in L^{2}(0,T_{1};H^{s-1}(\T))$, so $\tilde{u}^{\pm}\in X^{s}$ by the Lions--Magenes lemma, the $H^{s}$ transport estimate gives $\tilde{r}^{\pm}\in X^{s}$, and the continuity equation gives $\dell_{t}\tilde{r}^{\pm}\in C([0,T_{1}];H^{s-1}(\T))$. This proves the existence part of Theorem~\ref{strong-existence-theorem}, with $T=T_{1}$. In particular $s=4$ suffices for \eqref{strong-hyp-consequences}, since $H^{4}(\T)\hookrightarrow W^{2,\infty}(\T)$ and $H^{3}(\T)\hookrightarrow W^{1,\infty}(\T)$.

We now prove uniqueness of strong solutions in the class \eqref{strong-hyp}.

\begin{proposition}[Uniqueness of strong solutions]\label{strong-uniqueness}
Two strong solutions of \eqref{two-fluid-one-velocity-1d} on $[0,T]$ in the class \eqref{strong-hyp} with the same initial data coincide on $[0,T]$.
\end{proposition}
\begin{proof}
Let $(r_{i}^{\pm},u_{i}^{\pm})$, $i=1,2$, be two such solutions, let $r_{*}\leq r_{i}^{\pm}\leq r^{*}$ for both, and set $\delta r^{\pm}\coloneqq r_{1}^{\pm}-r_{2}^{\pm}$, $\delta u^{\pm}\coloneqq u_{1}^{\pm}-u_{2}^{\pm}$. By \eqref{dr-H}, $r^{\pm}p^{-1/\gamma^{\pm}}\nabla p=r^{\pm}\nabla\left(\dell_{r^{\pm}}H(r^{+},r^{-})\right)$, so using \eqref{two-fluid-one-velocity-1d-continuity} the momentum equation \eqref{two-fluid-one-velocity-1d-momentum} reads
\begin{align*}
    r^{\pm}\left(\dell_{t}u^{\pm}+\left(u^{\pm}\cdot\nabla\right)u^{\pm}\right)+r^{\pm}\nabla\left(\dell_{r^{\pm}}H(r^{+},r^{-})\right)-\nu\dive\left(r^{\pm}\mathbb{D}u^{\pm}\right)=0.
\end{align*}
Taking the difference of the two continuity equations and of the two momentum equations in this form,
\begin{align}
    &\dell_{t}\delta r^{\pm}+\dive\left(r_{1}^{\pm}\delta u^{\pm}\right)+\dive\left(\delta r^{\pm}u_{2}^{\pm}\right)=0,\label{uniq-cont}\\
    &r_{1}^{\pm}\left(\dell_{t}\delta u^{\pm}+\left(u_{1}^{\pm}\cdot\nabla\right)\delta u^{\pm}\right)=-\delta r^{\pm}\left(\dell_{t}u_{2}^{\pm}+\left(u_{2}^{\pm}\cdot\nabla\right)u_{2}^{\pm}\right)-r_{1}^{\pm}\left(\delta u^{\pm}\cdot\nabla\right)u_{2}^{\pm}-\delta r^{\pm}\nabla\left(\dell_{r^{\pm}}H(r_{2}^{+},r_{2}^{-})\right)\nonumber\\
    &-r_{1}^{\pm}\nabla\left(\dell_{r^{\pm}}H(r_{1}^{+},r_{1}^{-})-\dell_{r^{\pm}}H(r_{2}^{+},r_{2}^{-})\right)+\nu\dive\left(r_{1}^{\pm}\mathbb{D}\delta u^{\pm}\right)+\nu\dive\left(\delta r^{\pm}\mathbb{D}u_{2}^{\pm}\right).\label{uniq-mom}
\end{align}
By Lemma~\ref{pressure-lemma}, $\dell_{r^{\pm}}H$ is smooth on $\{r^{+}+r^{-}>0\}$, so
\begin{align*}
    \left|\dell_{r^{\pm}}H(r_{1}^{+},r_{1}^{-})-\dell_{r^{\pm}}H(r_{2}^{+},r_{2}^{-})\right|\leq C(r_{*},r^{*},\gamma^{\pm})\left(\left|\delta r^{+}\right|+\left|\delta r^{-}\right|\right).
\end{align*}
Define
\begin{align*}
    Y(t)\coloneqq\sum_{\pm}\ITT\left(\left|\delta r^{\pm}\right|^{2}+r_{1}^{\pm}\left|\delta u^{\pm}\right|^{2}\right)dx.
\end{align*}
Multiplying \eqref{uniq-cont} by $\delta r^{\pm}$, and \eqref{uniq-mom} by $\delta u^{\pm}$, integrating by parts, we obtain the inequality
\begin{align*}
    \frac{d}{dt}Y+\frac{\nu r_{*}}{2}\sum_{\pm}\ITT\left|\nabla\delta u^{\pm}\right|^{2}dx\leq G\,Y,\quad G\coloneqq C\sum_{\pm}\left(1+\left\|\dell_{t}u_{2}^{\pm}\right\|_{L^{\infty}}+\left\|u_{2}^{\pm}\right\|_{W^{1,\infty}}^{2}+\sum_{i=1,2}\left\|r_{i}^{\pm}\right\|_{W^{1,\infty}}^{2}\right),
\end{align*}
where $C$ depends only on $r_{*},r^{*},\nu,\gamma^{\pm}$, and $G\in L^{1}(0,T)$ by \eqref{strong-hyp-consequences}. Since $Y(0)=0$, Gr\"onwall's inequality gives $Y\equiv0$ on $[0,T]$, that is $r_{1}^{\pm}=r_{2}^{\pm}$ and $u_{1}^{\pm}=u_{2}^{\pm}$.
\end{proof}
The existence argument above and Proposition~\ref{strong-uniqueness} together complete the proof of Theorem~\ref{strong-existence-theorem}.

Throughout the weak--strong uniqueness argument in Section~\ref{weak-strong-section}, $(\tilde{r}^{\pm},\tilde{u}^{\pm})$ is the strong solution of Theorem~\ref{strong-existence-theorem} on its interval of existence $[0,T]$, and the result compares any weak solution in the sense of Definition~\ref{weak-solution-definition} with it on that interval.

\subsection{Weak--Strong Uniqueness}\label{main-result-section}
Let $(r^{\pm},\Lambda^{\pm},\mathcal{T}^{\pm})$ be a global weak solution of \eqref{two-fluid-one-velocity-1d} in the sense of Definition~\ref{weak-solution-definition}, and let $(\tilde{r}^{\pm},\tilde{u}^{\pm})$ be a strong solution on $[0,T]$ in the sense of Section~\ref{strong-section}, with $\tilde{v}^{\pm},\tilde{w}^{\pm}$ defined as in \eqref{drift-velocities-definition}--\eqref{augmented-velocities-definition} and $\tilde{p}$ as in \eqref{tilde-w-r-p-defs}. We define the relative entropy
\begin{align}
    \mathcal{E}_{\kappa}\left(r^{\pm},v^{\pm},w^{\pm}|\tilde{r}^{\pm},\tilde{v}^{\pm},\tilde{w}^{\pm}\right)&=\frac{1}{2}\sum_{\pm}\ITT r^{\pm}\left(|v^{\pm}-\tilde{v}^{\pm}|^{2}+|w^{\pm}-\tilde{w}^{\pm}|^{2}\right)dx\nonumber\\
    &+\ITT\left(H\left(r^{+},r^{-}\right)-\sum_{\pm}\dell_{r^{\pm}}H\left(\tilde{r}^{+},\tilde{r}^{-}\right)\left(r^{\pm}-\tilde{r}^{\pm}\right)-H\left(\tilde{r}^{+},\tilde{r}^{-}\right)\right)dx,\label{new-kappa-entropy-functonal}
\end{align}
where $\dell_{r^{\pm}}H(\tilde{r}^{+},\tilde{r}^{-})=\frac{\gamma^{\pm}}{\gamma^{\pm}-1}\tilde{p}^{1-1/\gamma^{\pm}}$ by \eqref{dr-H}. We abbreviate to $\mathcal{E}_{\kappa}(t)$. The second integrand is nonnegative since $H$ is convex by Lemma~\ref{pressure-lemma}, item 5.

Correspondingly, we define the relative dissipation as
\begin{align}
    \mathcal{D}_{\kappa}\left(r^{\pm},\mathcal{T}^{\pm}|\tilde{r}^{\pm},\nabla\tilde{u}^{\pm}\right)&=\nu\sum_{\pm}\int_{0}^{t}\ITT\left(\left(1-\kappa\right)\left|\mathcal{T}^{\pm,s}-\mathcal{S}^{\pm,s}\right|^{2}+\kappa\left|\mathcal{T}^{\pm,a}-\mathcal{S}^{\pm,a}\right|^{2}\right)dx\ ds\nonumber\\
    &+\kappa\nu\int_{0}^{t}\ITT\Gamma\left(r^{+},r^{-}\right)p\left|\nabla\log{p}-\nabla\log{\tilde{p}}\right|^{2}dx\ ds,\label{kappa-relative-dissipation}
\end{align}
which we likewise abbreviate to $\mathcal{D}_{\kappa}(t)$. 

\begin{theorem}[Weak--strong uniqueness]\label{wsu}
Let $(r^{\pm},\Lambda^{\pm},\mathcal{T}^{\pm})$ be a global weak solution in the sense of Definition~\ref{weak-solution-definition} with data $(r_{0}^{\pm},m_{0}^{\pm})$, and let $(\tilde{r}^{\pm},\tilde{u}^{\pm})$ be a strong solution of \eqref{two-fluid-one-velocity-1d} on $[0,T]$ in the sense of Section~\ref{strong-section} with the same data. Then for almost every $t\in(0,T)$, $r^{\pm}(t)=\tilde{r}^{\pm}(t)$, $\Lambda^{\pm}(t)=\sqrt{\tilde{r}^{\pm}}\tilde{u}^{\pm}(t)$ and $\mathcal{T}^{\pm}(t)=\sqrt{\tilde{r}^{\pm}}\nabla\tilde{u}^{\pm}(t)$ almost everywhere in $\T$.
\end{theorem}

The theorem follows from the following proposition by Gr\"onwall's inequality.

\begin{proposition}\label{gronwall-prop}
Under the hypotheses of Theorem~\ref{wsu}, there is a function $G\in L^{1}(0,T)$, depending only on $p_{*},p^{*},r_{*},r^{*},\gamma^{\pm},\kappa,\nu$ and the norms of the strong solution in \eqref{strong-hyp-consequences}, such that for almost every $t\in(0,T)$
\begin{align}
    \mathcal{E}_{\kappa}(t)+\frac{1}{2}\mathcal{D}_{\kappa}(t)\leq\mathcal{E}_{\kappa}(0)+\int_{0}^{t}G(s)\,\mathcal{E}_{\kappa}(s)\,ds.\label{target}
\end{align}
\end{proposition}
Proposition~\ref{gronwall-prop} is proved in Section~\ref{weak-strong-section}, using the relative entropy inequality of Section~\ref{relative-section}. Assuming it, we conclude the proof of Theorem~\ref{wsu}.

\begin{proof}[Proof of Theorem~\ref{wsu}]
Since the weak and strong solutions have the same data, $\mathcal{E}_{\kappa}(0)=0$. Then, Gr\"onwall's inequality applied to \eqref{target} gives $\mathcal{E}_{\kappa}(t)=0$ and $\mathcal{D}_{\kappa}(t)=0$ for almost every $t$. For such $t$ we have the following.
\begin{enumerate}
    \item $\ITT r^{\pm}|w^{\pm}-\tilde{w}^{\pm}|^{2}dx=0$, and by \eqref{weak-vw-definitions} and $\tilde{w}^{\pm}=\nu\sqrt{\kappa(1-\kappa)}\nabla\log{\tilde{r}^{\pm}}$,
    \begin{align}
        \sqrt{r^{\pm}}\left(w^{\pm}-\tilde{w}^{\pm}\right)=2\nu\sqrt{\kappa(1-\kappa)}\,\sqrt{\tilde{r}^{\pm}}\,\nabla\sqrt{\frac{r^{\pm}}{\tilde{r}^{\pm}}},\label{w-f}
    \end{align}
    so $\nabla\sqrt{r^{\pm}/\tilde{r}^{\pm}}=0$ almost everywhere, hence $\sqrt{r^{\pm}/\tilde{r}^{\pm}}$ is constant in $x$ and $r^{\pm}=c^{\pm}\tilde{r}^{\pm}$. Both solutions conserve mass and have the same data, so $c^{\pm}=1$ and $r^{\pm}=\tilde{r}^{\pm}$. 
    \item $\ITT r^{\pm}|v^{\pm}-\tilde{v}^{\pm}|^{2}dx=0$ with $r^{\pm}=\tilde{r}^{\pm}\geq r_{*}$ gives $\sqrt{r^{\pm}}v^{\pm}=\sqrt{\tilde{r}^{\pm}}\tilde{v}^{\pm}$, so by \eqref{weak-vw-definitions} $\Lambda^{\pm}+2\kappa\nu\nabla\sqrt{\tilde{r}^{\pm}}=\sqrt{\tilde{r}^{\pm}}\tilde{u}^{\pm}+\kappa\nu\sqrt{\tilde{r}^{\pm}}\nabla\log{\tilde{r}^{\pm}}$, and the two gradient terms agree, so $\Lambda^{\pm}=\sqrt{\tilde{r}^{\pm}}\tilde{u}^{\pm}$.
    \item $\mathcal{D}_{\kappa}(t)=0$ gives $\mathcal{T}^{\pm,s}=\sqrt{r^{\pm}}\mathbb{D}\tilde{u}^{\pm}$ and $\mathcal{T}^{\pm,a}=\sqrt{r^{\pm}}\mathbb{A}\tilde{u}^{\pm}$, so $\mathcal{T}^{\pm}=\sqrt{r^{\pm}}\nabla\tilde{u}^{\pm}=\sqrt{\tilde{r}^{\pm}}\nabla\tilde{u}^{\pm}$.
\end{enumerate}
\end{proof}

\section{Preliminaries}\label{prelim-section}
\subsection{Pressure and Internal Energy}\label{pressure-section}
The common pressure couples the two momentum equations, while the two densities are transported by different velocity fields. The following lemma collects the properties of $\mathcal{P}$ and $H$ that are used in Sections~\ref{relative-section} and~\ref{weak-strong-section}.
\begin{lemma}\label{pressure-lemma}
Let $\gamma^{\pm}>1$. The map $\mathcal{P}$ in \eqref{alpha-pm-conditions} is well defined, and it is $C^{\infty}$ and positive on $\{r^{+}+r^{-}>0\}$. On this set, with $p=\mathcal{P}(r^{+},r^{-})$, the following hold.
\begin{enumerate}
    \item $0\leq r^{\pm}p^{-\frac{1}{\gamma^{\pm}}}\leq1$, and
    \begin{align}
        \left(r^{\pm}\right)^{\gamma^{\pm}}\leq p\leq 2^{\gamma^{+}}\left(r^{+}\right)^{\gamma^{+}}+2^{\gamma^{-}}\left(r^{-}\right)^{\gamma^{-}},\ \ \frac{p}{\max\{\gamma^{+}-1,\gamma^{-}-1\}}\leq H\leq\frac{p}{\min\{\gamma^{+}-1,\gamma^{-}-1\}}.\label{p-H-bounds}
    \end{align}
    In particular $\mathcal{P}$ and $H$ are continuous on $[0,\infty)^{2}$ with $\mathcal{P}(0,0)=H(0,0)=0$.
    \item The partial derivatives of $H$ depend on $(r^{+},r^{-})$ only through $p$,
    \begin{align}
        \dell_{r^{\pm}}H=\frac{\gamma^{\pm}}{\gamma^{\pm}-1}p^{1-\frac{1}{\gamma^{\pm}}}.\label{dr-H}
    \end{align}
    \item With $\Gamma$ as in \eqref{C-definition}, the derivative $\dell$ of $p$ with respect to space, time, or $r^{\pm}$ satisfies
    \begin{align}
        p^{1-\frac{1}{\gamma^{+}}}\dell r^{+}+p^{1-\frac{1}{\gamma^{-}}}\dell r^{-}=\Gamma\left(r^{+},r^{-}\right)\dell p.\label{grad-p-identity}
    \end{align}
    \item The internal energy $H$ satisfies
    \begin{align}
        r^{+}\dell_{r^{+}}H+r^{-}\dell_{r^{-}}H-H=p,\qquad \sum_{\pm}\nabla r^{\pm}\cdot\nabla\left(\dell_{r^{\pm}}H\right)=\Gamma\left(r^{+},r^{-}\right)p\left|\nabla\log{p}\right|^{2}.\label{H-legendre-identity}
    \end{align}
    \item $H$ is convex on $[0,\infty)^{2}$.
\end{enumerate}
\end{lemma}
\begin{proof}
For $(r^{+},r^{-})$ with $r^{+}+r^{-}>0$, the function $q\mapsto r^{+}q^{-1/\gamma^{+}}+r^{-}q^{-1/\gamma^{-}}-1$ is smooth and strictly decreasing on $(0,\infty)$, tends to $+\infty$ as $q\downarrow0$ and to $-1$ as $q\to\infty$, so it has exactly one zero $p=\mathcal{P}(r^{+},r^{-})>0$, at which its derivative is nonzero. The implicit function theorem gives $\mathcal{P}\in C^{\infty}(\{r^{+}+r^{-}>0\})$.

\noindent 1. By \eqref{alpha-pm-conditions} the two nonnegative numbers $r^{\pm}p^{-1/\gamma^{\pm}}$ sum to one, so each is at most one, which is the lower bound in \eqref{p-H-bounds}. One of them is at least $\frac{1}{2}$, so $p^{1/\gamma^{\pm}}\leq2r^{\pm}$ for that sign, which gives the upper bound. The bounds on $H$ follow from $H=\sum_{\pm}\frac{r^{\pm}p^{-1/\gamma^{\pm}}}{\gamma^{\pm}-1}p$ and \eqref{alpha-pm-conditions}.

\noindent 2. We note that
\begin{align*}
    \dell_{r^{\pm}}H&=\frac{1}{\gamma^{\pm}-1}p^{1-\frac{1}{\gamma^{\pm}}}+\frac{r^{\pm}}{\gamma^{\pm}-1}\left(1-\frac{1}{\gamma^{\pm}}\right)p^{-\frac{1}{\gamma^{\pm}}}\dell_{r^{\pm}}p+\frac{r^{\mp}}{\gamma^{\mp}-1}\left(1-\frac{1}{\gamma^{\mp}}\right)p^{-\frac{1}{\gamma^{\mp}}}\dell_{r^{\pm}}p\\
    &=\frac{1}{\gamma^{\pm}-1}p^{1-\frac{1}{\gamma^{\pm}}}+\left(\frac{r^{\pm}}{\gamma^{\pm}}p^{-\frac{1}{\gamma^{\pm}}}+\frac{r^{\mp}}{\gamma^{\mp}}p^{-\frac{1}{\gamma^{\mp}}}\right)\dell_{r^{\pm}}p.
\end{align*}
Implicitly differentiating \eqref{alpha-pm-conditions} and multiplying the result by $p$, we obtain
\begin{align*}
    p^{1-\frac{1}{\gamma^{\pm}}}-\left(\frac{r^{\pm}}{\gamma^{\pm}}p^{-\frac{1}{\gamma^{\pm}}}+\frac{r^{\mp}}{\gamma^{\mp}}p^{-\frac{1}{\gamma^{\mp}}}\right)\dell_{r^{\pm}}p=0.
\end{align*}
Substituting into the expression for $\dell_{r^{\pm}}H$ gives \eqref{dr-H}.

\noindent 3. Differentiating \eqref{alpha-pm-conditions} with respect to $\dell$ gives \eqref{grad-p-identity}.

\noindent 4. The first identity holds because $\frac{\gamma^{\pm}}{\gamma^{\pm}-1}-\frac{1}{\gamma^{\pm}-1}=1$. The second follows from \eqref{grad-p-identity} with $\dell=\nabla$ and $\nabla(\dell_{r^{\pm}}H)=p^{-1/\gamma^{\pm}}\nabla p$.

\noindent 5. By \eqref{grad-p-identity}, $\dell_{r^{\pm}}p=p^{1-\frac{1}{\gamma^{\pm}}}/\Gamma(r^{+},r^{-})$, so by \eqref{dr-H}
\begin{align*}
    \dell_{r^{\pm}}\dell_{r^{\pm}}H=p^{-\frac{1}{\gamma^{\pm}}}\dell_{r^{\pm}}p=\frac{p}{\Gamma\left(r^{+},r^{-}\right)}p^{-\frac{2}{\gamma^{\pm}}},\quad \dell_{r^{\mp}}\dell_{r^{\pm}}H=p^{-\frac{1}{\gamma^{\pm}}}\dell_{r^{\mp}}p=\frac{p}{\Gamma\left(r^{+},r^{-}\right)}p^{-\frac{1}{\gamma^{\pm}}}p^{-\frac{1}{\gamma^{\mp}}},
\end{align*}
so the Hessian of $H$ is given by
\begin{align*}
    \frac{p}{\Gamma(r^{+},r^{-})}\left(p^{-\frac{1}{\gamma^{+}}},p^{-\frac{1}{\gamma^{-}}}\right)\otimes\left(p^{-\frac{1}{\gamma^{+}}},p^{-\frac{1}{\gamma^{-}}}\right),
\end{align*}
which is positive semidefinite. Hence $H$ is convex on the convex set $\{r^{+}+r^{-}>0\}\cap[0,\infty)^{2}$, and by continuity on $[0,\infty)^{2}$.
\end{proof}

\section{The Relative Entropy Inequality}\label{relative-section}
Let $(r^{\pm},\Lambda^{\pm},\mathcal{T}^{\pm})$ be a weak solution of \eqref{two-fluid-one-velocity-1d}, and let $\tilde{r}^{\pm}$ and $\tilde{u}^{\pm}$ be of class \eqref{strong-hyp} (in this section they need not solve \eqref{two-fluid-one-velocity-1d}), with $\tilde{v}^{\pm},\tilde{w}^{\pm}$ defined as in \eqref{drift-velocities-definition}--\eqref{augmented-velocities-definition}, $\tilde{p}\coloneqq\mathcal{P}(\tilde{r}^{+},\tilde{r}^{-})\geq p_{*}>0$ as in \eqref{target-pressures-positivity}, and $\mathcal{S}^{\pm}$ as in \eqref{T-tilde-definition}. Let $\mathcal{E}_{\kappa}(t)$ be the relative entropy \eqref{new-kappa-entropy-functonal} and $\mathcal{D}_{\kappa}(t)$ the relative dissipation \eqref{kappa-relative-dissipation}. 
\begin{lemma}\label{relative-inequality-lemma}
    In the above setting, for almost every $t\in(0,T)$,
    \begin{align}
        &\mathcal{E}_{\kappa}(t)+\mathcal{D}_{\kappa}(t)\leq \mathcal{E}_{\kappa}(0)+\mathcal{R}_{\kappa}(t),\label{relative-inequality-lemma-statement}
    \end{align}
    where
    \begin{subequations}\label{relative-entropy-inequality-9}
    \begin{align}
        \mathcal{R}_{\kappa}(t)&=-\sum_{\pm}\int_{0}^{t}\ITT r^{\pm}\left(\left(v^{\pm}-\tilde{v}^{\pm}\right)\cdot\dell_{s}\tilde{v}^{\pm}+\left(w^{\pm}-\tilde{w}^{\pm}\right)\cdot\dell_{s}\tilde{w}^{\pm}\right)dx\ ds\label{R-time}\\
        &-\sum_{\pm}\int_{0}^{t}\ITT r^{\pm}\left(\left(v^{\pm}-\tilde{v}^{\pm}\right)\otimes u^{\pm}\mathrel{:}\nabla\tilde{v}^{\pm}+\left(w^{\pm}-\tilde{w}^{\pm}\right)\otimes u^{\pm}\mathrel{:}\nabla\tilde{w}^{\pm}\right)dx\ ds\label{R-convective}\\
        &-\sum_{\pm}\int_{0}^{t}\ITT\left(\left(r^{\pm}-\tilde{r}^{\pm}\right)\tilde{p}^{-\frac{1}{\gamma^{\pm}}}\dell_{s}\tilde{p}+r^{\pm}u^{\pm}\cdot\tilde{p}^{-\frac{1}{\gamma^{\pm}}}\nabla\tilde{p}-r^{\pm}p^{-\frac{1}{\gamma^{\pm}}}\nabla p\cdot\tilde{v}^{\pm}\right)dx\ ds\label{R-pressure}\\
        &-\nu\sum_{\pm}\int_{0}^{t}\ITT\left(\left(1-\kappa\right)\mathcal{S}^{\pm,s}\mathrel{:}\left(\mathcal{T}^{\pm,s}-\mathcal{S}^{\pm,s}\right)+\kappa\mathcal{S}^{\pm,a}\mathrel{:}\left(\mathcal{T}^{\pm,a}-\mathcal{S}^{\pm,a}\right)\right)dx\ ds\label{R-viscous}\\
        &+\kappa\nu\int_{0}^{t}\ITT\Gamma\left(r^{+},r^{-}\right)p\left|\nabla\log{\tilde{p}}\right|^{2}dx\ ds-2\kappa\nu\int_{0}^{t}\ITT\Gamma\left(r^{+},r^{-}\right)p\nabla\log{p}\cdot\nabla\log{\tilde{p}}\ dx\ ds.\label{R-p-gradient}
    \end{align}
    \end{subequations}
\end{lemma}
The identities below are obtained by testing \eqref{weak-continuity} against $\dell_{r^{\pm}}H(\tilde{r}^{+},\tilde{r}^{-})\eta_{\varepsilon}$ and $\frac{1}{2}\left(|\tilde{v}^{\pm}|^{2}+|\tilde{w}^{\pm}|^{2}\right)\eta_{\varepsilon}$, and \eqref{weak-v-equation}, \eqref{weak-w-equation} against $\tilde{v}^{\pm}\eta_{\varepsilon}$ and $\tilde{w}^{\pm}\eta_{\varepsilon}$, where $\eta_{\varepsilon}\in C^{\infty}_{c}([0,t))$ with $\eta_{\varepsilon}\to\mathbf{1}_{[0,t]}$ as $\varepsilon\to0$. These test functions are not smooth, but they are of class $C([0,T];W^{1,\infty}(\T))$ with time derivatives in $L^{2}(0,T;L^{\infty}(\T))$ by \eqref{strong-hyp-consequences}, which is sufficient by a standard density argument, since all coefficients in the weak formulation are integrable by \eqref{weak-regularity} and \eqref{pressure-conventions}. The resulting identities hold for almost every $t\in(0,T)$, and we restrict to the full-measure set of such $t$ at which \eqref{weak-kappa-entropy} also holds.
\begin{proof}
We first expand the relative entropy and the relative dissipation, and use the $\kappa$-entropy inequality to estimate the absolute entropy $E_{\kappa}(t)$. By the first identity of \eqref{H-legendre-identity} applied to $(\tilde{r}^{+},\tilde{r}^{-})$, 
\begin{align*}
    \sum_{\pm}\dell_{r^{\pm}}H\left(\tilde{r}^{+},\tilde{r}^{-}\right)\tilde{r}^{\pm}-H(\tilde{r}^{+},\tilde{r}^{-})=\tilde{p},
\end{align*}
so by the definition of $E_{\kappa}$ \eqref{kappa-entropy-functional},
\begin{align}
    \mathcal{E}_{\kappa}(t)&=E_{\kappa}(t)+\frac{1}{2}\sum_{\pm}\ITT r^{\pm}\left(|\tilde{v}^{\pm}|^{2}+|\tilde{w}^{\pm}|^{2}\right)dx-\sum_{\pm}\ITT r^{\pm}\left(v^{\pm}\cdot\tilde{v}^{\pm}+w^{\pm}\cdot\tilde{w}^{\pm}\right)dx\nonumber\\
    &-\sum_{\pm}\ITT r^{\pm}\dell_{r^{\pm}}H\left(\tilde{r}^{+},\tilde{r}^{-}\right)\ dx+\ITT\tilde{p}\ dx.\label{relative-entropy-inequality-1}
\end{align}
Expanding the squares in the relative dissipation \eqref{kappa-relative-dissipation} on the left-hand side of \eqref{relative-inequality-lemma-statement}, we obtain
\begin{align}
    &\left(1-\kappa\right)\left|\mathcal{T}^{\pm,s}-\mathcal{S}^{\pm,s}\right|^{2}+\kappa\left|\mathcal{T}^{\pm,a}-\mathcal{S}^{\pm,a}\right|^{2}=\left(1-\kappa\right)\left|\mathcal{T}^{\pm,s}\right|^{2}+\kappa\left|\mathcal{T}^{\pm,a}\right|^{2}\label{tensor-expansion}\\
    &-\left(\left(1-\kappa\right)\mathcal{T}^{\pm,s}\mathrel{:}\mathcal{S}^{\pm,s}+\kappa\mathcal{T}^{\pm,a}\mathrel{:}\mathcal{S}^{\pm,a}\right)-\left(\left(1-\kappa\right)\mathcal{S}^{\pm,s}\mathrel{:}\left(\mathcal{T}^{\pm,s}-\mathcal{S}^{\pm,s}\right)+\kappa\mathcal{S}^{\pm,a}\mathrel{:}\left(\mathcal{T}^{\pm,a}-\mathcal{S}^{\pm,a}\right)\right),\nonumber
\end{align}
and
\begin{align}
    \Gamma\left(r^{+},r^{-}\right)p\left|\nabla\log{p}-\nabla\log{\tilde{p}}\right|^{2}&=\Gamma\left(r^{+},r^{-}\right)p\left|\nabla\log{p}\right|^{2}+\Gamma\left(r^{+},r^{-}\right)p\left|\nabla\log{\tilde{p}}\right|^{2}\nonumber\\
    &-2\Gamma\left(r^{+},r^{-}\right)p\nabla\log{p}\cdot\nabla\log{\tilde{p}}.\label{pressure-dissipation-expansion}
\end{align}
Using the $\kappa$-entropy inequality \eqref{weak-kappa-entropy}, and \eqref{relative-entropy-inequality-1} at $t=0$ to express $E_{\kappa}(0)$ through $\mathcal{E}_{\kappa}(0)$, we obtain that 
\begin{align}
    &\mathcal{E}_{\kappa}(t)+\mathcal{D}_{\kappa}(t)\leq\mathcal{E}_{\kappa}(0)+\left[\frac{1}{2}\sum_{\pm}\ITT r^{\pm}\left(|\tilde{v}^{\pm}|^{2}+|\tilde{w}^{\pm}|^{2}\right)dx-\sum_{\pm}\ITT r^{\pm}\left(v^{\pm}\cdot\tilde{v}^{\pm}+w^{\pm}\cdot\tilde{w}^{\pm}\right)dx\right]_{0}^{t}\nonumber\\
    &-\left[\sum_{\pm}\ITT r^{\pm}\dell_{r^{\pm}}H\left(\tilde{r}^{+},\tilde{r}^{-}\right)\ dx\right]_{0}^{t}+\left[\ITT\tilde{p}\ dx\right]_{0}^{t}\nonumber\\
    &-\nu\sum_{\pm}\int_{0}^{t}\ITT\left(\left(1-\kappa\right)\mathcal{T}^{\pm,s}\mathrel{:}\mathcal{S}^{\pm,s}+\kappa\mathcal{T}^{\pm,a}\mathrel{:}\mathcal{S}^{\pm,a}\right)dx\ ds\nonumber\\
    &-\nu\sum_{\pm}\int_{0}^{t}\ITT\left(\left(1-\kappa\right)\mathcal{S}^{\pm,s}\mathrel{:}\left(\mathcal{T}^{\pm,s}-\mathcal{S}^{\pm,s}\right)+\kappa\mathcal{S}^{\pm,a}\mathrel{:}\left(\mathcal{T}^{\pm,a}-\mathcal{S}^{\pm,a}\right)\right)dx\ ds\nonumber\\
    &+\kappa\nu\int_{0}^{t}\ITT\Gamma\left(r^{+},r^{-}\right)p\left|\nabla\log{\tilde{p}}\right|^{2}dx\ ds-2\kappa\nu\int_{0}^{t}\ITT\Gamma\left(r^{+},r^{-}\right)p\nabla\log{p}\cdot\nabla\log{\tilde{p}}\ dx\ ds.\label{relative-entropy-inequality-2}
\end{align}
We note that by \eqref{strong-hyp}--\eqref{target-pressures-positivity} and Lemma~\ref{pressure-lemma}, $\tilde{p}$ is of class $C^{1}$ in time, so its integral can be differentiated directly. Using the closure $\sum_{\pm}\tilde{r}^{\pm}\tilde{p}^{-1/\gamma^{\pm}}=1$,
\begin{align*}
    \left[\ITT\tilde{p}\ dx\right]_{0}^{t}=\int_{0}^{t}\ITT\dell_{s}\tilde{p}\ dx\ ds=\sum_{\pm}\int_{0}^{t}\ITT\tilde{r}^{\pm}\tilde{p}^{-\frac{1}{\gamma^{\pm}}}\dell_{s}\tilde{p}\ dx\ ds.
\end{align*} 

Testing the continuity equation \eqref{weak-continuity} for $r^{\pm}$ against $\dell_{r^{\pm}}H(\tilde{r}^{+},\tilde{r}^{-})=\frac{\gamma^{\pm}}{\gamma^{\pm}-1}\tilde{p}^{1-1/\gamma^{\pm}}$, and using 
\begin{align*}
    \dell_{s}\left(\dell_{r^{\pm}}H(\tilde{r}^{+},\tilde{r}^{-})\right)=\tilde{p}^{-1/\gamma^{\pm}}\dell_{s}\tilde{p},\ \ \nabla\left(\dell_{r^{\pm}}H(\tilde{r}^{+},\tilde{r}^{-})\right)=\tilde{p}^{-1/\gamma^{\pm}}\nabla\tilde{p},
\end{align*}
we obtain
\begin{align}
    &-\left[\sum_{\pm}\ITT r^{\pm}\dell_{r^{\pm}}H\left(\tilde{r}^{+},\tilde{r}^{-}\right)\ dx\right]_{0}^{t}+\left[\ITT\tilde{p}\ dx\right]_{0}^{t}\nonumber\\
    &=-\sum_{\pm}\int_{0}^{t}\ITT\left(\left(r^{\pm}-\tilde{r}^{\pm}\right)\tilde{p}^{-\frac{1}{\gamma^{\pm}}}\dell_{s}\tilde{p}+r^{\pm}u^{\pm}\cdot\tilde{p}^{-\frac{1}{\gamma^{\pm}}}\nabla\tilde{p}\right)dx\ ds.\label{relative-entropy-inequality-2a}
\end{align}
For the remaining endpoint terms, we test the continuity equation \eqref{weak-continuity} with $\frac{1}{2}\left(|\tilde{v}^{\pm}|^{2}+|\tilde{w}^{\pm}|^{2}\right)$, and the weak equations \eqref{weak-v-equation}--\eqref{weak-w-equation} for $r^{\pm}v^{\pm}$ and $r^{\pm}w^{\pm}$ with $\tilde{v}^{\pm}$ and $\tilde{w}^{\pm}$ respectively. Combining the resulting identities gives
\begin{align}
    &\left[\frac{1}{2}\sum_{\pm}\ITT r^{\pm}\left(|\tilde{v}^{\pm}|^{2}+|\tilde{w}^{\pm}|^{2}\right)dx-\sum_{\pm}\ITT r^{\pm}\left(v^{\pm}\cdot\tilde{v}^{\pm}+w^{\pm}\cdot\tilde{w}^{\pm}\right)dx\right]_{0}^{t}\nonumber\\
    &=-\sum_{\pm}\int_{0}^{t}\ITT r^{\pm}\left(\left(v^{\pm}-\tilde{v}^{\pm}\right)\cdot\dell_{s}\tilde{v}^{\pm}+\left(w^{\pm}-\tilde{w}^{\pm}\right)\cdot\dell_{s}\tilde{w}^{\pm}\right)dx\ ds\nonumber\\
    &-\sum_{\pm}\int_{0}^{t}\ITT r^{\pm}\left(\left(v^{\pm}-\tilde{v}^{\pm}\right)\otimes u^{\pm}\mathrel{:}\nabla\tilde{v}^{\pm}+\left(w^{\pm}-\tilde{w}^{\pm}\right)\otimes u^{\pm}\mathrel{:}\nabla\tilde{w}^{\pm}\right)dx\ ds\nonumber\\
    &+\nu\sum_{\pm}\int_{0}^{t}\ITT\left(\sqrt{r^{\pm}}\left((1-\kappa)\mathcal{T}^{\pm,s}+\kappa\mathcal{T}^{\pm,a}\right)\mathrel{:}\nabla\tilde{v}^{\pm}-\sqrt{\kappa(1-\kappa)}\sqrt{r^{\pm}}\left(\mathcal{T}^{\pm}\right)^{\mathsf{t}}\mathrel{:}\nabla\tilde{w}^{\pm}\right)dx\ ds\nonumber\\
    &+\sum_{\pm}\int_{0}^{t}\ITT r^{\pm}p^{-\frac{1}{\gamma^{\pm}}}\nabla p\cdot\tilde{v}^{\pm}\ dx\ ds.\label{relative-entropy-inequality-3}
\end{align}
By \eqref{symmetric-antisymmetric-identities}, $\sqrt{r^{\pm}}(\mathcal{T}^{\pm})^{\mathsf{t}}\mathrel{:}\nabla\tilde{w}^{\pm}=\sqrt{r^{\pm}}\mathcal{T}^{\pm,s}\mathrel{:}\nabla\tilde{w}^{\pm}$ and $\mathcal{T}^{\pm,a}\mathrel{:}\nabla\tilde{v}^{\pm}=\mathcal{T}^{\pm,a}\mathrel{:}\mathbb{A}\tilde{v}^{\pm}$, then by \eqref{two-velocity-identities} and \eqref{T-tilde-definition} we have
\begin{align}
    \sqrt{r^{\pm}}\left(\left(1-\kappa\right)\mathcal{T}^{\pm,s}\mathrel{:}\left(\mathbb{D}\tilde{v}^{\pm}-\sqrt{\tfrac{\kappa}{1-\kappa}}\nabla\tilde{w}^{\pm}\right)+\kappa\mathcal{T}^{\pm,a}\mathrel{:}\mathbb{A}\tilde{v}^{\pm}\right)=\left(1-\kappa\right)\mathcal{T}^{\pm,s}\mathrel{:}\mathcal{S}^{\pm,s}+\kappa\mathcal{T}^{\pm,a}\mathrel{:}\mathcal{S}^{\pm,a}.\label{relative-entropy-inequality-4}
\end{align}
Substituting \eqref{relative-entropy-inequality-2a} and \eqref{relative-entropy-inequality-3}, using \eqref{relative-entropy-inequality-4} for the latter, into \eqref{relative-entropy-inequality-2}, gives \eqref{relative-inequality-lemma-statement} with $\mathcal{R}_{\kappa}$ as in \eqref{relative-entropy-inequality-9}. 
\end{proof}

\section{Weak--Strong Uniqueness}\label{weak-strong-section}
Throughout this section, $C$ denotes a constant depending only on $p_{*},p^{*},r_{*},r^{*},\gamma^{\pm},\kappa,\nu$, whose value may change from line to line, and $\delta\in(0,1]$ is a parameter that is fixed in Section~\ref{sec:assemble}.

Let $(\tilde{r}^{\pm},\tilde{u}^{\pm})$ be a strong solution of \eqref{two-fluid-one-velocity-1d} on $[0,T]$ in the sense of Section~\ref{strong-section}, with $\tilde{v}^{\pm},\tilde{w}^{\pm}$ given by \eqref{drift-velocities-definition}--\eqref{augmented-velocities-definition}, and $\tilde{p}$, $p_{*}$, $p^{*}$ as in \eqref{tilde-w-r-p-defs}--\eqref{target-pressures-positivity}. Taking the spatial gradient of \eqref{two-fluid-one-velocity-1d-continuity} for the strong solution gives
\begin{align}
    \dell_{t}\left(\tilde{r}^{\pm}\nabla\log{\tilde{r}^{\pm}}\right)+\dive\left(\tilde{r}^{\pm}\nabla\log{\tilde{r}^{\pm}}\otimes\tilde{u}^{\pm}\right)+\dive\left(\tilde{r}^{\pm}\left(\nabla\tilde{u}^{\pm}\right)^{\mathsf{t}}\right)=0.\label{BD-cont}
\end{align}
Dividing \eqref{BD-cont} by $\tilde{r}^{\pm}$ and using \eqref{two-fluid-one-velocity-1d-continuity} gives
\begin{align*}
    \dell_{t}\nabla\log{\tilde{r}^{\pm}}+\left(\tilde{u}^{\pm}\cdot\nabla\right)\nabla\log{\tilde{r}^{\pm}}+\frac{1}{\tilde{r}^{\pm}}\dive\left(\tilde{r}^{\pm}\left(\nabla\tilde{u}^{\pm}\right)^{\mathsf{t}}\right)=0.
\end{align*}
Multiplying this by $\nu\sqrt{\kappa(1-\kappa)}$ gives the equation for $\tilde{w}^{\pm}$. Adding $\kappa\nu$ times it to \eqref{two-fluid-one-velocity-1d-momentum} divided by $\tilde{r}^{\pm}$, and using $\left(\nabla\tilde{u}^{\pm}\right)^{\mathsf{t}}=\mathbb{D}\tilde{u}^{\pm}-\mathbb{A}\tilde{u}^{\pm}$, gives the equation for $\tilde{v}^{\pm}$. In non-conservative form these read
\begin{subequations}\label{tilde-two-fluid-one-velocity-kappa-formulation}
    \begin{align}
        &\dell_{t}\tilde{v}^{\pm}+\left(\tilde{u}^{\pm}\cdot\nabla\right)\tilde{v}^{\pm}+\tilde{p}^{-\frac{1}{\gamma^{\pm}}}\nabla\tilde{p}-\frac{\nu}{\tilde{r}^{\pm}}\dive\left(\tilde{r}^{\pm}\left(\left(1-\kappa\right)\mathbb{D}\tilde{u}^{\pm}+\kappa\mathbb{A}\tilde{u}^{\pm}\right)\right)=0,\label{tilde-two-fluid-one-velocity-kappa-formulation-v-equation}\\
        &\dell_{t}\tilde{w}^{\pm}+\left(\tilde{u}^{\pm}\cdot\nabla\right)\tilde{w}^{\pm}+\frac{\nu\sqrt{\kappa\left(1-\kappa\right)}}{\tilde{r}^{\pm}}\dive\left(\tilde{r}^{\pm}\left(\nabla\tilde{u}^{\pm}\right)^{\mathsf{t}}\right)=0.\label{tilde-two-fluid-one-velocity-kappa-formulation-w-equation}
    \end{align}
\end{subequations}
\begin{lemma}\label{relative-inequality-lemma-2}
    Let $(r^{\pm},\Lambda^{\pm},\mathcal{T}^{\pm})$ be a global weak solution in the sense of Definition~\ref{weak-solution-definition}, and let $(\tilde{r}^{\pm},\tilde{u}^{\pm})$ be as above. Then, for almost every $t\in(0,T)$,
    \begin{align}
        \mathcal{E}_{\kappa}(t)+\mathcal{D}_{\kappa}(t)\leq \mathcal{E}_{\kappa}(0)+\mathcal{Q}_{\kappa}(t),\label{relative-inequality-lemma-statement-2}
    \end{align}
    where $\mathcal{Q}_{\kappa}(t)$ is given by
    \begin{subequations}\label{relative-entropy-final}
    \begin{align}
       \mathcal{Q}_{\kappa}(t)= &-\sum_{\pm}\int_{0}^{t}\ITT r^{\pm}\left(\left(v^{\pm}-\tilde{v}^{\pm}\right)\otimes\left(u^{\pm}-\tilde{u}^{\pm}\right)\mathrel{:}\nabla\tilde{v}^{\pm}+\left(w^{\pm}-\tilde{w}^{\pm}\right)\otimes\left(u^{\pm}-\tilde{u}^{\pm}\right)\mathrel{:}\nabla\tilde{w}^{\pm}\right)dx\ ds\label{Q-convective}\\
        &+\frac{1}{\sqrt{\kappa\left(1-\kappa\right)}}\sum_{\pm}\int_{0}^{t}\ITT r^{\pm}\left(\left(1-\kappa\right)\mathbb{D}\tilde{u}^{\pm}+\kappa\mathbb{A}\tilde{u}^{\pm}\right)\mathrel{:}\left(u^{\pm}-\tilde{u}^{\pm}\right)\otimes\left(w^{\pm}-\tilde{w}^{\pm}\right)dx\ ds\label{Q-viscous}\\
        &-\sum_{\pm}\int_{0}^{t}\ITT\left(r^{\pm}-\tilde{r}^{\pm}\right)\tilde{p}^{-\frac{1}{\gamma^{\pm}}}\dell_{s}\tilde{p}\ dx\ ds\label{Q-time}\\
        &+\sum_{\pm}\int_{0}^{t}\ITT\tilde{u}^{\pm}\cdot\left(r^{\pm}p^{-\frac{1}{\gamma^{\pm}}}\nabla p-r^{\pm}\tilde{p}^{-\frac{1}{\gamma^{\pm}}}\nabla\tilde{p}\right)dx\ ds\label{Q-transport}\\
        &+\sqrt{\frac{\kappa}{1-\kappa}}\sum_{\pm}\int_{0}^{t}\ITT r^{\pm}p^{-\frac{1}{\gamma^{\pm}}}\nabla p\cdot\tilde{w}^{\pm}\ dx\ ds\label{Q-drift-weak}\\
        &-\sqrt{\frac{\kappa}{1-\kappa}}\sum_{\pm}\int_{0}^{t}\ITT r^{\pm}\left(\tilde{w}^{\pm}-w^{\pm}\right)\cdot\tilde{p}^{-\frac{1}{\gamma^{\pm}}}\nabla\tilde{p}\ dx\ ds\label{Q-drift-strong}\\
        &+\kappa\nu\int_{0}^{t}\ITT\Gamma\left(r^{+},r^{-}\right)p\left|\nabla\log{\tilde{p}}\right|^{2}dx\ ds-2\kappa\nu\int_{0}^{t}\ITT\Gamma\left(r^{+},r^{-}\right)p\nabla\log{p}\cdot\nabla\log{\tilde{p}}\ dx\ ds.\label{Q-p-gradient}
    \end{align}
    \end{subequations}
\end{lemma}
\begin{proof}
We start from Lemma~\ref{relative-inequality-lemma} and rewrite $\mathcal{R}_{\kappa}$. Multiply \eqref{tilde-two-fluid-one-velocity-kappa-formulation-v-equation} by $r^{\pm}(\tilde{v}^{\pm}-v^{\pm})$ and \eqref{tilde-two-fluid-one-velocity-kappa-formulation-w-equation} by $r^{\pm}(\tilde{w}^{\pm}-w^{\pm})$. This gives that \eqref{R-time} equals
\begin{subequations}\label{relative-entropy-inequality-14}
\begin{align}
    &\sum_{\pm}\int_{0}^{t}\ITT r^{\pm}\left(\left(\tilde{v}^{\pm}-v^{\pm}\right)\cdot\dell_{s}\tilde{v}^{\pm}+\left(\tilde{w}^{\pm}-w^{\pm}\right)\cdot\dell_{s}\tilde{w}^{\pm}\right)dx\ ds\nonumber\\
    &=-\sum_{\pm}\int_{0}^{t}\ITT r^{\pm}\left(\left(\tilde{v}^{\pm}-v^{\pm}\right)\otimes\tilde{u}^{\pm}\mathrel{:}\nabla\tilde{v}^{\pm}+\left(\tilde{w}^{\pm}-w^{\pm}\right)\otimes\tilde{u}^{\pm}\mathrel{:}\nabla\tilde{w}^{\pm}\right)dx\ ds\label{R14-convective}\\
    &-\sum_{\pm}\int_{0}^{t}\ITT r^{\pm}\left(\tilde{v}^{\pm}-v^{\pm}\right)\cdot\tilde{p}^{-\frac{1}{\gamma^{\pm}}}\nabla\tilde{p}\ dx\ ds\label{R14-pressure}\\
    &+\nu\sum_{\pm}\int_{0}^{t}\ITT\frac{r^{\pm}}{\tilde{r}^{\pm}}\left(\tilde{v}^{\pm}-v^{\pm}\right)\cdot\dive\left(\tilde{r}^{\pm}\left(\left(1-\kappa\right)\mathbb{D}\tilde{u}^{\pm}+\kappa\mathbb{A}\tilde{u}^{\pm}\right)\right)dx\ ds\label{R14-viscous-v}\\
    &-\nu\sqrt{\kappa\left(1-\kappa\right)}\sum_{\pm}\int_{0}^{t}\ITT\frac{r^{\pm}}{\tilde{r}^{\pm}}\left(\tilde{w}^{\pm}-w^{\pm}\right)\cdot\dive\left(\tilde{r}^{\pm}\left(\nabla\tilde{u}^{\pm}\right)^{\mathsf{t}}\right)dx\ ds.\label{R14-viscous-w}
\end{align}
\end{subequations}
Adding \eqref{R14-convective} to \eqref{R-convective} gives
\begin{align}
    -\sum_{\pm}\int_{0}^{t}\ITT r^{\pm}\left(\left(v^{\pm}-\tilde{v}^{\pm}\right)\otimes\left(u^{\pm}-\tilde{u}^{\pm}\right)\mathrel{:}\nabla\tilde{v}^{\pm}+\left(w^{\pm}-\tilde{w}^{\pm}\right)\otimes\left(u^{\pm}-\tilde{u}^{\pm}\right)\mathrel{:}\nabla\tilde{w}^{\pm}\right)dx\ ds,\label{relative-entropy-inequality-15}
\end{align}
which is \eqref{Q-convective}.

Next, for \eqref{R14-viscous-v} and \eqref{R14-viscous-w}, $\tilde{v}^{\pm}-v^{\pm}=(\tilde{u}^{\pm}-u^{\pm})+\sqrt{\frac{\kappa}{1-\kappa}}\,(\tilde{w}^{\pm}-w^{\pm})$, write
\begin{align*}
    &\nu\sum_{\pm}\int_{0}^{t}\ITT\frac{r^{\pm}}{\tilde{r}^{\pm}}\left(\tilde{v}^{\pm}-v^{\pm}\right)\cdot\dive\left(\tilde{r}^{\pm}\left(\left(1-\kappa\right)\mathbb{D}\tilde{u}^{\pm}+\kappa\mathbb{A}\tilde{u}^{\pm}\right)\right)dx\ ds\nonumber\\
    &-\nu\sqrt{\kappa\left(1-\kappa\right)}\sum_{\pm}\int_{0}^{t}\ITT\frac{r^{\pm}}{\tilde{r}^{\pm}}\left(\tilde{w}^{\pm}-w^{\pm}\right)\cdot\dive\left(\tilde{r}^{\pm}\left(\nabla\tilde{u}^{\pm}\right)^{\mathsf{t}}\right)dx\ ds\nonumber\\
    &=\nu\sum_{\pm}\int_{0}^{t}\ITT\frac{r^{\pm}}{\tilde{r}^{\pm}}\left(\tilde{u}^{\pm}-u^{\pm}\right)\cdot\dive\left(\tilde{r}^{\pm}\left(\left(1-\kappa\right)\mathbb{D}\tilde{u}^{\pm}+\kappa\mathbb{A}\tilde{u}^{\pm}\right)\right)dx\ ds\nonumber\\
    &+\nu\sqrt{\frac{\kappa}{1-\kappa}}\sum_{\pm}\int_{0}^{t}\ITT\frac{r^{\pm}}{\tilde{r}^{\pm}}\left(\tilde{w}^{\pm}-w^{\pm}\right)\cdot\dive\left(\tilde{r}^{\pm}\left(\left(1-\kappa\right)\mathbb{D}\tilde{u}^{\pm}+\kappa\mathbb{A}\tilde{u}^{\pm}\right)-(1-\kappa)\tilde{r}^{\pm}\left(\nabla\tilde{u}^{\pm}\right)^{\mathsf{t}}\right)dx\ ds.
\end{align*}
Since $(1-\kappa)\mathbb{D}\tilde{u}+\kappa\mathbb{A}\tilde{u}-(1-\kappa)(\nabla\tilde{u})^{\mathsf{t}}=\mathbb{A}\tilde{u}$, this becomes
\begin{align*}
    &\nu\sum_{\pm}\int_{0}^{t}\ITT\frac{r^{\pm}}{\tilde{r}^{\pm}}\left(\tilde{u}^{\pm}-u^{\pm}\right)\cdot\dive\left(\tilde{r}^{\pm}\left(\left(1-\kappa\right)\mathbb{D}\tilde{u}^{\pm}+\kappa\mathbb{A}\tilde{u}^{\pm}\right)\right)dx\ ds\\
    &+\nu\sqrt{\frac{\kappa}{1-\kappa}}\sum_{\pm}\int_{0}^{t}\ITT\frac{r^{\pm}}{\tilde{r}^{\pm}}\left(\tilde{w}^{\pm}-w^{\pm}\right)\cdot\dive\left(\tilde{r}^{\pm}\mathbb{A}\tilde{u}^{\pm}\right)dx\ ds.
\end{align*}
We integrate both by parts. By \eqref{w-f},
\begin{align*}
    \frac{r^{\pm}}{\tilde{r}^{\pm}}\left(\tilde{w}^{\pm}-w^{\pm}\right)=-\nu\sqrt{\kappa\left(1-\kappa\right)}\,\frac{2\sqrt{r^{\pm}}\nabla\sqrt{r^{\pm}}-r^{\pm}\nabla\log{\tilde{r}^{\pm}}}{\tilde{r}^{\pm}}=-\nu\sqrt{\kappa\left(1-\kappa\right)}\nabla\left(\frac{r^{\pm}}{\tilde{r}^{\pm}}\right),
\end{align*}
so the second integral is a gradient integrated against $\dive(\tilde{r}^{\pm}\mathbb{A}\tilde{u}^{\pm})$. After integrating by parts, this vanishes since $\operatorname{div}\operatorname{div}$ of an antisymmetric matrix field is zero. For the first integral, $\frac{r^{\pm}}{\tilde{r}^{\pm}}(\tilde{u}^{\pm}-u^{\pm})=\frac{1}{\tilde{r}^{\pm}}(r^{\pm}\tilde{u}^{\pm}-\sqrt{r^{\pm}}\Lambda^{\pm})$, and by \eqref{weak-compatibility}, \eqref{T-tilde-definition} and \eqref{w-f},
\begin{align*}
    \nabla\left(\frac{r^{\pm}}{\tilde{r}^{\pm}}\left(\tilde{u}^{\pm}-u^{\pm}\right)\right)=\frac{\sqrt{r^{\pm}}}{\tilde{r}^{\pm}}\left(\mathcal{S}^{\pm}-\mathcal{T}^{\pm}\right)+\frac{\left(\sqrt{r^{\pm}}\tilde{u}^{\pm}-\Lambda^{\pm}\right)\otimes\sqrt{r^{\pm}}\left(w^{\pm}-\tilde{w}^{\pm}\right)}{\tilde{r}^{\pm}\nu\sqrt{\kappa\left(1-\kappa\right)}}.
\end{align*}
Integrating by parts, and using \eqref{T-tilde-definition} together with the fact that a symmetric matrix contracted with any matrix sees only its symmetric part, and likewise for antisymmetric matrices, the first integral becomes
\begin{align}
    &\nu\sum_{\pm}\int_{0}^{t}\ITT\left(\left(1-\kappa\right)\mathcal{S}^{\pm,s}\mathrel{:}\left(\mathcal{T}^{\pm,s}-\mathcal{S}^{\pm,s}\right)+\kappa\mathcal{S}^{\pm,a}\mathrel{:}\left(\mathcal{T}^{\pm,a}-\mathcal{S}^{\pm,a}\right)\right)dx\ ds\nonumber\\
    &+\frac{1}{\sqrt{\kappa\left(1-\kappa\right)}}\sum_{\pm}\int_{0}^{t}\ITT r^{\pm}\left(\left(1-\kappa\right)\mathbb{D}\tilde{u}^{\pm}+\kappa\mathbb{A}\tilde{u}^{\pm}\right)\mathrel{:}\left(u^{\pm}-\tilde{u}^{\pm}\right)\otimes\left(w^{\pm}-\tilde{w}^{\pm}\right)dx\ ds.\label{relative-entropy-inequality-15a}
\end{align}
The first line of \eqref{relative-entropy-inequality-15a} cancels \eqref{R-viscous}, and the second line is \eqref{Q-viscous}.

What remains of \eqref{relative-entropy-inequality-9} and \eqref{relative-entropy-inequality-14} are the pressure terms \eqref{R-pressure}, \eqref{R-p-gradient} and \eqref{R14-pressure}. Writing $\tilde{v}^{\pm}=\tilde{u}^{\pm}+\sqrt{\kappa/(1-\kappa)}\,\tilde{w}^{\pm}$ in the $r^{\pm}p^{-\frac{1}{\gamma^{\pm}}}\nabla p\cdot\tilde{v}^{\pm}$ term of \eqref{R-pressure}, and $\tilde{v}^{\pm}-v^{\pm}=(\tilde{u}^{\pm}-u^{\pm})+\sqrt{\kappa/(1-\kappa)}\,(\tilde{w}^{\pm}-w^{\pm})$ in \eqref{R14-pressure}, the $r^{\pm}u^{\pm}\cdot\tilde{p}^{-1/\gamma^{\pm}}\nabla\tilde{p}$ terms cancel and the pressure terms are
\begin{align*}
    &-\sum_{\pm}\int_{0}^{t}\ITT\left(r^{\pm}-\tilde{r}^{\pm}\right)\tilde{p}^{-\frac{1}{\gamma^{\pm}}}\dell_{s}\tilde{p}\ dx\ ds+\sum_{\pm}\int_{0}^{t}\ITT\tilde{u}^{\pm}\cdot\left(r^{\pm}p^{-\frac{1}{\gamma^{\pm}}}\nabla p-r^{\pm}\tilde{p}^{-\frac{1}{\gamma^{\pm}}}\nabla\tilde{p}\right)dx\ ds\\
    &+\sqrt{\frac{\kappa}{1-\kappa}}\sum_{\pm}\int_{0}^{t}\ITT\left(r^{\pm}p^{-\frac{1}{\gamma^{\pm}}}\nabla p\cdot\tilde{w}^{\pm}-r^{\pm}\left(\tilde{w}^{\pm}-w^{\pm}\right)\cdot\tilde{p}^{-\frac{1}{\gamma^{\pm}}}\nabla\tilde{p}\right)dx\ ds\nonumber\\
    &+\kappa\nu\int_{0}^{t}\ITT\Gamma\left(r^{+},r^{-}\right)p\left|\nabla\log{\tilde{p}}\right|^{2}dx\ ds-2\kappa\nu\int_{0}^{t}\ITT\Gamma\left(r^{+},r^{-}\right)p\nabla\log{p}\cdot\nabla\log{\tilde{p}}\ dx\ ds.
\end{align*}
The first two integrals on the top line are \eqref{Q-time} and \eqref{Q-transport}, and the last two lines are \eqref{Q-drift-weak}--\eqref{Q-p-gradient}. Together with \eqref{relative-entropy-inequality-15} and \eqref{relative-entropy-inequality-15a}, this accounts for every line of \eqref{relative-entropy-inequality-9} and \eqref{relative-entropy-inequality-14}, and gives \eqref{relative-inequality-lemma-statement-2}.
\end{proof}

\subsection{Essential and Residual Sets}\label{estimates-section}
We give the proof of Proposition~\ref{gronwall-prop} in Sections~\ref{sec:prelim}--\ref{sec:assemble}. We split $\T$ into the essential and residual sets with respect to the pressure $p$,
\begin{align}
    \Omega_{ess}(s)\coloneqq\left\{x\in\T\ :\ \tfrac{p_{*}}{2}\leq p(s,x)\leq 2p^{*}\right\},\quad \Omega_{res}(s)\coloneqq\T\setminus\Omega_{ess}(s),\label{ess-res}
\end{align}
and for a function $h$ of $(s,x)$ we write
\begin{align*}
    h=h^{ess}+h^{res},\quad h^{ess}\coloneqq h\,\mathbf{1}_{\Omega_{ess}(s)},\quad h^{res}\coloneqq h\,\mathbf{1}_{\Omega_{res}(s)}.
\end{align*}

\subsection{Preliminaries}\label{sec:prelim}

\subsubsection*{Lower bounds for $\mathcal{H}$}
First we write
\begin{align}
    \mathcal{H}\coloneqq H\left(r^{+},r^{-}\right)-\sum_{\pm}\dell_{r^{\pm}}H\left(\tilde{r}^{+},\tilde{r}^{-}\right)\left(r^{\pm}-\tilde{r}^{\pm}\right)-H\left(\tilde{r}^{+},\tilde{r}^{-}\right)\geq0\label{H-def}
\end{align}
for the integrand of the second integral in \eqref{new-kappa-entropy-functonal}, so that $\mathcal{E}_{\kappa}(s)\geq\ITT\mathcal{H}(s)\,dx$.

When $r^{+}+r^{-}>0$, using
\begin{align*}
    r^{\pm}=\left(r^{\pm}p^{-1/\gamma^{\pm}}\right)p^{1/\gamma^{\pm}},\quad \sum_{\pm}\tilde{r}^{\pm}\tilde{p}^{1-1/\gamma^{\pm}}=\tilde{p}=\sum_{\pm}\left(r^{\pm}p^{-1/\gamma^{\pm}}\right)\tilde{p},
\end{align*}  
a direct computation gives
\begin{align}
    \mathcal{H}=\sum_{\pm}r^{\pm}p^{-\frac{1}{\gamma^{\pm}}}\,\phi_{\pm,\tilde{p}}(p),\quad \phi_{\pm,\tilde{p}}(q)\coloneqq\frac{1}{\gamma^{\pm}-1}\left[q-\tilde{p}-\gamma^{\pm}\tilde{p}^{1-\frac{1}{\gamma^{\pm}}}\left(q^{\frac{1}{\gamma^{\pm}}}-\tilde{p}^{\frac{1}{\gamma^{\pm}}}\right)\right],\label{H-phi}
\end{align}
while on $\{r^{+}=r^{-}=0\}$, $\mathcal{H}=\sum_{\pm}\dell_{r^{\pm}}H(\tilde{r}^{+},\tilde{r}^{-})\tilde{r}^{\pm}-H(\tilde{r}^{+},\tilde{r}^{-})=\tilde{p}$ by \eqref{H-legendre-identity}.

One can see that for $q>0$,
\begin{align*}
    \phi_{\pm,\tilde{p}}'(q)=\frac{1}{\gamma^{\pm}-1}\left(1-\left(\frac{\tilde{p}}{q}\right)^{1-\frac{1}{\gamma^{\pm}}}\right),\quad \phi_{\pm,\tilde{p}}''(q)=\frac{1}{\gamma^{\pm}}\,\tilde{p}^{1-\frac{1}{\gamma^{\pm}}}\,q^{\frac{1}{\gamma^{\pm}}-2}>0,
\end{align*}
so the function $\phi_{\pm,\tilde{p}}$ is decreasing on $[0,\tilde{p})$, increasing on $(\tilde{p},\infty)$, satisfies $\phi_{\pm,\tilde{p}}(\tilde{p})=\phi_{\pm,\tilde{p}}'(\tilde{p})=0$, $\phi_{\pm,\tilde{p}}(0)=\tilde{p}$, is convex, vanishes only at $\tilde{p}$, and $\phi_{\pm,\tilde{p}}(q)/q\to1/(\gamma^{\pm}-1)$ as $q\to\infty$.
\begin{lemma}\label{H-bounds}
There are constants $c_{1},c_{2}>0$ depending only on $p_{*},p^{*},\gamma^{\pm}$ such that, for almost every $s$,
\begin{align}
    \mathcal{H}\geq c_{1}\left|p-\tilde{p}\right|^{2}\ \text{ on }\Omega_{ess}(s),\quad \mathcal{H}\geq c_{2}\left(1+p\right)\ \text{ on }\Omega_{res}(s).\label{H-ess-res}
\end{align}
\end{lemma}
\begin{proof}
On $\Omega_{ess}(s)$ both $p$ and $\tilde{p}$ lie in $[p_{*}/2,2p^{*}]$. This means that $\Omega_{ess}(s)$ is a subset of $\{r^{+}+r^{-}>0\}$. Moreover, 
\begin{align*}
    \phi_{\pm,\tilde{p}}''\geq 2c_{1},\qquad c_{1}\coloneqq\frac{1}{2}\min{\{\phi_{+,p_{*}}''(2p^{*}),\phi_{-,p_{*}}''(2p^{*})\}},
\end{align*}
on $\Omega_{ess}(s)$, so by Taylor's theorem, since $\phi_{\pm,\tilde{p}}(\tilde{p})=\phi_{\pm,\tilde{p}}'(\tilde{p})=0$, and using \eqref{alpha-pm-conditions}, we obtain
\begin{align*}
    \mathcal{H}=\sum_{\pm}r^{\pm}p^{-\frac{1}{\gamma^{\pm}}}\,\phi_{\pm,\tilde{p}}(p)\geq c_{1}\sum_{\pm}r^{\pm}p^{-\frac{1}{\gamma^{\pm}}}\,|p-\tilde{p}|^{2}=c_{1}|p-\tilde{p}|^{2}.
\end{align*}
On the residual set $\Omega_{res}(s)$, first note that on $\{p=0\}=\{r^{+}=r^{-}=0\}$,
\begin{align*}
    \mathcal{H}=\tilde{p}\geq p_{*}=p_{*}(1+p).
\end{align*}
Next, we know that $\phi_{\pm,\tilde{p}}$ is decreasing on $[0,\tilde{p}]$, and if $p\in (0,p_{*}/2)$, we know it lies in $[0,\tilde{p})$. Moreover $\{p\in(0,p_{*}/2)\}$ is once again a subset of $\{r^{+}+r^{-}>0\}$, and so, by monotonicity and Taylor's theorem at $q=p_{*}/2$, $\phi_{\pm,\tilde{p}}(p)\geq\phi_{\pm,\tilde{p}}(p_{*}/2)\geq c_{1}(\tilde{p}-p_{*}/2)^{2}$, so
\begin{align*}
    \mathcal{H}=\sum_{\pm}r^{\pm}p^{-\frac{1}{\gamma^{\pm}}}\,\phi_{\pm,\tilde{p}}(p)\geq c_{1}\left(\frac{p_{*}}{2}\right)^{2}\geq \frac{c_{1}\left(\frac{p_{*}}{2}\right)^{2}}{1+p}(1+p)\geq \frac{c_{1}\left(\frac{p_{*}}{2}\right)^{2}}{1+\frac{p_{*}}{2}}(1+p).
\end{align*}
For $p>2p^{*}$, now we use that $\phi_{\pm,\tilde{p}}$ is convex, so that it lies above its tangent at $2p^{*}$, together with $\phi_{\pm,\tilde{p}}(2p^{*})\geq c_{1}(2p^{*}-\tilde{p})^{2}\geq c_{1}(p^{*})^{2}$ and $\phi_{\pm,\tilde{p}}'(2p^{*})\geq\phi_{\pm,p^{*}}'(2p^{*})>0$, which holds because $\phi_{\pm,\tilde{p}}'(q)$ is decreasing in $\tilde{p}$, to obtain
\begin{align*}
    &\mathcal{H}=\sum_{\pm}r^{\pm}p^{-\frac{1}{\gamma^{\pm}}}\,\phi_{\pm,\tilde{p}}(p)\geq c_{1}(p^{*})^{2}+\min{\{\phi_{+,p^{*}}'(2p^{*}),\phi_{-,p^{*}}'(2p^{*})\}}(p-2p^{*})\\
    &\geq\min{\{c_{1}(p^{*})^{2},\phi_{+,p^{*}}'(2p^{*}),\phi_{-,p^{*}}'(2p^{*})\}}(1+p-2p^{*})\geq \frac{\min{\{c_{1}(p^{*})^{2},\phi_{+,p^{*}}'(2p^{*}),\phi_{-,p^{*}}'(2p^{*})\}}}{1+2p^{*}}(1+p).
\end{align*}
\end{proof}

\subsubsection*{Relative density and pressure estimates}
By Lemma~\ref{H-bounds}, $\mathcal{H}$ controls $|p-\tilde{p}|^{2}$ on the essential set, but it does not control $r^{\pm}-\tilde{r}^{\pm}$ individually. Indeed, by \eqref{dr-H} and \eqref{H-legendre-identity}, $\mathcal{H}$ depends on $(\tilde{r}^{+},\tilde{r}^{-})$ only through $\tilde{p}$, so it vanishes whenever $p=\tilde{p}$, whatever the phase composition. We obtain control of $r^{\pm}-\tilde{r}^{\pm}$ from the term $\frac{1}{2}\ITT r^{\pm}|w^{\pm}-\tilde{w}^{\pm}|^{2}dx$ in $\mathcal{E}_{\kappa}$.

\begin{lemma}\label{ess-res-control-lemma}
For almost every $s\in(0,T)$,
\begin{align}
    \ITT\left(\sqrt{r^{\pm}}-\sqrt{\tilde{r}^{\pm}}\right)^{2}dx\leq\frac{r^{*}C }{r_{*}\nu^{2}\kappa(1-\kappa)}\,\mathcal{E}_{\kappa}(s).\label{f-bound}
\end{align}
Moreover, on $\Omega_{ess}(s)$, we have
\begin{align}
    \left|r^{\pm}-\tilde{r}^{\pm}\right|^{2}&\leq\left((2p^{*})^{\frac{1}{2\gamma^{\pm}}}+\sqrt{r^{*}}\right)^{2}\left(\sqrt{r^{\pm}}-\sqrt{\tilde{r}^{\pm}}\right)^{2},\label{r-bound}\\
    \left|r^{\pm}p^{-\frac{1}{\gamma^{\pm}}}-\tilde{r}^{\pm}\tilde{p}^{-\frac{1}{\gamma^{\pm}}}\right|&\leq\left(\tfrac{p_{*}}{2}\right)^{-\frac{1}{\gamma^{\pm}}}\left|r^{\pm}-\tilde{r}^{\pm}\right|+\frac{r^{*}}{\gamma^{\pm}}\left(\tfrac{p_{*}}{2}\right)^{-1-\frac{1}{\gamma^{\pm}}}\left|p-\tilde{p}\right|,\label{mvt-0}\\
    \left|p^{1-\frac{1}{\gamma^{\pm}}}-\tilde{p}^{1-\frac{1}{\gamma^{\pm}}}\right|&\leq\left(\tfrac{p_{*}}{2}\right)^{-\frac{1}{\gamma^{\pm}}}\left|p-\tilde{p}\right|.\label{mvt}
\end{align}
Finally,
\begin{align}
    \int_{\Omega_{ess}(s)}\left(\sum_{\pm}\left|r^{\pm}-\tilde{r}^{\pm}\right|^{2}+\left|p-\tilde{p}\right|^{2}\right)dx\leq C\,\mathcal{E}_{\kappa}(s),\quad \int_{\Omega_{res}(s)}\left(1+p\right)dx\leq C\,\mathcal{E}_{\kappa}(s).\label{ess-res-control}
\end{align}
\end{lemma}
\begin{proof}
By \eqref{w-f},

\begin{align*}
    \frac{1}{2}\ITT r^{\pm}|w^{\pm}-\tilde{w}^{\pm}|^{2}dx=2\nu^{2}\kappa(1-\kappa)\ITT\tilde{r}^{\pm}\left|\nabla\sqrt{\frac{r^{\pm}}{\tilde{r}^{\pm}}}\right|^{2}dx.
\end{align*}
Both solutions conserve mass and have the same data, so for almost every $s$
\begin{align*}
    \ITT r^{\pm}(s)\,dx=\ITT\tilde{r}^{\pm}(s)\,dx=M^{\pm}\coloneqq\ITT r^{\pm}_{0}\,dx .
\end{align*}
Expanding the square and using the equality of the masses,
\begin{align}
    \ITT\left(\sqrt{r^{\pm}}-\sqrt{\tilde{r}^{\pm}}\right)^{2}dx=2\ITT\left(\tilde{r}^{\pm}-\sqrt{r^{\pm}\tilde{r}^{\pm}}\right)dx\leq2M^{\pm}.\label{sqrt-mass}
\end{align}
For $\phi\in H^{1}(\T)$, let $\bar{\phi}\coloneqq|\T|^{-1}\ITT\phi\,dx$ be the mean of $\phi$ over $\T$. We see that
\begin{align*}
    \ITT\tilde{r}^{\pm}\left(\phi-\bar{\phi}\right)^{2}dx=\ITT\tilde{r}^{\pm}\phi^{2}dx-\frac{1}{M^{\pm}}\left(\ITT\tilde{r}^{\pm}\phi\,dx\right)^{2}+\frac{1}{M^{\pm}}\left(\ITT\tilde{r}^{\pm}\phi\,dx-M^{\pm}\bar{\phi}\right)^{2},
\end{align*}
in which the last term is nonnegative. Using $r_{*}\leq \tilde{r}^{\pm}\leq r^{*}$ and the Poincar\'e inequality on $\T$,
\begin{align}
    \ITT\tilde{r}^{\pm}\phi^{2}dx-\frac{1}{M^{\pm}}\left(\ITT\tilde{r}^{\pm}\phi\,dx\right)^{2}\leq\ITT\tilde{r}^{\pm}\left(\phi-\bar{\phi}\right)^{2}dx\leq\frac{r^{*}C}{r_{*}}\ITT\tilde{r}^{\pm}\left|\nabla\phi\right|^{2}dx.\label{weighted-poincare}
\end{align}
We apply this inequality with $\phi=\sqrt{r^{\pm}/\tilde{r}^{\pm}}-1$, for which
\begin{align}
    \tilde{r}^{\pm}\phi^{2}=\left(\sqrt{r^{\pm}}-\sqrt{\tilde{r}^{\pm}}\right)^{2},\quad \tilde{r}^{\pm}\phi=\sqrt{r^{\pm}\tilde{r}^{\pm}}-\tilde{r}^{\pm},\quad \tilde{r}^{\pm}\left|\nabla\phi\right|^{2}=\frac{1}{4\nu^{2}\kappa(1-\kappa)}\,r^{\pm}\left|w^{\pm}-\tilde{w}^{\pm}\right|^{2},\label{r-phi-identities}
\end{align}
the last by \eqref{w-f}. By \eqref{sqrt-mass}, the second term on the left-hand side of \eqref{weighted-poincare} is
\begin{align*}
    \frac{1}{M^{\pm}}\left(\ITT\left(\sqrt{r^{\pm}\tilde{r}^{\pm}}-\tilde{r}^{\pm}\right)dx\right)^{2}=\frac{1}{4M^{\pm}}\left(\ITT\left(\sqrt{r^{\pm}}-\sqrt{\tilde{r}^{\pm}}\right)^{2}dx\right)^{2}\leq\frac{1}{2}\ITT\left(\sqrt{r^{\pm}}-\sqrt{\tilde{r}^{\pm}}\right)^{2}dx,
\end{align*}
implying that, for $\phi=\sqrt{r^{\pm}/\tilde{r}^{\pm}}-1$
\begin{align}
    \ITT\tilde{r}^{\pm}\phi^{2}dx-\frac{1}{M^{\pm}}\left(\ITT\tilde{r}^{\pm}\phi\,dx\right)^{2}&=\ITT\left(\sqrt{r^{\pm}}-\sqrt{\tilde{r}^{\pm}}\right)^{2}dx-\frac{1}{M^{\pm}}\left(\ITT\left(\sqrt{r^{\pm}\tilde{r}^{\pm}}-\tilde{r}^{\pm}\right)dx\right)^{2}\nonumber\\
    &\geq \frac{1}{2}\ITT\left(\sqrt{r^{\pm}}-\sqrt{\tilde{r}^{\pm}}\right)^{2}dx.\label{rrtilde-estimate-1}
\end{align}
Thus, combining \eqref{weighted-poincare}, the third identity from \eqref{r-phi-identities}, and the estimate \eqref{rrtilde-estimate-1}, we obtain
\begin{align*}
    \ITT\left(\sqrt{r^{\pm}}-\sqrt{\tilde{r}^{\pm}}\right)^{2}dx\leq\frac{r^{*}C }{2r_{*}\nu^{2}\kappa(1-\kappa)}\ITT r^{\pm}\left|w^{\pm}-\tilde{w}^{\pm}\right|^{2}dx\leq\frac{r^{*}C }{r_{*}\nu^{2}\kappa(1-\kappa)}\,\mathcal{E}_{\kappa}(s),
\end{align*}
which is \eqref{f-bound}. Since $r^{\pm}-\tilde{r}^{\pm}=\left(\sqrt{r^{\pm}}-\sqrt{\tilde{r}^{\pm}}\right)\left(\sqrt{r^{\pm}}+\sqrt{\tilde{r}^{\pm}}\right)$ and $\sqrt{r^{\pm}}\leq p^{\frac{1}{2\gamma^{\pm}}}\leq(2p^{*})^{\frac{1}{2\gamma^{\pm}}}$ on $\Omega_{ess}(s)$ by Lemma~\ref{pressure-lemma}, item 1, we have \eqref{r-bound}, and \eqref{mvt-0}, \eqref{mvt} are due to the mean value theorem on $[p_{*}/2,2p^{*}]$. Combining \eqref{H-ess-res}, \eqref{f-bound} and \eqref{r-bound} gives \eqref{ess-res-control}.
\end{proof}
We now have the two types of control needed for the remainder estimates. On the essential set, the relative entropy controls the squared differences of the pressure and of the individual densities. On the residual set, it controls the integral of $1+p$. We use the first for terms that vanish quadratically, and the second for terms where the pressure is small or large.

\subsection{Estimating \eqref{Q-convective}, \eqref{Q-viscous}}\label{sec:ab}
We note that
\begin{align}
    r^{\pm}\left|u^{\pm}-\tilde{u}^{\pm}\right|^{2}\leq\frac{2}{1-\kappa}\,r^{\pm}\left(\left|v^{\pm}-\tilde{v}^{\pm}\right|^{2}+\left|w^{\pm}-\tilde{w}^{\pm}\right|^{2}\right),\label{u-diff}
\end{align}
and Cauchy--Schwarz in each tensor product gives, for almost every $s$,
\begin{align}
    &\left|\sum_{\pm}\int_{0}^{t}\ITT r^{\pm}\left(\left(v^{\pm}-\tilde{v}^{\pm}\right)\otimes\left(u^{\pm}-\tilde{u}^{\pm}\right)\mathrel{:}\nabla\tilde{v}^{\pm}+\left(w^{\pm}-\tilde{w}^{\pm}\right)\otimes\left(u^{\pm}-\tilde{u}^{\pm}\right)\mathrel{:}\nabla\tilde{w}^{\pm}\right)dx\ ds\right|\nonumber\\
    &+\left|\frac{1}{\sqrt{\kappa\left(1-\kappa\right)}}\sum_{\pm}\int_{0}^{t}\ITT r^{\pm}\left(\left(1-\kappa\right)\mathbb{D}\tilde{u}^{\pm}+\kappa\mathbb{A}\tilde{u}^{\pm}\right)\mathrel{:}\left(u^{\pm}-\tilde{u}^{\pm}\right)\otimes\left(w^{\pm}-\tilde{w}^{\pm}\right)dx\ ds\right|\nonumber\\
    &\leq\int_{0}^{t}C\left(\left\|\nabla\tilde{v}^{\pm}\right\|_{L^{\infty}}+\left\|\nabla\tilde{w}^{\pm}\right\|_{L^{\infty}}+\left\|\nabla\tilde{u}^{\pm}\right\|_{L^{\infty}}\right)\mathcal{E}_{\kappa}(s)\ ds.\label{ab-bound}
\end{align}

\subsection{Estimating \eqref{Q-time}, \eqref{Q-transport}}\label{sec:cd}

The transport term \eqref{Q-transport} will be integrated by parts against $\tilde{r}^{\pm}\tilde{u}^{\pm}$. This requires
\begin{align*}
    \nabla\big(p^{1-1/\gamma^{\pm}}\big)=2p^{\frac{1}{2}-\frac{1}{\gamma^{\pm}}}\nabla\sqrt{p}
\end{align*}
to be integrable, which fails near vacuum when $\gamma^{\pm}<2$, since then the coefficient $p^{\frac{1}{2}-\frac{1}{\gamma^{\pm}}}$ is singular at $p=0$. We therefore cut off near $p=0$. Fix $\chi\in C^{\infty}([0,\infty))$ with $0\leq\chi\leq1$, $\chi=0$ on $[0,p_{*}/4]$ and $\chi=1$ on $[p_{*}/2,\infty)$, and set
\begin{align}
    \Theta_{\pm}(q)\coloneqq\int_{0}^{q}\chi(\sigma)\,\sigma^{-\frac{1}{\gamma^{\pm}}}\,d\sigma,\quad q\geq0.\label{Theta}
\end{align}
Then 
\begin{align}
    \Theta_{\pm}'(q)=\chi(q)\,q^{-\frac{1}{\gamma^{\pm}}},\quad 0\leq\Theta_{\pm}(q)\leq\frac{\gamma^{\pm}}{\gamma^{\pm}-1}\,q^{1-\frac{1}{\gamma^{\pm}}}\leq\frac{\gamma^{\pm}}{\gamma^{\pm}-1}\left(1+q\right)\ \text{ for }q\geq0,\label{Theta-props}
\end{align}
and, since $\tilde{p}\geq p_{*}$,
\begin{align*}
    \nabla\Theta_{\pm}(\tilde{p})=\tilde{p}^{-\frac{1}{\gamma^{\pm}}}\nabla\tilde{p}.
\end{align*}
Since $p=(\sqrt{p})^{2}\in L^{1}(0,T;W^{1,1}(\T))$ with $\nabla p=2\sqrt{p}\nabla\sqrt{p}$, $\Theta_{\pm}(p)\in L^{1}(0,T;W^{1,1}(\T))$ and
\begin{align}
    \nabla\Theta_{\pm}(p)=\chi(p)\,p^{-\frac{1}{\gamma^{\pm}}}\nabla p,\quad \left|\nabla\Theta_{\pm}(p)\right|\leq2\left(\tfrac{p_{*}}{4}\right)^{-\frac{1}{\gamma^{\pm}}}\sqrt{p}\left|\nabla\sqrt{p}\right| .\label{grad-Theta}
\end{align}

\begin{lemma}\label{cd-lemma}
For almost every $t$, $\eqref{Q-time}+\eqref{Q-transport}=I_{1}+I_{2}+I_{3}+I_{4}$, where
\begin{align}
    I_{1}&=\sum_{\pm}\int_{0}^{t}\ITT\left(1-\chi(p)\right)r^{\pm}p^{-\frac{1}{\gamma^{\pm}}}\nabla p\cdot\tilde{u}^{\pm}\ dx\ ds,\label{I1}\\
    I_{2}&=\sum_{\pm}\int_{0}^{t}\ITT\left(r^{\pm}-\tilde{r}^{\pm}\right)\tilde{u}^{\pm}\cdot\left(\nabla\Theta_{\pm}(p)-\tilde{p}^{-\frac{1}{\gamma^{\pm}}}\nabla\tilde{p}\right)dx\ ds,\label{I2}\\
    I_{3}&=\sum_{\pm}\int_{0}^{t}\ITT\dell_{s}\tilde{r}^{\pm}\left(\Theta_{\pm}(p)-\Theta_{\pm}(\tilde{p})-\tilde{p}^{-\frac{1}{\gamma^{\pm}}}\left(p-\tilde{p}\right)\right)dx\ ds,\label{I3}\\
    I_{4}&=-\int_{0}^{t}\ITT\left(\sum_{\pm}\left(r^{\pm}-\tilde{r}^{\pm}\right)\tilde{p}^{-\frac{1}{\gamma^{\pm}}}-\frac{p-\tilde{p}}{\tilde{p}}\,\Gamma\left(\tilde{r}^{+},\tilde{r}^{-}\right)\right)\dell_{s}\tilde{p}\ dx\ ds.\label{I4}
\end{align}
\end{lemma}
\begin{proof}
By \eqref{grad-Theta}, almost everywhere,
\begin{align*}
    r^{\pm}p^{-\frac{1}{\gamma^{\pm}}}\nabla p=\left(1-\chi(p)\right)r^{\pm}p^{-\frac{1}{\gamma^{\pm}}}\nabla p+\left(r^{\pm}-\tilde{r}^{\pm}\right)\nabla\Theta_{\pm}(p)+\tilde{r}^{\pm}\nabla\Theta_{\pm}(p),
\end{align*}
and $\tilde{p}^{-1/\gamma^{\pm}}\nabla\tilde{p}=\nabla\Theta_{\pm}(\tilde{p})$. Hence the integrand of \eqref{Q-transport} equals
\begin{align*}
    \sum_{\pm}\left(1-\chi(p)\right)r^{\pm}p^{-\frac{1}{\gamma^{\pm}}}\nabla p\cdot\tilde{u}^{\pm}+\sum_{\pm}\left(r^{\pm}-\tilde{r}^{\pm}\right)\tilde{u}^{\pm}\cdot\left(\nabla\Theta_{\pm}(p)-\nabla\Theta_{\pm}(\tilde{p})\right)+\sum_{\pm}\tilde{r}^{\pm}\tilde{u}^{\pm}\cdot\nabla\left(\Theta_{\pm}(p)-\Theta_{\pm}(\tilde{p})\right),
\end{align*}
and the first two sums give $I_{1}+I_{2}$. For the third sum, $\Theta_{\pm}(p)-\Theta_{\pm}(\tilde{p})\in W^{1,1}(\T)$ and $\tilde{r}^{\pm}\tilde{u}^{\pm}$ is of class $C^{1}$, so we may integrate by parts on the torus and use the strong continuity equation $\dive(\tilde{r}^{\pm}\tilde{u}^{\pm})=-\dell_{s}\tilde{r}^{\pm}$ to obtain
\begin{align*}
    \sum_{\pm}\int_{0}^{t}\ITT\tilde{r}^{\pm}\tilde{u}^{\pm}\cdot\nabla\left(\Theta_{\pm}(p)-\Theta_{\pm}(\tilde{p})\right)dx\ ds=\sum_{\pm}\int_{0}^{t}\ITT\dell_{s}\tilde{r}^{\pm}\left(\Theta_{\pm}(p)-\Theta_{\pm}(\tilde{p})\right)dx\ ds .
\end{align*}

Writing
\begin{align*}
    \Theta_{\pm}(p)-\Theta_{\pm}(\tilde{p})=\left(\Theta_{\pm}(p)-\Theta_{\pm}(\tilde{p})-\tilde{p}^{-\frac{1}{\gamma^{\pm}}}\left(p-\tilde{p}\right)\right)+\tilde{p}^{-\frac{1}{\gamma^{\pm}}}\left(p-\tilde{p}\right),
\end{align*}
the right-hand side equals $I_{3}$ plus
\begin{align*}
    \int_{0}^{t}\ITT\left(p-\tilde{p}\right)\sum_{\pm}\tilde{p}^{-\frac{1}{\gamma^{\pm}}}\dell_{s}\tilde{r}^{\pm}\ dx\ ds=\int_{0}^{t}\ITT\frac{p-\tilde{p}}{\tilde{p}}\,\Gamma\left(\tilde{r}^{+},\tilde{r}^{-}\right)\dell_{s}\tilde{p}\ dx\ ds,
\end{align*}
by \eqref{grad-p-identity} for the strong solution with $\dell=\dell_{s}$. Adding \eqref{Q-time} gives $I_{4}$.
\end{proof}

\subsubsection*{Bounds on the essential set}
We first note that on $\Omega_{ess}(s)$ we have $p\geq p_{*}/2$, so $\chi(p)=1$, $I_{1}^{ess}=0$.

For $I_{2}^{ess}$, using $\nabla p=p\nabla\log{p}$ and adding and subtracting $p^{1-1/\gamma^{\pm}}\nabla\log{\tilde{p}}$,
\begin{align*}
    p^{-\frac{1}{\gamma^{\pm}}}\nabla p-\tilde{p}^{-\frac{1}{\gamma^{\pm}}}\nabla\tilde{p}=p^{1-\frac{1}{\gamma^{\pm}}}\left(\nabla\log{p}-\nabla\log{\tilde{p}}\right)+\left(p^{1-\frac{1}{\gamma^{\pm}}}-\tilde{p}^{1-\frac{1}{\gamma^{\pm}}}\right)\nabla\log{\tilde{p}},
\end{align*}
so the integrand of $I_{2}^{ess}$ equals
\begin{align*}
    X\cdot p\left(\nabla\log{p}-\nabla\log{\tilde{p}}\right)+\sum_{\pm}\left(r^{\pm}-\tilde{r}^{\pm}\right)\left(p^{1-\frac{1}{\gamma^{\pm}}}-\tilde{p}^{1-\frac{1}{\gamma^{\pm}}}\right)\tilde{u}^{\pm}\cdot\nabla\log{\tilde{p}},\quad X\coloneqq\sum_{\pm}p^{-\frac{1}{\gamma^{\pm}}}\left(r^{\pm}-\tilde{r}^{\pm}\right)\tilde{u}^{\pm}.
\end{align*}
By Young's inequality,
\begin{align*}
    \left|X\cdot p\left(\nabla\log{p}-\nabla\log{\tilde{p}}\right)\right|\leq\delta\,p\left|\nabla\log{p}-\nabla\log{\tilde{p}}\right|^{2}+\frac{1}{4\delta}\,p\left|X\right|^{2},\quad p\left|X\right|^{2}\leq2\sum_{\pm}p^{1-\frac{2}{\gamma^{\pm}}}\left|r^{\pm}-\tilde{r}^{\pm}\right|^{2}\left|\tilde{u}^{\pm}\right|^{2},
\end{align*}
and on $\Omega_{ess}(s)$
\begin{align*}
    p^{1-\frac{2}{\gamma^{\pm}}}\leq\max\left\{\left(\tfrac{p_{*}}{2}\right)^{1-\frac{2}{\gamma^{\pm}}},\left(2p^{*}\right)^{1-\frac{2}{\gamma^{\pm}}}\right\}.
\end{align*}
Using \eqref{mvt} and \eqref{ess-res-control},
\begin{align}
    \left|I_{2}^{ess}\right|\leq\delta\int_{0}^{t}\ITT p\left|\nabla\log{p}-\nabla\log{\tilde{p}}\right|^{2}dx\ ds+C\int_{0}^{t}\left(\frac{1}{\delta}\left\|\tilde{u}^{\pm}\right\|_{L^{\infty}}^{2}+\left\|\tilde{u}^{\pm}\right\|_{L^{\infty}}\left\|\nabla\tilde{p}\right\|_{L^{\infty}}\right)\mathcal{E}_{\kappa}(s)\ ds.\label{I2-ess}
\end{align}
For $I_{3}^{ess}$, on $\Omega_{ess}(s)$ we once again use that $\chi(p)=1$, so that $\Theta_{\pm}(p)=\frac{\gamma^{\pm}}{\gamma^{\pm}-1}p^{1-1/\gamma^{\pm}}-c^{\pm}$, some constants $c^{\pm}$, and $\nabla\Theta_{\pm}(p)=p^{-1/\gamma^{\pm}}\nabla p$. Accordingly,
\begin{align}
    \left|\Theta_{\pm}(p)-\Theta_{\pm}(\tilde{p})-\tilde{p}^{-\frac{1}{\gamma^{\pm}}}\left(p-\tilde{p}\right)\right|&\leq\frac{1}{2\gamma^{\pm}}\left(\tfrac{p_{*}}{2}\right)^{-1-\frac{1}{\gamma^{\pm}}}\left|p-\tilde{p}\right|^{2}.\label{taylor-Theta}
\end{align}
For $I_{4}^{ess}$, we know that $\sum_{\pm}r^{\pm}p^{-1/\gamma^{\pm}}=1$ on $\Omega_{ess}(s)$, and $\sum_{\pm}\tilde{r}^{\pm}\tilde{p}^{-1/\gamma^{\pm}}=1$. Thus,
\begin{align*}
    0=\sum_{\pm}\left(r^{\pm}-\tilde{r}^{\pm}\right)\tilde{p}^{-\frac{1}{\gamma^{\pm}}}+\sum_{\pm}\left(r^{\pm}-\tilde{r}^{\pm}\right)\left(p^{-\frac{1}{\gamma^{\pm}}}-\tilde{p}^{-\frac{1}{\gamma^{\pm}}}\right)+\sum_{\pm}\tilde{r}^{\pm}\left(p^{-\frac{1}{\gamma^{\pm}}}-\tilde{p}^{-\frac{1}{\gamma^{\pm}}}\right).
\end{align*}
Then, noting \eqref{C-definition} gives $\frac{p-\tilde{p}}{\tilde{p}}\Gamma(\tilde{r}^{+},\tilde{r}^{-})=\sum_{\pm}\frac{\tilde{r}^{\pm}}{\gamma^{\pm}}\tilde{p}^{-1-\frac{1}{\gamma^{\pm}}}(p-\tilde{p})$, we can write
\begin{align}
    &\sum_{\pm}\left(r^{\pm}-\tilde{r}^{\pm}\right)\tilde{p}^{-\frac{1}{\gamma^{\pm}}}-\frac{p-\tilde{p}}{\tilde{p}}\,\Gamma\left(\tilde{r}^{+},\tilde{r}^{-}\right)\nonumber\\
    &=-\sum_{\pm}\left(r^{\pm}-\tilde{r}^{\pm}\right)\left(p^{-\frac{1}{\gamma^{\pm}}}-\tilde{p}^{-\frac{1}{\gamma^{\pm}}}\right)-\sum_{\pm}\tilde{r}^{\pm}\left(p^{-\frac{1}{\gamma^{\pm}}}-\tilde{p}^{-\frac{1}{\gamma^{\pm}}}+\frac{1}{\gamma^{\pm}}\tilde{p}^{-1-\frac{1}{\gamma^{\pm}}}\left(p-\tilde{p}\right)\right)\quad\text{on }\Omega_{ess}(s).\label{closure-taylor}
\end{align}
We know that on $\Omega_{ess}(s)$,
\begin{align}
    \left|p^{-\frac{1}{\gamma^{\pm}}}-\tilde{p}^{-\frac{1}{\gamma^{\pm}}}+\frac{1}{\gamma^{\pm}}\tilde{p}^{-1-\frac{1}{\gamma^{\pm}}}\left(p-\tilde{p}\right)\right|\leq\frac{1}{2\gamma^{\pm}}\left(\frac{1}{\gamma^{\pm}}+1\right)\left(\tfrac{p_{*}}{2}\right)^{-2-\frac{1}{\gamma^{\pm}}}\left|p-\tilde{p}\right|^{2}.\label{taylor-g}
\end{align}
Using \eqref{taylor-Theta} for $I_{3}^{ess}$, and \eqref{closure-taylor}, \eqref{mvt}, \eqref{taylor-g} and $\tilde{r}^{\pm}\leq r^{*}$ for $I_{4}^{ess}$, and then \eqref{ess-res-control},
\begin{align}
    \left|I_{3}^{ess}+I_{4}^{ess}\right|&\leq C\int_{0}^{t}\left(\left\|\dell_{s}\tilde{r}^{\pm}\right\|_{L^{\infty}}+\left\|\dell_{s}\tilde{p}\right\|_{L^{\infty}}\right)\int_{\Omega_{ess}(s)}\left(\sum_{\pm}\left|r^{\pm}-\tilde{r}^{\pm}\right|^{2}+\left|p-\tilde{p}\right|^{2}\right)dx\ ds\nonumber\\
    &\leq C\int_{0}^{t}\left(\left\|\dell_{s}\tilde{r}^{\pm}\right\|_{L^{\infty}}+\left\|\dell_{s}\tilde{p}\right\|_{L^{\infty}}\right)\mathcal{E}_{\kappa}(s)\ ds.\label{I34-ess}
\end{align}

\subsubsection*{Bounds on the residual set}
For $I_{1}^{res}$, we have $\nabla p=p\nabla\log{p}$ and $\nabla\log{p}=(\nabla\log{p}-\nabla\log{\tilde{p}})+\nabla\log{\tilde{p}}$. We obtain that the integrand of $I_{1}$ is equal to
\begin{align*}
    X\cdot p\left(\nabla\log{p}-\nabla\log{\tilde{p}}\right)+X\cdot p\nabla\log{\tilde{p}},\quad X\coloneqq\left(1-\chi(p)\right)\sum_{\pm}r^{\pm}p^{-\frac{1}{\gamma^{\pm}}}\tilde{u}^{\pm},\quad |X|\leq\max_{\pm}\left|\tilde{u}^{\pm}\right|,
\end{align*}
with the bound for $X$ using $r^{\pm}p^{-1/\gamma^{\pm}}\leq1$. Young's inequality alongside \eqref{ess-res-control} then gives
\begin{align}
    \left|I_{1}^{res}\right|\leq\delta\int_{0}^{t}\ITT p\left|\nabla\log{p}-\nabla\log{\tilde{p}}\right|^{2}dx\ ds+C\int_{0}^{t}\left(\frac{1}{\delta}\left\|\tilde{u}^{\pm}\right\|_{L^{\infty}}^{2}+\left\|\tilde{u}^{\pm}\right\|_{L^{\infty}}\left\|\nabla\log{\tilde{p}}\right\|_{L^{\infty}}\right)\mathcal{E}_{\kappa}(s)\ ds.\label{I1-res}
\end{align}

By \eqref{grad-Theta}, and in the same way as for $I_{1}^{res}$, the integrand of $I_{2}$ is
\begin{align*}
    X\cdot p\left(\nabla\log{p}-\nabla\log{\tilde{p}}\right)+X\cdot p\nabla\log{\tilde{p}}-\sum_{\pm}\left(r^{\pm}-\tilde{r}^{\pm}\right)\tilde{u}^{\pm}\cdot\tilde{p}^{-\frac{1}{\gamma^{\pm}}}\nabla\tilde{p},\\
    X\coloneqq\chi(p)\sum_{\pm}\left(r^{\pm}-\tilde{r}^{\pm}\right)p^{-\frac{1}{\gamma^{\pm}}}\tilde{u}^{\pm},
\end{align*}
where, using $r^{\pm}\leq p^{1/\gamma^{\pm}}\leq1+p$,
\begin{align*}
    \left|X\right|\leq\sum_{\pm}\left(1+r^{*}\left(\tfrac{p_{*}}{4}\right)^{-\frac{1}{\gamma^{\pm}}}\right)\left|\tilde{u}^{\pm}\right|,\quad \left|r^{\pm}-\tilde{r}^{\pm}\right|\tilde{p}^{-\frac{1}{\gamma^{\pm}}}\leq p_{*}^{-\frac{1}{\gamma^{\pm}}}\left(1+p+r^{*}\right).
\end{align*}
Young's inequality alongside \eqref{ess-res-control} gives
\begin{align}
    \left|I_{2}^{res}\right|\leq\delta\int_{0}^{t}\ITT p\left|\nabla\log{p}-\nabla\log{\tilde{p}}\right|^{2}dx\ ds+C\int_{0}^{t}\left(\frac{1}{\delta}\left\|\tilde{u}^{\pm}\right\|_{L^{\infty}}^{2}+\left\|\tilde{u}^{\pm}\right\|_{L^{\infty}}\left\|\tilde{p}\right\|_{W^{1,\infty}}\right)\mathcal{E}_{\kappa}(s)\ ds.\label{I2-res}
\end{align}

By \eqref{Theta-props}, $0\leq\Theta_{\pm}(p)\leq C(1+p)$ and $\Theta_{\pm}(\tilde{p})+\tilde{p}^{-1/\gamma^{\pm}}|p-\tilde{p}|\leq C(1+p)$. From the bounds in \eqref{C-definition}, \eqref{I3} and \eqref{I4}, we obtain
\begin{align}
    \left|I_{3}^{res}+I_{4}^{res}\right|\leq C\int_{0}^{t}\left(\left\|\dell_{s}\tilde{r}^{\pm}\right\|_{L^{\infty}}+\left\|\dell_{s}\tilde{p}\right\|_{L^{\infty}}\right)\mathcal{E}_{\kappa}(s)\ ds.\label{I34-res}
\end{align}

\subsection{Estimating \eqref{Q-drift-weak}--\eqref{Q-p-gradient}}\label{sec:eh}
Let $K$ be the sum of the four terms \eqref{Q-drift-weak}--\eqref{Q-p-gradient}.

\subsubsection*{Bounds on the residual set}
For \eqref{Q-drift-weak}, $r^{\pm}p^{-1/\gamma^{\pm}}\nabla p\cdot\tilde{w}^{\pm}=r^{\pm}p^{-1/\gamma^{\pm}}\,p\nabla\log{p}\cdot\tilde{w}^{\pm}$ and Young's inequality give
\begin{align*}
    \sqrt{\tfrac{\kappa}{1-\kappa}}\left|r^{\pm}p^{-\frac{1}{\gamma^{\pm}}}\nabla p\cdot\tilde{w}^{\pm}\right|\leq\delta\,p\left|\nabla\log{p}-\nabla\log{\tilde{p}}\right|^{2}+\frac{\kappa}{4\delta(1-\kappa)}\left\|\tilde{w}^{\pm}\right\|_{L^{\infty}}^{2}p+\sqrt{\tfrac{\kappa}{1-\kappa}}\left\|\tilde{w}^{\pm}\right\|_{L^{\infty}}\left\|\nabla\log{\tilde{p}}\right\|_{L^{\infty}}p .
\end{align*}
For \eqref{Q-drift-strong}, $r^{\pm}\leq1+p$ and Young's inequality give
\begin{align*}
    \sqrt{\tfrac{\kappa}{1-\kappa}}\left|r^{\pm}\left(\tilde{w}^{\pm}-w^{\pm}\right)\cdot\tilde{p}^{-\frac{1}{\gamma^{\pm}}}\nabla\tilde{p}\right|\leq\sqrt{\tfrac{\kappa}{1-\kappa}}\left(\frac{1}{2}r^{\pm}\left|w^{\pm}-\tilde{w}^{\pm}\right|^{2}+\frac{1}{2}p_{*}^{-\frac{2}{\gamma^{\pm}}}\left\|\nabla\tilde{p}\right\|_{L^{\infty}}^{2}\left(1+p\right)\right).
\end{align*}
For the first term of \eqref{Q-p-gradient}, by the bounds in \eqref{C-definition},
\begin{align*}
    \kappa\nu\,\Gamma\left(r^{+},r^{-}\right)p\left|\nabla\log{\tilde{p}}\right|^{2}\leq C\left\|\nabla\log{\tilde{p}}\right\|_{L^{\infty}}^{2}\,p .
\end{align*}
For the second term of \eqref{Q-p-gradient}, write $\nabla\log{p}=(\nabla\log{p}-\nabla\log{\tilde{p}})+\nabla\log{\tilde{p}}$ and use Young's inequality to obtain
\begin{align*}
    2\kappa\nu\left|\Gamma\left(r^{+},r^{-}\right)p\nabla\log{p}\cdot\nabla\log{\tilde{p}}\right|\leq\delta\,p\left|\nabla\log{p}-\nabla\log{\tilde{p}}\right|^{2}+\frac{C}{\delta}\left\|\nabla\log{\tilde{p}}\right\|_{L^{\infty}}^{2}p .
\end{align*}
Integrating over $\Omega_{res}(s)$ and using \eqref{ess-res-control},
\begin{align}
    \left|K^{res}\right|\leq2\delta\int_{0}^{t}\ITT p\left|\nabla\log{p}-\nabla\log{\tilde{p}}\right|^{2}dx\ ds+\frac{C}{\delta}\int_{0}^{t}\left(1+\left\|\tilde{w}^{\pm}\right\|_{L^{\infty}}^{2}+\left\|\tilde{p}\right\|_{W^{1,\infty}}^{2}\right)\mathcal{E}_{\kappa}(s)\ ds.\label{eh-res}
\end{align}

\subsubsection*{Bounds on the essential set}
We write $r^{\pm}p^{-1/\gamma^{\pm}}\nabla p=r^{\pm}p^{1-1/\gamma^{\pm}}\nabla\log{p}$ and $\tilde{p}^{-1/\gamma^{\pm}}\nabla\tilde{p}=\tilde{p}^{1-1/\gamma^{\pm}}\nabla\log{\tilde{p}}$ in the sum of the integrands of \eqref{Q-drift-weak} and \eqref{Q-drift-strong}. Adding and subtracting $r^{\pm}p^{1-1/\gamma^{\pm}}\tilde{w}^{\pm}\cdot\nabla\log{\tilde{p}}$, we obtain
\begin{align}
    &\sqrt{\tfrac{\kappa}{1-\kappa}}\left(r^{\pm}p^{1-\frac{1}{\gamma^{\pm}}}\nabla\log{p}\cdot\tilde{w}^{\pm}-r^{\pm}\left(\tilde{w}^{\pm}-w^{\pm}\right)\cdot\tilde{p}^{1-\frac{1}{\gamma^{\pm}}}\nabla\log{\tilde{p}}\right)\nonumber\\
    &=\sqrt{\tfrac{\kappa}{1-\kappa}}\,r^{\pm}p^{1-\frac{1}{\gamma^{\pm}}}\left(\tilde{w}^{\pm}\cdot\left(\nabla\log{p}-\nabla\log{\tilde{p}}\right)+w^{\pm}\cdot\nabla\log{\tilde{p}}\right)\nonumber\\
    &+\sqrt{\tfrac{\kappa}{1-\kappa}}\,r^{\pm}\left(\tilde{w}^{\pm}-w^{\pm}\right)\cdot\left(p^{1-\frac{1}{\gamma^{\pm}}}-\tilde{p}^{1-\frac{1}{\gamma^{\pm}}}\right)\nabla\log{\tilde{p}}.\label{eh-ess1}
\end{align}
In the first term, $r^{\pm}\tilde{w}^{\pm}=\nu\sqrt{\kappa(1-\kappa)}\,r^{\pm}\nabla\log{\tilde{r}^{\pm}}$, $r^{\pm}w^{\pm}=\nu\sqrt{\kappa(1-\kappa)}\,\nabla r^{\pm}$ by \eqref{weak-vw-definitions}. Summing over the phases and using \eqref{grad-p-identity}, the sum over $\pm$ of the first term of \eqref{eh-ess1} equals
\begin{align*}
    \kappa\nu\sum_{\pm}r^{\pm}p^{-\frac{1}{\gamma^{\pm}}}p\,\nabla\log{\tilde{r}^{\pm}}\cdot\left(\nabla\log{p}-\nabla\log{\tilde{p}}\right)+\kappa\nu\,\Gamma\left(r^{+},r^{-}\right)p\nabla\log{p}\cdot\nabla\log{\tilde{p}}.
\end{align*}
Adding this to the integrands for the two integrals in \eqref{Q-p-gradient}, we obtain
\begin{align}
    &\kappa\nu\sum_{\pm}r^{\pm}p^{-\frac{1}{\gamma^{\pm}}}p\,\nabla\log{\tilde{r}^{\pm}}\cdot\left(\nabla\log{p}-\nabla\log{\tilde{p}}\right)\nonumber\\
    &+\kappa\nu\,\Gamma\left(r^{+},r^{-}\right)p\nabla\log{p}\cdot\nabla\log{\tilde{p}}+\kappa\nu\Gamma\left(r^{+},r^{-}\right)p\left|\nabla\log{\tilde{p}}\right|^{2}-2\kappa\nu\Gamma\left(r^{+},r^{-}\right)p\nabla\log{p}\cdot\nabla\log{\tilde{p}}\nonumber\\
    &=\kappa\nu\sum_{\pm}r^{\pm}p^{-\frac{1}{\gamma^{\pm}}}p\,\nabla\log{\tilde{r}^{\pm}}\cdot\left(\nabla\log{p}-\nabla\log{\tilde{p}}\right)-\kappa\nu\,\Gamma\left(r^{+},r^{-}\right)p\left(\nabla\log{p}-\nabla\log{\tilde{p}}\right)\cdot\nabla\log{\tilde{p}}.\label{eh-ess2}
\end{align}
Then noting that \eqref{grad-p-identity} gives
\begin{align*}
    \Gamma(\tilde{r}^{+},\tilde{r}^{-})\nabla\log{\tilde{p}}=\sum_{\pm}\tilde{r}^{\pm}\tilde{p}^{-1/\gamma^{\pm}}\nabla\log{\tilde{r}^{\pm}},
\end{align*}
we can rewrite the right-hand side of \eqref{eh-ess2} as
\begin{align}
    -\kappa\nu\sum_{\pm}p\left(r^{\pm}p^{-\frac{1}{\gamma^{\pm}}}-\tilde{r}^{\pm}\tilde{p}^{-\frac{1}{\gamma^{\pm}}}\right)\left(\frac{1}{\gamma^{\pm}}\nabla\log{\tilde{p}}-\nabla\log{\tilde{r}^{\pm}}\right)\cdot\left(\nabla\log{p}-\nabla\log{\tilde{p}}\right).\label{eh-ess3}
\end{align}
At each time $s$, the integral over $\Omega_{ess}(s)$ of the second term on the right-hand side of \eqref{eh-ess1} is bounded in absolute value by
\begin{align*}
    C\left\|\nabla\log{\tilde{p}}\right\|_{L^{\infty}}\left(\sum_{\pm}\int_{\Omega_{ess}(s)}r^{\pm}\left|w^{\pm}-\tilde{w}^{\pm}\right|^{2}dx\right)^{\frac{1}{2}}\left(\int_{\Omega_{ess}(s)}\left|p-\tilde{p}\right|^{2}dx\right)^{\frac{1}{2}}\leq C\left\|\nabla\log{\tilde{p}}\right\|_{L^{\infty}}\mathcal{E}_{\kappa}(s),
\end{align*}
using the boundedness of $r^{\pm}$ on the essential set, \eqref{mvt} and \eqref{ess-res-control}. What remains is \eqref{eh-ess3}, for which we use $|r^{\pm}p^{-1/\gamma^{\pm}}-\tilde{r}^{\pm}\tilde{p}^{-1/\gamma^{\pm}}|\leq1$, \eqref{mvt-0}, Young's inequality and \eqref{ess-res-control}. Together, using $a\leq1+a^{2}$ for $a\geq0$,
\begin{align}
    \left|K^{ess}\right|\leq\delta\int_{0}^{t}\ITT p\left|\nabla\log{p}-\nabla\log{\tilde{p}}\right|^{2}dx\ ds+\frac{C}{\delta}\int_{0}^{t}\left(1+\left\|\nabla\log{\tilde{p}}\right\|_{L^{\infty}}^{2}+\sum_{\pm}\left\|\nabla\log{\tilde{r}^{\pm}}\right\|_{L^{\infty}}^{2}\right)\mathcal{E}_{\kappa}(s)\ ds.\label{eh-ess}
\end{align}

\subsection{Proof of Proposition~\ref{gronwall-prop}}\label{sec:assemble}
By Lemma~\ref{cd-lemma}, $\mathcal{Q}_{\kappa}(t)$ is the sum of \eqref{Q-convective}, \eqref{Q-viscous}, $I_{1},\dots,I_{4}$ defined in \eqref{I1}--\eqref{I4} and $K$ defined as the sum of \eqref{Q-drift-weak}, \eqref{Q-drift-strong}, and \eqref{Q-p-gradient}. Adding the bounds for these terms given by \eqref{ab-bound}, \eqref{I34-ess}, \eqref{I2-ess}, \eqref{I1-res}--\eqref{I34-res}, \eqref{eh-res} and \eqref{eh-ess}, we obtain
\begin{align}
    \left|\mathcal{Q}_{\kappa}(t)\right|\leq C\delta\int_{0}^{t}\ITT p\left|\nabla\log{p}-\nabla\log{\tilde{p}}\right|^{2}dx\ ds+\int_{0}^{t}G(s)\,\mathcal{E}_{\kappa}(s)\ ds,\label{gronwall-proof-1}
\end{align}
where $G$ depends on $p_{*},p^{*},r_{*},r^{*},\gamma^{\pm},\kappa,\nu,\delta$, and on the norms of the strong solution in \eqref{strong-hyp-consequences}, which also gives $G\in L^{1}(0,T)$. By the bounds in \eqref{C-definition}, for $\delta$ small enough the first term on the right-hand side of \eqref{gronwall-proof-1} is at most $\frac{1}{2}\mathcal{D}_{\kappa}(t)$ by \eqref{kappa-relative-dissipation}. Inserting this into \eqref{relative-inequality-lemma-statement-2} gives \eqref{target}. \qed
\appendix
\section{Existence of weak solutions}
\label{appendix-existence}

In this appendix we construct weak solutions satisfying the $\kappa$-entropy inequality with the prescribed initial entropy. The value at the initial time is relevant for the relative entropy argument, and will therefore be kept throughout the approximation.

The construction is based on the augmented formulation of \cite{BDZ,BVY}. In the notation of \cite{BVY}, our viscosity is $\mu(r)=\nu r/2$, $\lambda(r)=0$, their effective velocity $w$ is our $v$, and their drift velocity $v$ is our $w/s_\kappa$. Since $\mu'$ is constant, its regularisation can be omitted. The main additional issue is the common pressure. Its contribution to the entropy has to be computed using both continuity equations, whereas each of the forces $F^\pm=r^\pm p^{-1/\gamma^\pm}\nabla p$ must be identified separately in the momentum equations. We give these arguments explicitly, including the passage to the limit on the vacuum sets.

The nonlinear terms are treated by velocity renormalisation as in \cite{LV,BVY}. We choose the artificial coefficients along one sequence: $\varepsilon$ for capillarity, artificial pressure and linear drag, and $\varepsilon^5$ for the two nonlinear drags. The reason for this choice is the estimate of the drag remainder in \eqref{br:sharp-error}. The construction parameters are removed with $\varepsilon$ fixed; the remaining artificial terms then vanish together. The correspondence with \cite{BVY} is recorded in Table~\ref{tab:bvy-comparison}.

\begin{table}[!htbp]
\centering
\small
\setlength{\tabcolsep}{4pt}
\renewcommand{\arraystretch}{1.13}
\begin{tabular}{@{}>{\raggedright\hyphenpenalty=10000\arraybackslash}p{.16\linewidth}p{.32\linewidth}p{\dimexpr.52\linewidth-4\tabcolsep\relax}@{}}
\hline
\textbf{Argument}
& \textbf{Construction in \cite{BVY}}
& \textbf{Modification for the present system}\\[3pt]
\hline

Viscosity and capillarity
& The capillary stress is chosen consistently with the general BD viscosity law, see \cite[(1.3), (1.27)--(1.28), Lemma~2.1]{BVY}.
& The choice $\mu(r)=\nu r/2$, $\lambda=0$ makes $\mu'$ constant. No approximation of this coefficient is needed, and the quantum estimate applies to each phase, see \eqref{br:quantum}--\eqref{br:jungel}.\\[6pt]

Pressure estimate
& The scalar law $P(\rho)=a\rho^\gamma$ gives the pressure term in the $\kappa$-entropy dissipation, see \cite[Section~2.2]{BVY}.
& The energy $H(r^+,r^-)$ is convex, but not strictly convex. The bound for $\nabla\sqrt p$ follows after adding the two phase contributions to the entropy, see \eqref{br:pressure-diss}--\eqref{br:H-balance}.\\[6pt]

Augmented approximation
& The effective velocity and drift are independent Galerkin variables. Their relation is recovered in the limit, see \cite[Sections~2.1--2.3]{BVY}.
& The two augmented systems are coupled through $p$. The difference between $b_N$ and $u_N^\sharp$ must be retained in the entropy calculation. It gives \eqref{br:Gerrors}, and the drift is identified in \eqref{br:drift-identification}.\\[6pt]

Pressure near vacuum
& Compactness of the density and of bounded weighted velocity functions allows passage to the scalar pressure terms, see \cite[Lemmas~2.2--2.4 and~4.1]{BVY}.
& We need strong $L^2$ convergence of $r_j^\pm p_j^{1/2-1/\gamma^\pm}G(u_j^\pm)$ for bounded continuous $G$. The cases of positive phase density, phase vacuum and total vacuum are treated separately in \eqref{br:force-coefficient}.\\[6pt]

Renormalised momentum
& Velocity renormalisation and coordinate cutoffs replace the Mellet--Vasseur estimate, see \cite[Remark~1.6, Lemmas~3.4--3.5, Section~4.2]{BVY}.
& The argument applies phase by phase. The pressure term passes by \eqref{br:force-coefficient} with $G=\partial_i\beta$. The defect bound \eqref{br:defect} permits removal of the velocity cutoff after the approximation limit.\\[6pt]

Removal of regularisation
& The cubic drag is removed first, then the quadratic drag, and finally the other coefficients, see \cite[Lemma~4.2]{BVY}.
& We take coefficient $\varepsilon$ for capillarity, artificial pressure and linear drag, and $\varepsilon^5$ for both nonlinear drags. Estimates \eqref{br:sharp-error} and \eqref{br:drag-removal}--\eqref{br:capillary-removal} allow a single final limit.\\[6pt]

Entropy at the initial time
& The $\kappa$-entropy inequality supplies the uniform bounds, see \cite[Theorem~1.2, Section~2.2]{BVY}.
& The prepared data satisfy $E_\kappa^{\varepsilon_j}(0)\to E_\kappa(0)$. The inequality is passed with a time weight, retaining the full physical dissipation. This also yields the strong initial traces, including on vacuum, see Section~\ref{br:sharp-limit}.\\[3pt]
\hline
\end{tabular}
\caption{The construction of \cite{BVY} and its application to the
two-phase system. The augmented formulation and velocity
renormalisation are retained. The pressure estimates and the choice
of approximation coefficients are specified in the last column.}
\label{tab:bvy-comparison}
\end{table}

\subsection{Pressure and internal energy}
\label{br:setting}

Let $\nu>0$, $\kappa\in(0,1)$ and $\gamma^\pm>1$ be fixed. We work on $\mathbb T^3$ and write $Q_T=(0,T)\times\mathbb T^3$, $s_\kappa=\sqrt{\kappa(1-\kappa)}$. The limiting equations are
\begin{subequations}\label{br:target}
\begin{align}
\partial_t r^\pm+\operatorname{div}(r^\pm u^\pm)&=0,
\label{br:target-mass}\\
\partial_t(r^\pm u^\pm)
+\operatorname{div}(r^\pm u^\pm\otimes u^\pm)
+F^\pm-\nu\operatorname{div}(r^\pm \mathbb{D}u^\pm)&=0,
\label{br:target-momentum}
\end{align}
\end{subequations}
where $\mathbb{D}$ and $\mathbb{A}$ denote the symmetric and antisymmetric gradients as in \eqref{sym-antisym}. For nonzero $(r^+,r^-)$, the pressure is the unique positive solution of
\begin{equation}
r^+p^{-1/\gamma^+}+r^-p^{-1/\gamma^-}=1.
\label{br:closure}
\end{equation}
At total vacuum we put $p=0$, and $\Gamma(r^+,r^-)$ denotes the pressure damping coefficient \eqref{C-definition}, defined on $\{p>0\}$. The forces are defined across vacuum, as in \eqref{weak-momentum}, by
\begin{equation}
F^\pm=2r^\pm p^{1/2-1/\gamma^\pm}\nabla\sqrt p,
\label{br:force}
\end{equation}
which vanishes on $\{p=0\}$ by \eqref{pressure-conventions}. The value of $\Gamma$ on $\{p=0\}$ is immaterial for the same reason, since it only ever multiplies $p|\nabla\log p|^2$. On $\{p>0\}$ the sum of these forces is $\nabla p$. For the limit in the individual momentum equations, however, we use the representation \eqref{br:force} for each sign.

We use the identities of Lemma~\ref{pressure-lemma}, and write
\begin{equation}
h_\sigma:=\partial_{r^\sigma}H
=\frac{\gamma^\sigma}{\gamma^\sigma-1}p^{1-1/\gamma^\sigma},
\label{br:H}
\end{equation}
by \eqref{dr-H}. By Lemma~\ref{pressure-lemma}, item 1, the closure gives the bounds
\begin{equation}
(r^\pm)^{\gamma^\pm}\leq p
\leq 2^{\gamma^+}(r^+)^{\gamma^+}
    +2^{\gamma^-}(r^-)^{\gamma^-},
\qquad
\frac{p}{\max\{\gamma^+-1,\gamma^--1\}}
\leq H\leq
\frac{p}{\min\{\gamma^+-1,\gamma^--1\}}.
\label{br:p-bounds}
\end{equation}
In particular, $p$ and $H$ are continuous up to vacuum. For the pressure contribution to the entropy we use the identity \eqref{H-legendre-identity},
\begin{equation}
\sum_{\sigma\in\{+,-\}}\nabla r^\sigma\cdot\nabla h_\sigma
=\Gamma(r^{+},r^{-}) p|\nabla\log p|^2=4\Gamma(r^{+},r^{-})|\nabla\sqrt p|^2.
\label{br:pressure-diss}
\end{equation}
Indeed, for smooth densities satisfying $\partial_t r^\sigma+\operatorname{div}(r^\sigma V^\sigma) =\kappa\nu\Delta r^\sigma$, multiplication by $h_\sigma$ and summation over the phases yield
\begin{equation}
\frac{\mathrm d}{\mathrm dt}\int_{\mathbb T^3}H\,\mathrm dx
+4\kappa\nu\int_{\mathbb T^3}\Gamma|\nabla\sqrt p|^2\,\mathrm dx
=\sum_{\sigma\in\{+,-\}}\int_{\mathbb T^3}
F^\sigma\cdot V^\sigma\,\mathrm dx.
\label{br:H-balance}
\end{equation}
This calculation uses the same viscosity coefficient $\nu$ in both phases. It gives the pressure dissipation for the joint energy, without a separate scalar pressure law for either phase.

Since $0\leq r^\pm p^{-1/\gamma^\pm}\leq1$ by Lemma~\ref{pressure-lemma}, item 1, we also have
\begin{equation}
\|F^\pm\|_{L^2(0,T;L^1)}
\leq
2\|\sqrt p\|_{L^\infty(0,T;L^2)}
 \|\nabla\sqrt p\|_{L^2(Q_T)}.
\label{br:force-bound}
\end{equation}
For $\sqrt p\in L^\infty L^2\cap L^2H^1$, interpolation gives $\sqrt p\in L^{10/3}(Q_T)$, and hence $F^\pm\in L^{5/4}(Q_T)$. These are the bounds required for the pressure term in the velocity-renormalised formulation, see \eqref{br:renorm}.

\subsection{Approximation of the system and the initial data}
\label{br:parameters}

For $0<\varepsilon\leq\varepsilon_*$ we introduce
\begin{subequations}\label{br:regularised}
\begin{align}
\partial_t r^\pm+\operatorname{div}(r^\pm u^\pm)&=0,
\label{br:reg-mass}\\
\partial_t(r^\pm u^\pm)
+\operatorname{div}(r^\pm u^\pm\otimes u^\pm)
+F^\pm-\nu\operatorname{div}(r^\pm \mathbb{D}u^\pm)
&\notag\\
+\varepsilon\nabla(r^\pm)^{10}
-\varepsilon r^\pm\nabla
 \left(\frac{\Delta\sqrt{r^\pm}}{\sqrt{r^\pm}}\right)
+\varepsilon u^\pm
+\varepsilon^5r^\pm|u^\pm|u^\pm
+\varepsilon^5r^\pm|u^\pm|^2u^\pm&=0.
\label{br:reg-momentum}
\end{align}
\end{subequations}
The number $\varepsilon_*>0$ depends only on the fixed physical parameters and is chosen in the entropy estimate below. The exponent $10$ belongs to the artificial pressure and is independent of $\gamma^\pm$. Table~\ref{br:parameter-table} lists the parameters and their role in the construction.

\begin{table}[htbp]
\centering
\small
\renewcommand{\arraystretch}{1.16}
\begin{tabular}{@{}>{\raggedright\hyphenpenalty=10000\arraybackslash}p{.13\linewidth}>{\raggedright\hyphenpenalty=10000\arraybackslash}p{.26\linewidth}p{\dimexpr.61\linewidth-4\tabcolsep\relax}@{}}
\hline
Parameter & Term & Estimate or limit\\
\hline
$\nu,\kappa,\gamma^\pm$
& Viscosity, entropy weight, pressure exponents
& Fixed parameters of the system and the entropy.\\
$\varepsilon$
& Capillarity
& Bounds second derivatives of $\sqrt{r^\pm}$ and identifies the quantum tensor at fixed $\varepsilon$.\\
$\varepsilon$
& Artificial pressure $\varepsilon(r^\pm)^{10}$
& Gives additional density integrability and controls the artificial pressure gradient.\\
$\varepsilon$
& Linear drag $\varepsilon u^\pm$
& Controls the unweighted velocity and the logarithmic density energy at fixed $\varepsilon$.\\
$\varepsilon^5$
& Nonlinear drags
& Gives velocity integrability during the construction. The integrated entropy remainder is $O(\varepsilon)$.\\
$N$
& Galerkin dimension
& $N\to\infty$ with $h,\eta,\varepsilon$ fixed.\\
$h,\eta$
& Smoothing and hyperviscosity
& $h\downarrow0$, then $\eta\downarrow0$, with $\varepsilon$ fixed.\\
$j$
& Index of the initial approximation
& The smooth data determine $\varepsilon_j$ by \eqref{br:data-eps}; $j\to\infty$ removes the remaining artificial terms.\\
\hline
\end{tabular}
\caption{Approximation parameters and the estimates they provide.
The order of the construction limits is $N\to\infty$,
$h\downarrow0$, $\eta\downarrow0$, followed by $j\to\infty$.}
\label{br:parameter-table}
\end{table}
The nonlinear drag coefficient must tend to zero faster than the capillary coefficient. More precisely, if it is denoted by $a$, the cubic contribution to the entropy is bounded by $C_T(a/\varepsilon)^{1/4}$. The choice $a=\varepsilon^5$ gives $C_T\varepsilon$. A power greater than one would also give a vanishing remainder; the present choice fixes its rate.

For positive densities we set
\[
v^\pm=u^\pm+\kappa\nu\nabla\log r^\pm,
\qquad
w^\pm=\nu s_\kappa\nabla\log r^\pm,
\qquad
\Phi(r)=r-\log r-1.
\]
The entropy of the approximate system is
\begin{equation}
E_\kappa^\varepsilon
=E_\kappa+
\varepsilon\sum_{\sigma\in\{+,-\}}\int_{\mathbb T^3}
\left(
|\nabla\sqrt{r^\sigma}|^2+\frac{(r^\sigma)^{10}}9
+\kappa\nu\Phi(r^\sigma)
\right)\,\mathrm dx,
\label{br:Eeps}
\end{equation}
where
\begin{equation}
E_\kappa
=\int_{\mathbb T^3}
\left[
H+\sum_{\sigma\in\{+,-\}}
\left\{
\frac12|\Lambda^\sigma+2\kappa\nu\nabla\sqrt{r^\sigma}|^2
+2\kappa(1-\kappa)\nu^2|\nabla\sqrt{r^\sigma}|^2
\right\}
\right]\,\mathrm dx,
\quad \Lambda^\sigma=\sqrt{r^\sigma}u^\sigma.
\label{br:entropy}
\end{equation}
The expression \eqref{br:entropy} is meaningful also on vacuum. We will use it in the limit in place of the logarithmic expressions for $v^\pm,w^\pm$.

\paragraph{Initial data.}
Assume that $\sqrt{r_0^\pm}\in H^1$, $H(r_0^+,r_0^-)\in L^1$, $\Lambda_0^\pm\in L^2$, and $\Lambda_0^\pm=0$ on $\{r_0^\pm=0\}$. We suppose that the phase masses $M^\pm=\int r_0^\pm$ are positive. Let $\omega_j$ be periodic mollifiers and $a_j\downarrow0$. Define
\[
r_{0,j}^\pm
=\frac{M^\pm}{M^\pm+a_j|\mathbb T^3|}
  \bigl(\omega_j*r_0^\pm+a_j\bigr),
\qquad
u_{0,j}^\pm=\frac{\Lambda_{0,j}^\pm}{\sqrt{r_{0,j}^\pm}},
\]
where $\Lambda_{0,j}^\pm$ are smooth and converge to $\Lambda_0^\pm$ in $L^2$. The densities are positive and have masses $M^\pm$. Moreover,
\begin{equation}
\sqrt{r_{0,j}^\pm}\to\sqrt{r_0^\pm}\ \hbox{in }H^1,
\quad
\sqrt{r_{0,j}^\pm}u_{0,j}^\pm\to\Lambda_0^\pm\ \hbox{in }L^2,
\quad
H(r_{0,j}^+,r_{0,j}^-)\to H(r_0^+,r_0^-)\ \hbox{in }L^1.
\label{br:data-convergence}
\end{equation}
For the gradients we use Cauchy--Schwarz under convolution and obtain
\begin{align*}
    \ITT|\nabla\sqrt{\omega_j*r_0^\pm+a_j}|^2 \leq\ITT|\nabla\sqrt{r_0^\pm}|^2.
\end{align*}
Weak lower semicontinuity then gives convergence of the norms. The assertion for $H$ follows from \eqref{br:p-bounds}, convergence of the densities in $L^{\gamma^\pm}$, and uniform integrability.

Let $A_j$ be the sum of the three added integrals in \eqref{br:Eeps} at the initial time, including the factor $\kappa\nu$ in the logarithmic term. Having fixed the smooth data, choose a decreasing sequence $\varepsilon_j\downarrow0$ such that
\begin{equation}
0<\varepsilon_j\leq
\min\left\{\varepsilon_*,\,\frac1{j(1+A_j)}\right\}.
\label{br:data-eps}
\end{equation}
It follows that the artificial initial energies tend to zero and
\begin{equation}
E_\kappa^{\varepsilon_j}(0)\longrightarrow E_\kappa(0).
\label{br:initial-sharp}
\end{equation}
We also choose a subsequence for which the densities and $\Lambda_{0,j}^\pm$ converge almost everywhere. For every bounded continuous $\beta$, this gives
\begin{equation}
r_{0,j}^\pm\beta(u_{0,j}^\pm)
\longrightarrow r_0^\pm\beta(u_0^\pm)
\quad\hbox{in }L^1.
\label{br:initial-renormalised}
\end{equation}
To see this, note that the velocities converge almost everywhere on $\{r_0^\pm>0\}$, while on its complement the density factor tends to zero. Uniform integrability follows from the $L^1$ convergence of the densities. Thus Vitali's theorem applies. This convergence will be used for the initial term in the renormalised equations.

\subsection{A priori estimates}
\label{br:estimates}

We derive estimates independent of $\varepsilon$ for smooth positive solutions of \eqref{br:regularised}. The augmented equations give the balance
\begin{equation}
\frac{\mathrm d}{\mathrm dt}E_\kappa^\varepsilon
+d_{\mathrm{phys}}+d_{\mathrm{art}}^\varepsilon
=\mathcal R^\varepsilon,
\label{br:balance}
\end{equation}
where
\begin{align}
d_{\mathrm{phys}}
&=\nu\sum_\sigma\int_{\mathbb T^3}
r^\sigma\bigl((1-\kappa)|\mathbb{D}u^\sigma|^2+\kappa|\mathbb{A}u^\sigma|^2\bigr)
\,\mathrm dx
+4\kappa\nu\int_{\mathbb T^3}\Gamma|\nabla\sqrt p|^2\,\mathrm dx,
\label{br:dphys}\\
d_{\mathrm{art}}^\varepsilon
&=\sum_\sigma\int_{\mathbb T^3}
\left[
\frac{2\kappa\nu\varepsilon}{5}|\nabla(r^\sigma)^5|^2
+\frac{\kappa\nu\varepsilon}{2}r^\sigma
        |\nabla^2\log r^\sigma|^2
+\varepsilon|u^\sigma|^2+\varepsilon^5r^\sigma|u^\sigma|^3+\varepsilon^5r^\sigma|u^\sigma|^4\right]\,\mathrm dx,
\label{br:dart}\\
\mathcal R^\varepsilon
&=-\kappa\nu\varepsilon^5\sum_\sigma\int_{\mathbb T^3}
r^\sigma
\bigl(|u^\sigma|u^\sigma+|u^\sigma|^2u^\sigma\bigr)
\cdot\nabla\log r^\sigma\,\mathrm dx.
\label{br:Rdrag}
\end{align}
The sums over $\sigma$ are taken over $\{+,-\}$. The pressure term follows from \eqref{br:H-balance}. The artificial pressure gives $\varepsilon\int r^{10}/9$ in the energy and $2\kappa\nu\varepsilon\int|\nabla r^5|^2/5$ in the dissipation. For the capillarity contribution we use
\begin{equation}
2r\nabla\left(\frac{\Delta\sqrt r}{\sqrt r}\right)
=\operatorname{div}(r\nabla^2\log r),
\qquad
\int_{\mathbb T^3}\frac{\Delta\sqrt r}{\sqrt r}\Delta r\,\mathrm dx
=\frac12\int_{\mathbb T^3}r|\nabla^2\log r|^2\,\mathrm dx.
\label{br:quantum}
\end{equation}
For the linear drag, the continuity equation implies $\int u\cdot\nabla\log r=\frac{\mathrm d}{\mathrm dt}\int\Phi(r)$. It is therefore included in the energy, leaving the two nonlinear terms in \eqref{br:Rdrag} to be estimated.

For the quadratic drag, integration by parts gives, in each phase,
\[
\left|\ITT r|u|u\cdot\nabla\log r\right|
=\left|\ITT r\,\operatorname{div}(|u|u)\right|
\leq C\ITT r|u||\mathbb{D}u|.
\]
Young's inequality absorbs a fraction of the viscous dissipation and leaves $C\varepsilon^{10}E_\kappa^\varepsilon$. For the cubic drag, we use
\begin{equation}
\ITT r|\nabla\log r|^4\leq C\ITT r|\nabla^2\log r|^2,\label{br:jungel}
\end{equation}
which is the quantum estimate of \cite[Lemma~2.1]{BVY} for linear viscosity. Since $\varepsilon^5/\varepsilon=\varepsilon^4$, the cubic cross term is absorbed by fractions of the quartic drag and the capillary dissipation for $\varepsilon_*$ sufficiently small. Gr{\"o}nwall's inequality yields $E_\kappa^\varepsilon(t)\leq E_\kappa^\varepsilon(0) \exp(C\varepsilon^{10}t)$, and hence
\begin{align}
&\|\sqrt{r^\pm}\|_{L^\infty H^1}
+\|\sqrt{r^\pm}u^\pm\|_{L^\infty L^2}
+\|\sqrt{r^\pm}\nabla u^\pm\|_{L^2(Q_T)}
+\|p\|_{L^\infty L^1}
+\|\nabla\sqrt p\|_{L^2(Q_T)}\leq C_T,
\label{br:physical-bounds}\\
&\varepsilon\|(r^\pm)^{10}\|_{L^\infty L^1}
+\varepsilon\|\nabla(r^\pm)^5\|_{L^2(Q_T)}^2
+\varepsilon\|u^\pm\|_{L^2(Q_T)}^2
+\varepsilon\|\Phi(r^\pm)\|_{L^\infty L^1}\leq C_T,
\label{br:artificial-bounds}\\
&\varepsilon^5\int_{Q_T}r^\pm
       \bigl(|u^\pm|^3+|u^\pm|^4\bigr)
+\varepsilon\int_{Q_T}
\left(
|\nabla^2\sqrt{r^\pm}|^2
+|\nabla(r^\pm)^{1/4}|^4
+r^\pm|\nabla^2\log r^\pm|^2
\right)\leq C_T.
\label{br:quantum-bounds}
\end{align}
The constant $C_T$ depends on the initial entropy bound, the phase masses, $T$, the domain, and $\nu,\kappa,\gamma^\pm$. It is independent of $\varepsilon$. In particular, the weights in \eqref{br:artificial-bounds}--\eqref{br:quantum-bounds} cannot be discarded when $\varepsilon$ tends to zero.

\paragraph{Estimate of the entropy remainder.}
To recover the full dissipation, we return to \eqref{br:balance} and estimate the remainder using the bounds just obtained. We claim that
\begin{equation}
\sup_{0\leq t\leq T}
\left|\int_0^t\mathcal R^\varepsilon(s)\,\mathrm ds\right|
\leq C_T(\varepsilon^5+\varepsilon)\leq C_T\varepsilon.
\label{br:sharp-error}
\end{equation}
For the quadratic term this follows from Cauchy--Schwarz and \eqref{br:physical-bounds}. For the cubic term, H\"older's inequality and \eqref{br:jungel} give
\[
\varepsilon^5\int_{Q_T}r|u|^3|\nabla\log r|
\leq
\left(\varepsilon^5\int_{Q_T}r|u|^4\right)^{3/4}
\left(\varepsilon^5\int_{Q_T}r|\nabla\log r|^4\right)^{1/4}
\leq C_T\varepsilon.
\]
Inserting these bounds into \eqref{br:balance}, and dropping only the artificial dissipation, gives
\begin{equation}
E_\kappa^\varepsilon(t)
+\int_0^t d_{\mathrm{phys}}(s)\,\mathrm ds
\leq E_\kappa^\varepsilon(0)+C_T\varepsilon
\quad\hbox{for almost every }t.
\label{br:almost-sharp}
\end{equation}
Thus the coefficients of the physical dissipation are unchanged, and the error tends to zero along \eqref{br:data-eps}.

\subsection{Construction of the approximate solutions}
\label{br:construction}

We construct, for fixed $\varepsilon\in(0,\varepsilon_{*}]$ and smooth positive initial data, a global weak solution of \eqref{br:regularised} satisfying the bounds \eqref{br:physical-bounds}--\eqref{br:quantum-bounds} and the entropy inequality \eqref{br:almost-sharp}. The effective velocity and the drift are first treated as independent variables, as in \cite{BDZ,BVY}. Their relation is established after the Galerkin limit.

Fix $\varepsilon>0$ and smooth positive initial data. Let $X_N$ be nested spaces of trigonometric vector fields. For each phase take $V_N,Z_N\in X_N$ and solve the parabolic equation
\begin{equation}
\partial_t r_N+\operatorname{div}(r_N[V_N]_h)
-\kappa\nu\Delta r_N=0.
\label{br:Gmass}
\end{equation}
Only the vector fields are projected onto $X_N$, and the density is obtained directly from \eqref{br:Gmass}. Omitting the phase index, we introduce
\begin{equation}
b_N=[V_N]_h-\kappa\nu\nabla\log r_N,\qquad
u_N^\sharp=V_N-\kappa\nu\nabla\log r_N,\qquad
q_N=\frac{\Delta\sqrt{r_N}}{\sqrt{r_N}}.
\label{br:Gfields}
\end{equation}
Here $b_N$ is the transport field and $u_N^\sharp$ is the velocity used in the drag terms. In particular, $b_N=u_N^\sharp+([V_N]_h-V_N)$. At this level $Z_N$ cannot be substituted for $\nu s_\kappa\nabla\log r_N$ in these definitions.

The force in the effective-velocity equation is
\begin{equation}
\mathcal F_N
=F_N+\varepsilon\nabla r_N^{10}
-\varepsilon r_N\nabla q_N
+\varepsilon u_N^\sharp
+\varepsilon^5r_N|u_N^\sharp|u_N^\sharp
+\varepsilon^5r_N|u_N^\sharp|^2u_N^\sharp.
\label{br:Gforce}
\end{equation}
The pressure $\mathcal{P}(r_N^+,r_N^-)$ determines $F_N^\pm$ and couples the two systems. The vector equations read, for all $\phi,\psi\in X_N$,
\begin{align}
0={}&
\frac{\mathrm d}{\mathrm dt}\int_{\mathbb T^3}r_NV_N\cdot\phi
-\int_{\mathbb T^3}r_NV_N\otimes b_N:\nabla\phi
\notag\\
&+\nu\int_{\mathbb T^3}r_N
\bigl((1-\kappa)\mathbb{D}V_N+\kappa \mathbb{A}V_N-s_\kappa\nabla Z_N\bigr):\nabla\phi
+\int_{\mathbb T^3}\mathcal F_N\cdot\phi
\notag\\
&+\eta\int_{\mathbb T^3}
\left(\Delta^2V_N\cdot\Delta^2\phi
+(1+|\nabla V_N|^2)\nabla V_N:\nabla\phi\right),
\label{br:GV}\\
0={}&
\frac{\mathrm d}{\mathrm dt}\int_{\mathbb T^3}r_NZ_N\cdot\psi
-\int_{\mathbb T^3}r_NZ_N\otimes b_N:\nabla\psi
\notag\\
&+\kappa\nu\int_{\mathbb T^3}r_N\nabla Z_N:\nabla\psi
-\nu s_\kappa\int_{\mathbb T^3}r_N(\nabla V_N)^{\mathsf T}:\nabla\psi.
\label{br:GZ}
\end{align}
The last term in \eqref{br:GZ} agrees with the transposed-gradient term in the differentiated continuity equation.

We set $r_N(0)=r_0$ and take $V_N(0),Z_N(0)$ to be the $L^2(r_0\,\mathrm dx)$ projections of $u_0+\kappa\nu\nabla\log r_0$ and $\nu s_\kappa\nabla\log r_0$, respectively. They converge strongly and their quadratic energies do not exceed those of the data.

\paragraph{The approximate entropy balance.}
Testing \eqref{br:GV}, \eqref{br:GZ} by $V_N,Z_N$, respectively, gives the energy $\frac12\int r_N(|V_N|^2+|Z_N|^2)$ and the viscous contribution
\begin{equation}
d_{N,\mathrm{vis}}
=\nu\sum_\sigma\ITT
r_N^\sigma
\left(
\left|\sqrt{1-\kappa}\,\mathbb{D}V_N^\sigma
-\sqrt\kappa\,\nabla Z_N^\sigma\right|^2
+\kappa|\mathbb{A}V_N^\sigma|^2
\right).
\label{br:Gsquare}
\end{equation}
Adding $\int H$ and the three artificial density energies from \eqref{br:Eeps}, we obtain $E_N^{\mathrm{gal}}$. With $d_N=[V_N]_h-V_N$, its balance is
\begin{equation}
\frac{\mathrm d}{\mathrm dt}E_N^{\mathrm{gal}}
+d_{N,\mathrm{vis}}+d_{N,p}
+d_{N,\mathrm{art}}+\eta\mathcal V_N
=R_{N,h}+\mathcal R_N.
\label{br:Gbalance}
\end{equation}
Here $d_{N,p}=4\kappa\nu\int\Gamma_N|\nabla\sqrt{p_N}|^2$, with $\Gamma_N=\Gamma(r_N^+,r_N^-)$, $d_{N,\mathrm{art}}$ is \eqref{br:dart} with $r_N,u_N^\sharp$, $\mathcal R_N$ is \eqref{br:Rdrag} with the same substitution, and
\[
\mathcal V_N=\sum_\sigma\ITT
\left(|\Delta^2V_N^\sigma|^2
+|\nabla V_N^\sigma|^2+|\nabla V_N^\sigma|^4\right).
\]
The smoothing error is
\begin{equation}
R_{N,h}
=\sum_\sigma\left[
\ITT\bigl(F_N^\sigma+\varepsilon\nabla(r_N^\sigma)^{10}
-\varepsilon r_N^\sigma\nabla q_N^\sigma\bigr)\cdot d_N^\sigma
+\kappa\nu\varepsilon\ITT
d_N^\sigma\cdot\nabla\log r_N^\sigma
\right].
\label{br:Gerrors}
\end{equation}
The last integral results from testing \eqref{br:Gmass} with $\Phi'(r_N)$, and the transport field in that equation differs from $u_N^\sharp$ by $d_N$.

The pressure contribution satisfies
\begin{equation}
\left|\sum_\sigma\ITT F_N^\sigma\cdot d_N^\sigma\right|
\leq
\theta\|\nabla\sqrt{p_N}\|_2^2
+C_\theta h^2\|p_N\|_1
\sum_\sigma\|\Delta^2V_N^\sigma\|_2^2.
\label{br:Gpressure-error}
\end{equation}
We have used $\|[V]_h-V\|_{W^{1,\infty}} \leq Ch\|\Delta^2V\|_2$. The artificial pressure is treated in the same way, with $\sqrt\varepsilon\,r_N^5$ in place of $\sqrt{p_N}$. Integrating the capillary error by parts gives $\varepsilon\int q_N\operatorname{div}(r_Nd_N)$, whence
\begin{equation}
|\varepsilon\ITT q_N\operatorname{div}(r_Nd_N)|
\leq
\theta\varepsilon\|\nabla^2\sqrt{r_N}\|_2^2
+C_\theta\varepsilon
\bigl(M+\|\nabla\sqrt{r_N}\|_2^2\bigr)
\|d_N\|_{W^{1,\infty}}^2.\label{br:Gcapillary-error}
\end{equation}
The first term is absorbed by the capillary dissipation. To estimate $\mathcal R_N$, we cannot yet use the physical velocity-gradient bound, since $Z_N$ is independent of the density. Young's inequality and \eqref{br:jungel} instead give
\[
|\mathcal R_N|
\leq
\frac14\varepsilon^5\sum_\sigma\ITT
r_N^\sigma\bigl(|u_N^\sharp|^3+|u_N^\sharp|^4\bigr)
+c\,\varepsilon\sum_\sigma\ITT
r_N^\sigma|\nabla^2\log r_N^\sigma|^2
+C\varepsilon^{17}\sum_\sigma M^\sigma.
\]
Here $c$ is smaller than the capillary coefficient when $\varepsilon_*$ is sufficiently small. The last term comes from Young's inequality applied to $\varepsilon^5r|\nabla\log r|^3$ in the quadratic-drag estimate.

These bounds give continuation at fixed $\varepsilon,\eta,T$. On an interval where the energy is bounded, hyperviscosity controls $\int_0^T\|\nabla V_N\|_\infty$ uniformly in $N,h$. The maximum principle for \eqref{br:Gmass} gives upper and positive lower bounds for $r_N$, which also bound the last integral in \eqref{br:Gerrors}. Choose $\theta$ first and then $h$ small relative to $\eta$ and the energy bound. The dissipative terms absorb the errors containing $\theta$, and the remaining errors close the energy bound. The local fixed-point solution consequently extends to $[0,T]$. These constants may depend on the smooth data and on $\varepsilon,\eta$.

\paragraph{The Galerkin limit.}
Let $N\to\infty$, with $h,\eta,\varepsilon$ fixed. The parabolic equation and the positive density bounds give compactness of $r_N$; hyperviscosity gives compactness of $V_N$. The equation for $Z_N$ is linear parabolic once the other fields are fixed. The pressure is smooth on the compact positive-density set determined by these bounds. Thus it passes to the limit together with the densities, as in \cite[Section~2.3]{BVY}.

\paragraph{Identification of the drift.}
We next let $h\downarrow0$, keeping $\eta,\varepsilon$ fixed. After the Galerkin limit, put $g=\nu s_\kappa\nabla\log r$. Differentiation of the continuity equation gives the equation for $g$, with $(\nabla[V]_h)^{\mathsf T}$ in place of $(\nabla V)^{\mathsf T}$ in \eqref{br:GZ}. Subtracting these equations and testing by $Z-g$, we obtain
\begin{equation}
\frac12\ITT r|Z-g|^2(t)
+\frac{\kappa\nu}{2}\int_0^t\!\!\ITT r|\nabla(Z-g)|^2
\leq
\frac{\nu(1-\kappa)}2
\int_0^t\!\!\ITT r|\nabla(V-[V]_h)|^2
\longrightarrow0.
\label{br:drift-identification}
\end{equation}
The initial difference is zero by convergence of the weighted projections. Hence $Z=g$ in the limit. The augmented energy and \eqref{br:Gsquare} now coincide with their physical expressions. At fixed $\eta$, the estimates \eqref{br:Gpressure-error}--\eqref{br:Gcapillary-error}, together with the lower bound on the densities from the maximum principle for \eqref{br:Gmass}, which is uniform in $h$, show that the smoothing error $R_{N,h}$ in \eqref{br:Gerrors} vanishes as $h\downarrow0$. 

\paragraph{Removal of hyperviscosity.}
Let $\eta\downarrow0$, with $\varepsilon>0$ fixed. The drag bounds from the first integral on the left hand side in \eqref{br:quantum-bounds} give uniform integrability of the kinetic flux, and the capillary bounds from the second integral on the left hand side \eqref{br:quantum-bounds} give strong convergence of $\nabla\sqrt r$ and identify the quantum tensor, see \cite[Section~2.3, pp.~1819--1822]{BVY}. Against a smooth test function, the linear hyperviscosity is $O(\sqrt\eta)$ and its cubic-gradient part is $O(\eta^{1/4})$. Both terms therefore vanish. The bound on $\varepsilon\|\Phi(r^\pm)\|_{L^\infty L^1}$ in \eqref{br:artificial-bounds} gives $r^\pm>0$ almost everywhere for fixed $\varepsilon$, but no lower bound uniform in $\varepsilon$.

For the entropy we use \eqref{br:Gbalance} with $\mathcal R_N$ retained on the right-hand side, and \eqref{br:sharp-error}. After integration with a nonnegative time weight, lower semicontinuity retains the full physical dissipation; the argument is given in Section~\ref{br:sharp-limit}. Only the bound $C_T\varepsilon$ for the integrated drag remainder is needed here.

\paragraph{Existence for fixed regularisation.}\label{br:regularised-existence}
For smooth positive initial densities, smooth initial velocities and sufficiently small $\varepsilon>0$, system \eqref{br:regularised} has a global weak solution satisfying \eqref{br:physical-bounds}--\eqref{br:quantum-bounds}, the compatibility identity \eqref{weak-compatibility}, and \eqref{br:almost-sharp}. The estimates are uniform for bounded initial regularised entropies and phase masses.

\subsection{Compactness and identification of the pressure forces}
\label{br:compactness}

Apply the preceding construction to the data and the coefficients $\varepsilon_j$ chosen in \eqref{br:data-eps}. For the resulting sequence, $\sqrt{r_j^\pm}$ is bounded in $L^\infty H^1$, $\Lambda_j^\pm=\sqrt{r_j^\pm}u_j^\pm$ in $L^\infty L^2$, and $\mathcal{T}_j^\pm=\sqrt{r_j^\pm}\nabla u_j^\pm$ in $L^2$. We use the identities
\[
\nabla r_j^\pm=2\sqrt{r_j^\pm}\nabla\sqrt{r_j^\pm},
\qquad
\nabla(r_j^\pm u_j^\pm)
=\sqrt{r_j^\pm}\mathcal{T}_j^\pm
+2\Lambda_j^\pm\otimes\nabla\sqrt{r_j^\pm}
\]
to bound the spatial gradients of the densities and momenta. The equations also bound $\partial_t r_j^\pm$ in $L^\infty W^{-1,3/2}$ and $\partial_t(r_j^\pm u_j^\pm)$ in $L^1H^{-7}$. The artificial forces are controlled by the weighted estimates \eqref{br:artificial-bounds}--\eqref{br:quantum-bounds}. The compactness argument of \cite[Lemmas~2.2--2.4]{BVY} gives, after extraction,
\begin{equation}
r_j^\pm\to r^\pm\quad\hbox{in }C([0,T];L^q),\quad 1\leq q<3,
\qquad
r_j^\pm u_j^\pm\to r^\pm u^\pm\quad\hbox{in }L^1(Q_T),
\label{br:compact}
\end{equation}
and almost everywhere. In particular, $u_j^\pm\to u^\pm$ almost everywhere on $\{r^\pm>0\}$. We set $u^\pm=0$ on vacuum. For any bounded continuous $G$, it follows that
\begin{equation}
\sqrt{r_j^\pm}\,G(u_j^\pm)
\longrightarrow\sqrt{r^\pm}\,G(u^\pm)
\quad\hbox{strongly in }L^2(Q_T).
\label{br:weighted-velocity}
\end{equation}
Indeed, convergence holds pointwise on the positive-density set, and the expression tends to zero on vacuum. Its square is bounded by $\|G\|_\infty^2r_j^\pm$, so Vitali's theorem applies.

\paragraph{The pressure forces.}
The bounds on $\sqrt{p_j}$ in \eqref{br:physical-bounds} and the continuity of the closure give
\begin{equation}
\|p_j\|_{L^{5/3}(Q_T)}\leq C_T,\qquad
p_j\to p\ \hbox{in }L^q(Q_T)\ (1\leq q<5/3),
\qquad
H(r_j^+,r_j^-)\to H(r^+,r^-)\ \hbox{in }L^1(Q_T).
\label{br:pressure-compact}
\end{equation}
The $L^{5/3}$ estimate ensures uniform integrability. Consequently, $\sqrt{p_j}\to\sqrt p$ strongly in $L^2$, and $\nabla\sqrt{p_j}\rightharpoonup\nabla\sqrt p$ weakly in $L^2$.

It remains to include the factor $r_j^\pm p_j^{-1/\gamma^\pm}$ and the bounded velocity factor. Set $A_j^\pm=r_j^\pm p_j^{1/2-1/\gamma^\pm}G(u_j^\pm)$. On $\{p>0,r^\pm>0\}$ all factors converge. On $\{p>0,r^\pm=0\}$, we have $r_j^\pm p_j^{-1/\gamma^\pm}\to0$. On total vacuum, $|A_j^\pm|\leq\|G\|_\infty\sqrt{p_j}\to0$. Together with $|A_j^\pm|^2\leq\|G\|_\infty^2p_j$ this proves
\begin{equation}
r_j^\pm p_j^{1/2-1/\gamma^\pm}G(u_j^\pm)
\to r^\pm p^{1/2-1/\gamma^\pm}G(u^\pm)\quad\hbox{strongly in }L^2(Q_T).
\label{br:force-coefficient}
\end{equation}
Pairing this convergence with the weak convergence of $\nabla\sqrt{p_j}$ identifies each pressure force in distributions. No convergence of $r_j^\pm p_j^{-1/\gamma^\pm}$ is needed on total vacuum. The choice $G=\partial_i\beta$ gives the convergence required for the renormalised pressure term.

\subsection{Renormalisation and the final limit}
\label{br:renormalisation}

The convergence in \eqref{br:compact} is insufficient to identify $r_j^\pm u_j^\pm\otimes u_j^\pm$. We therefore use the velocity-renormalised formulation of \cite{LV,BVY}, whose bounded velocity factors pass to the limit by \eqref{br:weighted-velocity}. The momentum equations will be recovered from the limiting renormalised equations.

At fixed $\varepsilon$, omit the phase index and denote
\[
S=\nu\mathcal{T}^s+\frac{\varepsilon}{2}\sqrt r\,\nabla^2\log r,
\qquad
f=-F-\varepsilon\nabla r^{10}-\varepsilon u
-\varepsilon^5r|u|u-\varepsilon^5r|u|^2u.
\]
The factor $1/2$ in $S$ follows from \eqref{br:quantum}. For every $\beta\in C_b^2(\mathbb R^3)$ we have
\begin{align}
\partial_t(r\beta(u))+\operatorname{div}(ru\beta(u))
-\partial_b\bigl(\sqrt r\,S_{ab}\partial_a\beta(u)\bigr)
&=f_a\partial_a\beta(u)
-S_{ab}\mathcal{T}_{cb}\partial_{ac}\beta(u),
\label{br:renorm}\\
\sqrt r\,\partial_a\beta(u)\mathcal{T}_{ab}
&=\partial_b(r\beta(u))
-2\sqrt r\,\beta(u)\partial_b\sqrt r.
\label{br:renorm-compat}
\end{align}
with summation over repeated Cartesian indices. These identities follow by density truncation and mollification at fixed $\varepsilon>0$, using \cite[Lemmas~3.1 and~3.3--3.5]{BVY}. By \eqref{br:force-bound} and \eqref{br:physical-bounds}--\eqref{br:quantum-bounds}, each term in the definition of $f$ above is in $L^{5/4}(Q_T)$ at fixed $\varepsilon$. In particular, the pressure force is multiplied only by a bounded velocity function, so no differentiation of $F$ is required.

The last term of \eqref{br:renorm} is bounded in $L^1$ by $C_T\|\nabla^2\beta\|_\infty$, independently of $\varepsilon$. After extraction, its weak limit is a measure $R_\beta$ satisfying
\begin{equation}
\|R_\beta\|_{\mathcal M(Q_T)}
\leq C_T\|\nabla^2\beta\|_\infty.
\label{br:defect}
\end{equation}
This bound will be used with approximations of coordinate functions whose Hessians tend to zero.

\paragraph{Vanishing artificial terms.}
Along $\varepsilon_j\downarrow0$, the drag bounds in \eqref{br:artificial-bounds}--\eqref{br:quantum-bounds} give
\begin{align}
\|\varepsilon_j u_j^\pm\|_{L^2(Q_T)}\leq C_T\varepsilon_j^{1/2},\ \ \|\varepsilon_j^5r_j^\pm|u_j^\pm|u_j^\pm\|_{L^1(Q_T)}\leq C_T\varepsilon_j^{5/3},\ \ \|\varepsilon_j^5r_j^\pm|u_j^\pm|^2u_j^\pm\|_{L^1(Q_T)} \leq C_T\varepsilon_j^{5/4}.
\label{br:drag-removal}
\end{align}
For the artificial pressure put $z_j^\pm=\sqrt{\varepsilon_j}(r_j^\pm)^5$. Interpolation gives $\|(z_j^\pm)^2\|_{L^{5/3}}\leq C_T$, while $(z_j^\pm)^2=\varepsilon_j(r_j^\pm)^{10}\to0$ almost everywhere. Thus $(z_j^\pm)^2\to0$ in $L^1$, and
\begin{equation}
\|\nabla(\varepsilon_j(r_j^\pm)^{10})\|_{L^1}
\leq2\|z_j^\pm\|_{L^2}\|\nabla z_j^\pm\|_{L^2}
\longrightarrow0.
\label{br:high-pressure-removal}
\end{equation}
The capillary part of the stress satisfies
\begin{equation}
\left\|
\frac{\varepsilon_j}{2}\sqrt{r_j^\pm}
\nabla^2\log r_j^\pm
\right\|_{L^2(Q_T)}
\leq C_T\sqrt{\varepsilon_j}\longrightarrow0.
\label{br:capillary-removal}
\end{equation}
Its product with $\mathcal{T}_j$ therefore tends to zero in $L^1$ as well. The force estimates remain valid after multiplication by the bounded function $\partial_a\beta$.

Using \eqref{br:weighted-velocity} and \eqref{br:force-coefficient} for the remaining terms, we obtain
\begin{equation}
\partial_t(r^\pm\beta(u^\pm))
+\operatorname{div}(r^\pm u^\pm\beta(u^\pm))
-\nu\partial_b
\bigl(\sqrt{r^\pm}\mathcal{T}_{ab}^{\pm,s}\partial_a\beta(u^\pm)\bigr)
=-F_a^\pm\partial_a\beta(u^\pm)+R_\beta^\pm,
\label{br:limit-renorm}
\end{equation}
together with \eqref{br:renorm-compat} and the initial trace \eqref{br:initial-renormalised}. The transport term passes by the strong $L^1$ convergence of the momenta and boundedness of $\beta$; its contribution on vacuum vanishes with the limiting momentum.

\paragraph{Recovery of the momentum equations.}
For the first coordinate, choose $\chi\in C_c^\infty(\mathbb R)$, $0\leq\chi\leq1$, with $\chi=1$ on $[-1,1]$, and put
\[
\beta_L(y)=
L\left(\int_0^{y_1/L}\chi(s)\,\mathrm ds\right)
\chi(y_2/L)\chi(y_3/L).
\]
Then $|\beta_L(y)|\leq|y_1|$, $\nabla\beta_L\to(1,0,0)$ boundedly, and $\|\nabla^2\beta_L\|_\infty\leq C/L$. Letting $L\to\infty$ in \eqref{br:limit-renorm}, we dominate the transport by $r^\pm|u^\pm|^2$, the stress by $C\sqrt{r^\pm}|\mathcal{T}^\pm|$, and the force by $C|F^\pm|$. The defect vanishes by \eqref{br:defect}. Repeating this argument for each coordinate gives \eqref{br:target-momentum}. From \eqref{br:renorm-compat} we also recover
\begin{equation}
\sqrt{r^\pm}\mathcal{T}_{ab}^\pm
=\partial_b(\sqrt{r^\pm}\Lambda_a^\pm)
-2\Lambda_a^\pm\partial_b\sqrt{r^\pm}.
\label{br:compatibility}
\end{equation}
Here the cutoff is removed in the limiting equations, after $j\to\infty$.

We set the weak $L^2$ limits of $\Lambda_j^\pm,\mathcal{T}_j^\pm$ to zero on $\{r^\pm=0\}$. This leaves their products with $\sqrt{r^\pm}$ unchanged. Since $\nabla\sqrt{r^\pm}=0$ almost everywhere on that set, it can only decrease the entropy and dissipation.

\subsection{Passage to the entropy inequality and initial traces}
\label{br:sharp-limit}

We pass to \eqref{br:almost-sharp}. Weak lower semicontinuity applies to the quadratic terms. For the pressure dissipation, first restrict to $\{p>a\}$, where $a>0$. On this set $\Gamma(r_j^+,r_j^-)\to\Gamma(r^+,r^-)$ almost everywhere, with uniform positive upper and lower bounds. Therefore
\[
\mathbf 1_{\{p>a\}}\sqrt{\Gamma(r_j^+,r_j^-)}\,\nabla\sqrt{p_j}
\rightharpoonup
\mathbf 1_{\{p>a\}}\sqrt{\Gamma(r^+,r^-)}\,\nabla\sqrt p
\quad\hbox{in }L^2(Q_T).
\]
Lower semicontinuity followed by $a\downarrow0$ gives the pressure bound, since $\nabla\sqrt p=0$ almost everywhere on vacuum. The argument remains valid with a bounded nonnegative time weight.

Let $\zeta\in C_c^\infty(0,T)$, $\zeta\geq0$. Multiplying \eqref{br:almost-sharp} by $\zeta(t)$ and integrating in $t$ gives the weight $\eta_\zeta(s)=\int_s^T\zeta(t)\,\mathrm dt$ on the dissipation. This permits passage to the limit without convergence of the energies at a fixed endpoint. By \eqref{br:initial-sharp}, lower semicontinuity and $C_T\varepsilon_j\to0$, we obtain
\[
\int_0^T\zeta(t)
\left[
E_\kappa(t)+\int_0^t d_{\mathrm{phys}}(s)\,\mathrm ds
-E_\kappa(0)
\right]\mathrm dt\leq0,
\]
where $d_{\mathrm{phys}}$ is understood with $|\mathcal{T}^{\pm,s}|^2$ and $|\mathcal{T}^{\pm,a}|^2$ in place of $r^\pm|\mathbb{D}u^\pm|^2$ and $r^\pm|\mathbb{A}u^\pm|^2$. As $\zeta$ was arbitrary, we obtain
\begin{equation}
E_\kappa(t)
+\nu\sum_\sigma\int_0^t\!\!\int_{\mathbb T^3}
\bigl((1-\kappa)|\mathcal{T}^{\sigma,s}|^2+\kappa|\mathcal{T}^{\sigma,a}|^2\bigr)
+4\kappa\nu\int_0^t\!\!\int_{\mathbb T^3}\Gamma|\nabla\sqrt p|^2
\leq E_\kappa(0)
\label{br:sharp-final}
\end{equation}
for almost every $t\in(0,T)$.

\paragraph{Initial traces.}
The density convergence gives $r^\pm\in C([0,T];L^q)$ for $1\leq q<3$. Since $r^{\pm}u^{\pm}=\sqrt{r^{\pm}}\Lambda^{\pm}$, the bounds \eqref{br:physical-bounds} and the Sobolev embedding $H^{1}(\mathbb{T}^{3})\subset L^{6}(\mathbb{T}^{3})$ give
\begin{align*}
\left\|r^{\pm}u^{\pm}\right\|_{L^{\infty}L^{3/2}}\leq\left\|\sqrt{r^{\pm}}\right\|_{L^{\infty}L^{6}}\left\|\Lambda^{\pm}\right\|_{L^{\infty}L^{2}}\leq C_{T},
\end{align*}
and together with the momentum equation this gives $r^{\pm}u^{\pm}\in C_{\mathrm{w}}([0,T];L^{3/2})$. These traces coincide with the initial data.

To obtain the strong traces, denote the quadratic part of \eqref{br:entropy} by $Q_\kappa$ and take $t_n\downarrow0$ in the full-measure set where \eqref{br:sharp-final} holds. After extraction,
\[
\Lambda^\pm(t_n)\rightharpoonup L^\pm,\qquad
\nabla\sqrt{r^\pm(t_n)}\rightharpoonup g^\pm
\quad\hbox{in }L^2.
\]
The density trace identifies $g^\pm=\nabla\sqrt{r_0^\pm}$. The momentum trace then gives $\sqrt{r_0^\pm}L^\pm=\sqrt{r_0^\pm}\Lambda_0^\pm$, so $L^\pm=\Lambda_0^\pm$ on $\{r_0^\pm>0\}$. On the initial vacuum set we have $g^\pm=0$; a nonzero $L^\pm$ there would add $\frac12\int_{\{r_0^\pm=0\}}|L^\pm|^2$ to the limiting quadratic energy. Lower semicontinuity and $E_\kappa(t_n)\leq E_\kappa(0)$ exclude this contribution. The weak limits are therefore the prescribed initial values everywhere. Moreover,
\[
\limsup_{n\to\infty}Q_\kappa(t_n)
\leq E_\kappa(0)
-\liminf_{n\to\infty}\int_{\mathbb T^3}
H(r^+(t_n),r^-(t_n))
\leq Q_\kappa(0).
\]
The opposite inequality follows from weak lower semicontinuity. For fixed $\nu>0$ and $\kappa\in(0,1)$, $Q_\kappa$ is positive definite in $(\Lambda^\pm,\nabla\sqrt{r^\pm})$. Convergence of the quadratic energies and weak convergence imply
\[
\Lambda^\pm(t)\to\Lambda_0^\pm,\qquad
\nabla\sqrt{r^\pm(t)}\to\nabla\sqrt{r_0^\pm}
\quad\hbox{strongly in }L^2
\]
as $t\downarrow0$ along the entropy times. A diagonal extraction over $T=1,2,\ldots$, with the same initial approximations, gives a global weak solution.

\section*{Acknowledgments}

F.~A.~Chiarello and D.~Donatelli acknowledge research support from the Italian Ministry of University and Research through PRIN 2020, project 20204NT8W4, on nonlinear evolution PDEs, fluid dynamics and transport equations. F.~A.~Chiarello also acknowledges the University of L'Aquila's 2025 project on nonlocal conservation laws and vehicular traffic and the 2026 INdAM--GNAMPA project \emph{Analisi e controllo per alcuni problemi di evoluzione} (ACE, CUP E53C25002010001). D.~Donatelli also acknowledges INdAM--GNAMPA, PRIN 2022 project 2022T9K54B on non-classical solutions in compressible fluid mechanics, and PRIN 2022 PNRR project P20225SP98 on mathematical approaches to climate change and its impacts.

S.~Parmeshwar and E.~Zatorska acknowledge research support from the UK Engineering and Physical Sciences Research Council through E.~Zatorska's Early Career Fellowship \emph{Nonlocal Hydrodynamic Models of Interacting Agents} (EP/V000586/1). S.~Parmeshwar also acknowledges support from the CY Initiative of Excellence under the French \emph{Investissements d'avenir} programme (ANR-16-IDEX-0008), and the ERC/UKRI Horizon Europe grant ASYMEVOL, EP/Z000394/1.

\end{document}